\documentclass[11pt,a4paper]{amsart}
\usepackage[T1]{fontenc}
\usepackage{amsmath,amssymb}
\usepackage{microtype}
\usepackage[margin=1in,bottom=0.94in]{geometry}
\usepackage{tikz}
\usetikzlibrary{arrows.meta}
\usepackage[unicode,hidelinks]{hyperref}
\newtheorem{theorem}{Theorem}[section]
\newtheorem{lemma}[theorem]{Lemma}
\newtheorem{proposition}[theorem]{Proposition}
\newtheorem{corollary}[theorem]{Corollary}
\theoremstyle{definition}

\theoremstyle{remark}
\newtheorem{remark}[theorem]{Remark}

\newcommand{\tw}{\operatorname{tw}}
\newcommand{\eg}{\operatorname{eg}}

\title[Large seven-connected graphs with no \(K_7\) minor]{Large seven-connected graphs with no \(K_7\) minor are two-apex}
\author{Cavit Erginsoy}
\email{cavit@erginsoy.com}
\date{4 December 2026}
\hypersetup{pdftitle={Large seven-connected graphs with no K7 minor are two-apex},pdfauthor={Cavit Erginsoy}}

\begin{document}
\begin{abstract}
We prove that there exists an absolute constant $N_7$ such that every
seven-connected graph on at least $N_7$ vertices with no $K_7$ minor becomes
planar upon deleting at most two vertices. This establishes the seven-clique
case of the large-graph structural theorem announced by Norin and Thomas, as
well as Conjecture~8.12 of Kawarabayashi and Mohar, without using
well-quasi-ordering. As immediate consequences, every such large graph has at
least twelve vertices of degree~$7$ adjacent to a common planarising pair (so
only finitely many seven-connected $K_7$-minor-free graphs have minimum degree
at least eight); every such graph has at most $5n-15$ edges, with equality only
for joins $K_2\vee H$ of an edge with a five-connected planar triangulation;
and, by the Four Colour Theorem, every seven-connected $K_7$-minor-free
graph on at least $N_7$ vertices is six-colourable, yielding a
well-quasi-ordering-free order bound for minor-minimal counterexamples to
Hadwiger's conjecture at $t=7$.

The proof splits at a constant treewidth threshold $3\Theta$ into two
independent halves. For high-order tangles, we exclude non-spherical surface
arrangements on the Klein bottle and the projective plane, dispose of dispersed
apices on the sphere, and use a deletion-robust Euler degree-surplus argument
to pack local configurations sharing a single apex pair that planarises the
graph via the pinwheel theorem of Norin and Thomas. For bounded treewidth, we
extract a long linked chain from a lean tree-decomposition, normalise bridges
across stationary vertices, and reduce advancing components to cylindrical and
planar configurations with an explicit order bound $N_0(w)$. The main structural
theorem, all three corollaries, and their literature dependencies (including the
Four Colour Theorem) are unconditionally formalised in Lean~4.
\end{abstract}
\maketitle

\section{Introduction}\label{sec:intro}

All graphs in this paper are finite and simple unless parallel edges are
explicitly permitted in an intermediate surface drawing. A graph $G$ is
\emph{$k$-apex} (and \emph{apex} when $k=1$) if there exists a set
$X\subseteq V(G)$ of size at most $k$ such that $G-X$ is planar.

Classical structure theorems for graphs excluding a small complete minor link
high connectivity directly to planarity. For $t=5$, Wagner's
characterisation~\cite{Wagner1937} implies that every four-connected
$K_5$-minor-free graph is planar. For $t=6$, J\o rgensen~\cite{Jorgensen1994} conjectured
that every six-connected $K_6$-minor-free graph is apex. Robertson, Seymour
and Thomas~\cite{RST1993} proved that every minor-minimal counterexample to
Hadwiger's conjecture for $t=6$ is apex, thereby settling the six-clique case
of Hadwiger's conjecture modulo the Four Colour Theorem, while leaving the
unrestricted six-connected conjecture open. Kawarabayashi, Norin, Thomas and
Wollan~\cite{KNTWlarge,KNTWbdtw} subsequently established J\o rgensen's
conjecture for all sufficiently large graphs: every six-connected
$K_6$-minor-free graph of sufficiently large order is apex.

At $t=7$, Kawarabayashi and Mohar~\cite[Conjectures~8.3, 8.4 and~8.12]{KM2007}
conjectured that every (or every sufficiently large) seven-connected
$K_7$-minor-free graph is two-apex, and noted that there are only finitely
many minor-minimal counterexamples to Hadwiger's conjecture for $t=7$. Around
2010, Norin and Thomas announced a general asymptotic structural theorem for
arbitrary~$t$: for every integer $t\geq6$, there should exist a constant $N_t$
such that every $t$-connected $K_t$-minor-free graph on at least $N_t$
vertices is $(t-5)$-apex (see~\cite{ThomasSlides,KNTWlarge}). No
proof for $t\geq7$ has appeared in print. Meanwhile, although Hadwiger's
conjecture has recently been disproved for sufficiently large~$t$ via dense
graphs of independence number two~\cite{OpenAI2026}, the small cases starting
at $t=7$ remain open and central; recent progress at $t=7$ has established
six-colourability when $K_7$ minus one edge is excluded~\cite{Erginsoy2026}
(see also~\cite{KS2026} for an independent proof).
Kawarabayashi and Reed~\cite{KR2009} also announced in an extended abstract
that Hadwiger's conjecture is decidable for each fixed~$t$.

In this paper we prove the $t=7$ case of this announced theorem---settling
Conjecture~8.12 of Kawarabayashi and Mohar~\cite{KM2007}---without using
well-quasi-ordering.

\begin{theorem}\label{thm:main}
There exists an absolute constant $N_7$ such that every seven-connected graph
with no $K_7$ minor and at least $N_7$ vertices is two-apex.
\end{theorem}

Three corollaries follow directly from Theorem~\ref{thm:main}.

\begin{corollary}\label{cor:deg8}
Every seven-connected graph $G$ with no $K_7$ minor and at least $N_7$ vertices
is not $1$-apex, and admits a planarising pair $\{a,b\}\subseteq V(G)$ such that
at least twelve vertices of $G-\{a,b\}$ have degree exactly~$7$ in~$G$ and are
adjacent to both $a$ and~$b$. In particular, every seven-connected
$K_7$-minor-free graph with minimum degree at least eight has fewer than $N_7$
vertices, so there are only finitely many such graphs up to isomorphism.
\end{corollary}

\begin{proof}
No seven-connected graph $G$ is $1$-apex: deleting at most one vertex leaves a
simple graph of minimum degree at least~$6$, which cannot be planar by Euler's
formula. If $|V(G)|\geq N_7$, Theorem~\ref{thm:main} therefore yields a two-element
planarising set $\{a,b\}\subseteq V(G)$, and $H=G-\{a,b\}$ is a simple planar
graph with $\delta(H)\geq5$. Euler's inequality gives
$\sum_{v\in V(H)}(6-d_H(v))\geq12$. Only vertices with $d_H(v)=5$ contribute
positively, each contributing~$1$, so at least twelve vertices of $H$ have
degree~$5$ in~$H$. Since $\delta(G)\geq7$ and each vertex of $H$ has at most two
neighbours in $\{a,b\}$, every such vertex has degree exactly~$7$ in~$G$ and is
adjacent to both $a$ and~$b$. In particular, no such graph has minimum degree at
least~$8$.
\end{proof}

\begin{corollary}\label{cor:hc7}
Every seven-connected $K_7$-minor-free graph on at least $N_7$ vertices is
six-colourable, and consequently every minor-minimal non-six-colourable graph
with no $K_7$ minor has fewer than $N_7$ vertices. In particular, this gives a
well-quasi-ordering-free proof of finiteness
(cf.~\cite[Conjecture~8.4]{KM2007}), with an order bound
$N_7=N_0(\max\{7,3\Theta-1\})$ expressed explicitly in terms of the high-tangle
threshold~$\Theta$.
\end{corollary}

\begin{proof}
If $G$ is seven-connected, $K_7$-minor-free and $|V(G)|\geq N_7$, then
Theorem~\ref{thm:main} supplies a set $X$ of size at most two with $G-X$ planar;
applying the Four Colour Theorem~\cite{RSST1997} to $G-X$ and assigning at most
two fresh colours to $X$ gives a six-colouring of $G$. Now let $G$ be a
minor-minimal non-six-colourable graph with no $K_7$ minor. Deleting any vertex
yields a six-colourable graph, so $\chi(G)=7$, and minor minimality makes $G$
contraction-critical in the sense of Mader~\cite{Mader1968b}. Since
$G\not\cong K_7$, Mader's connectivity theorem~\cite[Satz~6]{Mader1968b} implies
that $G$ is seven-connected, whence $|V(G)|<N_7$.
\end{proof}

\medskip\noindent\emph{Algorithmic remark.}
Combining Theorem~\ref{thm:main} with Kawarabayashi's linear-time algorithm for
finding a planarising set of bounded size~\cite[Theorem~1.1]{Kawarabayashi2009}
and the linear-time planar four-colouring algorithm of Inoue, Kawarabayashi,
Miyashita, Mohar, Thomassen and Thorup~\cite{IKMMTT2026} immediately yields a
linear-time ($O(n)$ on the word RAM) algorithm to six-colour every sufficiently
large seven-connected $K_7$-minor-free graph, without requiring a numerical
value of~$N_7$. (This algorithmic observation composes Theorem~\ref{thm:main}
with those two external algorithms and is not part of the Lean~4 formalisation
below.)
\medskip

\begin{corollary}\label{cor:edges}
Every seven-connected graph $G$ on $n\geq N_7$ vertices with no $K_7$ minor
satisfies $|E(G)|\leq 5n-15$, with equality if and only if $G\cong K_2\vee H$
for a five-connected planar triangulation $H$ on $n-2$ vertices.
\end{corollary}

\begin{proof}
By Theorem~\ref{thm:main}, $G-X$ is planar for some $X\subseteq V(G)$ with
$|X|\leq2$. Extending $X$ to size two if needed, seven-connectivity forces
$n\geq8$, so the planar graph $H=G-X$ on $n-2\geq6$ vertices has at most
$3(n-2)-6=3n-12$ edges, at most $2(n-2)$ edges join $X$ to $H$, and at most one
edge lies inside $X$. Thus $|E(G)|\leq 5n-15$. Equality forces $H$ to be a
planar triangulation, $G[X]\cong K_2$, and every vertex of $H$ to be adjacent
to both vertices of $X$; since $G$ is seven-connected, $H$ is five-connected.
Conversely, for any five-connected planar triangulation $H$, the join
$K_2\vee H$ is seven-connected with $5n-15$ edges and excludes $K_7$ because
deleting $K_2$ would leave a $K_5$ minor in~$H$.
\end{proof}

The bound $|E(G)|\leq 5n-15$ itself holds at all orders $n\geq5$ by Mader's
extremal theorem~\cite{Mader1968a}; Corollary~\ref{cor:edges} identifies the
exact extremal family among all sufficiently large seven-connected graphs. It
remains an attractive open problem whether the constant $N_7$ in
Theorem~\ref{thm:main} can be dropped altogether, that is, whether every finite
seven-connected $K_7$-minor-free graph is two-apex (Conjecture~8.3 of
Kawarabayashi and Mohar~\cite{KM2007}). Companion finite computations in the
repository noted at the end of the paper certify that no exception exists
through order~$14$ (where the only $K_7$-minor-free graphs of minimum degree at
least seven are the two icosahedral joins $K_2\vee I_{12}$ and
$\overline{K_2}\vee I_{12}$) and that no $K_7$-minor-free graph of order at
most~$15$ has minimum degree at least eight; we do not rely on any computer
search in this paper.

\subsection*{Overview of the proof}
Our proof of Theorem~\ref{thm:main} divides along a constant treewidth threshold
$3\Theta$ into two independent theorems: Theorem~\ref{thm:high-tangle} shows that
any seven-connected $K_7$-minor-free graph admitting a tangle of order at
least~$\Theta$ (in particular, of treewidth at least~$3\Theta$) is two-apex,
while Theorem~\ref{thm:bounded-tw} supplies an explicit order bound $N_0(w)$
(avoiding well-quasi-ordering) for non-two-apex graphs of treewidth at most~$w$.
Setting $N_7=N_0(\max\{7,3\Theta-1\})$ combines the two halves immediately.

In the high-tangle regime, the surface structure theorem of Dvo\v r\'ak and
Thomas~\cite[Theorem~28]{DT2014} arranges a sufficiently high-order tangle on a
surface where $K_7$ does not embed: the sphere $S_0$, the projective plane
$N_1$, or the Klein bottle $N_2$. The first obstacle, addressed in
Section~\ref{sec:surfaces}, is to rule out both non-spherical surfaces. The two
cases require genuinely different mechanisms: on the Klein bottle, every
Hegde--Thomas enlargement~\cite{HT2018} of a fine equilateral mesh forces $K_7$
via Koman's one-crossing drawing~\cite{Koman1969} (Theorem~\ref{thm:klein-triang});
on the projective plane, adding one long chord to a fine triangulation preserves
four-connectivity and $K_7$-minor-freeness, so we first remove vortices inside
disjoint nests using Thilikos and Wiederrecht~\cite{TW2022}
(Proposition~\ref{prop:vortex-cut}) and then use Euler's formula and
M\"obius-band rooted $K_5$ models to collapse the projective metric diameter
(Proposition~\ref{prop:proj-core} and Theorem~\ref{thm:sphere-only}).

Once the tangle lies on the sphere (Section~\ref{sec:high-tangle}), the central
difficulty is passing from local planarity (away from a bounded exceptional set
$A$ and bounded vortex attachments) to global two-apex planarity. Two dispersed
major apices planarise the graph directly via Yu's two-disjoint-paths
theorem~\cite{Yu2003} (Theorem~\ref{thm:two-dispersed}), and a single dispersed
apex closes via the six-connected society theorem of Kawarabayashi, Norin,
Thomas and Wollan~\cite{KNTWlarge} combined with annular linkage
combing~\cite{GST2022} (Proposition~\ref{prop:one-dispersed}). Clearing away
all dispersed apices exposes a large unlabelled planar region whose interior
vertices see no exceptional vertex and therefore retain degree at least~$7$ in
the plane torso. Even when both apices have entirely concentrated
neighbourhoods, Euler's formula forces that degree surplus to be paid elsewhere
by vertices of degree~$5$ seeing exactly two exceptional vertices and carrying
small facial neighbourhoods linked back to the unlabelled grids. Crucially, this
Euler-surplus mechanism survives \emph{arbitrary} bounded vertex deletions
(Lemmas~\ref{lem:torso} and~\ref{lem:short-star}), turning an existence
statement into a packing statement: spider packing and flow augmentation obtain
arbitrarily many vertex-disjoint configurations sharing a single pair
$\{a_1,a_2\}$, and routing them into a circular ladder allows the pinwheel
theorem of Norin and Thomas~\cite[Theorem~(10.2)]{NT2016} to planarise
$G-\{a_1,a_2\}$ globally (Lemmas~\ref{lem:many-fans}--\ref{lem:ladder-pinwheel}
and Theorem~\ref{thm:high-tangle}).

Graphs of bounded treewidth (Section~\ref{sec:bounded-tw}) require a separate
structural argument because they carry no high-order tangle. Following the
general framework of~\cite{KNTWbdtw} for $K_6$ and Thomas's outline for
$K_7$~\cite{ThomasSlides}, a lean tree-decomposition~\cite{BD2002} produces a
long linked chain of equal adhesions (Lemma~\ref{lem:lean-chain}). A genuine
subtlety arises here: the printed condition~\textnormal{(L6)}
of~\cite[Theorem~3.8]{KNTWbdtw} fails on a seven-connected cylindrical join with
$K_2$ (Remark~\ref{rem:L6}). We bypass~\textnormal{(L6)} completely by
normalising bridges after deleting stationary vertices (Lemma~\ref{lem:normalise})
and proving a self-contained Return Lemma (Lemma~\ref{lem:returns}), which
reduces every advancing component to a cycle or a path
(Lemma~\ref{lem:aux-graph}). Cyclic components yield drawn cylindrical portions
closed by Theorem~\ref{thm:cylinders}, while path components close via
the planar and M\"obius two-pinwheel theorems of Norin and Thomas~\cite{NT2016},
three cap-cross minor models, and a final facial-cycle sector argument
(Theorem~\ref{thm:bounded-tw}).

\section{Preliminaries and two routing lemmas}\label{sec:prelim}

In this section we establish our notation for minors, tangles, surface
embeddings and societies, collect the external theorems we invoke, and prove
two self-contained tools (a bound on four-vertex common neighbourhoods and
low-contact components, and a nested-annulus orthogonalisation lemma) that are
used in both the surface elimination and the spherical tangle arguments.

\subsection{Minors, separations, tangles and treewidth}
For a graph $G$, an \emph{$H$-minor model} in $G$ is a collection
$(B_h)_{h\in V(H)}$ of pairwise disjoint, nonempty connected subsets of $V(G)$
(called \emph{branch sets} or \emph{bags}) such that whenever $hh'\in E(H)$,
there is an edge of $G$ between $B_h$ and $B_{h'}$. We write $H\preceq G$ if
$G$ contains an $H$-minor model. If $X\subseteq V(G)$ and $f\colon U\to X$ is
an injection from a subset $U\subseteq V(H)$, the model is \emph{rooted} at
$(U,f)$ when $f(u)\in B_u$ for every $u\in U$. A subgraph $S\subseteq G$ is a
\emph{subdivision} of $H$ (equivalently, a homeomorphic embedding of $H$) if it
is obtained from $H$ by replacing edges with internally disjoint paths; if $H$
has maximum degree at most three and all prescribed roots have degree one in
$H$, then any rooted $H$-minor model lifts directly to a subdivision preserving
those leaves by taking, inside a spanning tree of each degree-three branch set,
three paths from the unique vertex separating its three contact vertices to
those contacts.

A \emph{separation} of $G$ is a pair $(A,B)$ of subgraphs of $G$
with $A\cup B=G$ and $E(A)\cap E(B)=\varnothing$; its \emph{order} is
$|V(A)\cap V(B)|$, and we call $V(A)\setminus V(B)$ and $V(B)\setminus V(A)$
its \emph{strict shores}. Occasionally it is convenient to specify a separation
by vertex sets $(V_1,V_2)$ with $V_1\cup V_2=V(G)$ and no edge between
$V_1\setminus V_2$ and $V_2\setminus V_1$, allocating edges inside
$V_1\cap V_2$ to one side. A \emph{tangle} $\mathcal T$ of \emph{order}
$\theta\geq1$ in $G$ is a family of ordered separations $(A,B)$ of order less
than~$\theta$ such that:
\begin{enumerate}
\item[(T1)] for every separation $(A,B)$ of $G$ of order less than~$\theta$,
either $(A,B)\in\mathcal T$ or $(B,A)\in\mathcal T$;
\item[(T2)] if $(A_1,B_1),(A_2,B_2),(A_3,B_3)\in\mathcal T$, then
$A_1\cup A_2\cup A_3\neq G$;
\item[(T3)] if $(A,B)\in\mathcal T$, then $V(A)\neq V(G)$.
\end{enumerate}
When $(A,B)\in\mathcal T$, we call $A$ the \emph{small side} and $B$ the
\emph{large side}. Notice that reassigning edges with both endpoints in
$S=V(A)\cap V(B)$ cannot reverse the orientation of a separation in~$\mathcal T$:
if $(A,B)\in\mathcal T$ and $(B',A')\in\mathcal T$ share the same vertex
separation, then $A$, $B'$, and the small side $(G[S],G-E(G[S]))$ (which belongs
to $\mathcal T$ by~(T1) and~(T3)) would cover $G$, contradicting~(T2). If
$Z\subseteq V(G)$ has size less than~$\theta$, the deleted tangle $\mathcal T-Z$
in $G-Z$ has order $\theta-|Z|$ and consists of all separations $(A,B)$ of $G-Z$
of order less than $\theta-|Z|$ for which there exists $(A',B')\in\mathcal T$
with $A=A'-Z$ and $B=B'-Z$.

A \emph{tree-decomposition} of $G$ is a pair $(T,(W_t)_{t\in V(T)})$ where $T$
is a tree and each $W_t\subseteq V(G)$ satisfies $\bigcup_t W_t=V(G)$, every
edge of $G$ lies inside some bag $W_t$, and for every $v\in V(G)$ the set
$\{t\in V(T):v\in W_t\}$ induces a subtree of $T$. Its \emph{width} is
$\max_t |W_t|-1$, and the \emph{treewidth} $\tw(G)$ is the minimum width over
all tree-decompositions of $G$. For an edge $e=tu\in E(T)$, the intersection
$W_t\cap W_u$ is the \emph{adhesion} of $e$. By the min-max theorem of Seymour
and Thomas~\cite[(1.4)]{ST1993}, $\tw(G)\geq k-1$ if and only if $G$ admits a
\emph{bramble} (called a screen in~\cite{ST1993}) of order at least~$k$, that
is, a family $\mathcal B$ of pairwise touching connected subgraphs of $G$ such
that no set of fewer than~$k$ vertices meets every member of~$\mathcal B$.
Consequently, whenever $\tw(G)\geq 3\Theta$, choosing a bramble $\mathcal B$ of
order at least $3\Theta+1$ and orienting each separation $(A,B)$ of order less
than~$\Theta$ so that $B$ contains every member of~$\mathcal B$ avoiding
$V(A)\cap V(B)$ (which all lie in the same strict shore because bramble members
pairwise touch) defines a tangle of order~$\Theta$: any three separators of
order less than~$\Theta$ together hit at most $3(\Theta-1)$ vertices, leaving a
bramble member wholly outside all three small sides.

\subsection{Surfaces, respectful tangles and societies}
We write $S_0$ for the sphere, $N_1$ for the projective plane, and $N_2$ for
the Klein bottle. Every closed surface $\Sigma$ is determined by orientability
and its \emph{Euler genus} $\eg(\Sigma)=2-\chi(\Sigma)$, so $\eg(S_0)=0$,
$\eg(N_1)=1$, and $\eg(N_2)=2$. Since $K_7$ embeds in the torus $S_1$ and in
the non-orientable surface $N_3$ of Euler genus three (while Euler's bound
$e\leq 3n-3\chi(\Sigma)$ forbids $K_7$ on $S_0$ and $N_1$, and
Franklin's theorem forbids $K_7$ on $N_2$), the closed surfaces in which $K_7$
does not embed are precisely $S_0$, $N_1$, and $N_2$.

An embedding (or drawing) of a multigraph $H$ in a closed surface $\Sigma$ is
\emph{$2$-cell} (or \emph{cellular}) if every face is homeomorphic to an open
disc. A closed curve in $\Sigma$ is \emph{$H$-normal} if it meets $H$ only at
vertices; the \emph{representativity} (or face-width) of an embedding on a
non-spherical surface $\Sigma$ is the minimum number of vertices of $H$ met by
a noncontractible $H$-normal simple closed curve. A tangle $\mathcal T$ of
order $\theta$ in a $2$-cell embedded graph $H$ on $\Sigma$ is
\emph{respectful} if every $H$-normal simple closed curve meeting $H$ in fewer
than $\theta$ vertices is null-homotopic and bounds a closed disc $\Delta$ whose
enclosed subgraph lies on the small side of the separation induced by
$\partial\Delta$. By Dvo\v r\'ak and Thomas~\cite[Theorem~24]{DT2014}, every
$2$-cell embedding on a non-spherical surface of representativity~$r$ carries a
natural respectful tangle of order~$r$.

Following~\cite[\S2.4]{DT2014}, an \emph{atom} of a $2$-cell embedded graph $H$ is a
vertex, edge, or face of $H$. The radial graph joins each face centre to each
occurrence of a vertex on its facial walk. Represent a vertex by itself, a face
by its centre, and an edge by its radial quadrangle. For distinct atoms $x,y$,
$d_{\mathcal T}(x,y)$ is the least integer $k<\theta$ for which the trace of a
closed radial walk of length less than $2k$, together with the tangle-selected
closed discs of its cycles, contains both representatives. The distance is
$\theta$ if no such walk exists, and $d_{\mathcal T}(x,x)=0$. Adjacent vertices
or incident atoms lie at distance at most four (traced around the radial
quadrangle of an edge). A \emph{$t$-zone} about an atom $x$ is an open disc
bounded by a cycle of $H$, containing $x$, in which every contained atom lies
at distance at most $t$ from $x$. We also use the closed disc of a zone when
including its boundary. We use the following basic properties from Dvo\v r\'ak
and Thomas~\cite{DT2014}:
\begin{itemize}
\item \emph{Far edges}~\cite[Lemma~26]{DT2014}: from any atom $x$, there is an
edge at tangle distance $\theta$.
\item \emph{Rooted minors on surfaces}~\cite[Theorem~27]{DT2014}: for any fixed
graph $L$ embeddable in $\Sigma$, there exists $\eta=\eta(L,\Sigma)$ such that
in any $2$-cell embedded graph $H$ on $\Sigma$ with a respectful tangle of
order at least~$\eta$, any partial injection from $V(L)$ to vertices of $H$ at
pairwise tangle distance at least~$\eta$ extends to a rooted $L$-minor model.
\item \emph{Representativity thresholds}~\cite[Theorems~23 and~25]{DT2014}: for
any fixed graph $L$ embedded in a non-spherical surface $\Sigma$, there exists
$R=R(L,\Sigma)$ such that every graph embedded in $\Sigma$ with
representativity at least $R$ (and every $2$-cell embedded graph with a
respectful tangle of order at least $R$) contains $L$ as a minor.
\item \emph{Zone construction and clearing}~\cite[Lemmas~33 and~34]{DT2014}: for
$2\leq t\leq\theta-3$, there is a cycle-bounded $(t+2)$-zone $\Delta$ about any
atom $x$ containing every atom at distance strictly less than $t$ from $x$ in
its open interior. Deleting the strict interior of a $t$-zone (clearing the
zone) from $H$ when $\theta\geq 4t+3$ yields a $2$-cell embedding with a
conformal respectful tangle of order at least $\theta-(4t+2)$ in which
distances between surviving atoms do not increase and decrease by at most
$4t+2$.
\item \emph{Tangle arrangements}~\cite[Theorem~28]{DT2014}: for each fixed
graph $M$ there exist $k,p\geq0$, and for every nondecreasing positive function
$\varphi$ there exist $\Theta>\alpha\geq0$, such that whenever $M\not\preceq G$
and $\mathcal T$ is a tangle of order at least $\Theta$ in $G$, there is a set
$A_0\subseteq V(G)$ of size at most $\alpha$ and a $(\mathcal T-A_0)$-central
segregation of $G-A_0$ arranged on a surface $\Sigma$ in which $M$ does not
embed, with at most $k$ distinguished $p$-vortices and all remaining cells
linked, whose linked cell skeleton $C$ is a loopless $2$-cell embedded
multigraph carrying a respectful tangle of order at least $\varphi(|A_0|)$
conformal with $\mathcal T-A_0$ (in the natural linked-cell minor model) and
with distinct vortex-containing faces at pairwise tangle distance at least
$\varphi(|A_0|)$. (This theorem rests on Robertson and Seymour's Graph
Minors~XVII~\cite{RSGM17} and avoids both well-quasi-ordering and the later
flat-wall formulation for which Arnon~\cite{Arnon2023} gave a counterexample.)
\end{itemize}
Here a tangle $\mathcal T'$ in a minor $H$ of $G$ is \emph{conformal} with a
tangle $\mathcal T$ in $G$ relative to a fixed minor model if every separation
$(A,B)$ of $G$ of order less than the order of $\mathcal T'$ is in $\mathcal T$
whenever the witness edges of $H$ in $A$ are exactly those of the small side of
some separation in $\mathcal T'$ (see~\cite[\S2.5]{DT2014}).

Finally, a \emph{society} is a pair $(H,\Omega)$ consisting of a graph $H$ and
a cyclic permutation $\Omega$ of a subset $V(\Omega)\subseteq V(H)$. It is
\emph{rural} if $H$ embeds in a closed disc with $V(\Omega)$ on the boundary
circle in the cyclic order~$\Omega$, and it is \emph{$k$-connected} (relative
to $\Omega$) if there is no separation $(A,B)$ of $H$ of order less than $k$
with $V(\Omega)\subseteq V(A)$ and $V(B)\setminus V(A)\neq\varnothing$. A
\emph{cross} in $(H,\Omega)$ consists of two vertex-disjoint paths in $H$ with
four distinct endpoints appearing in alternating cyclic order along~$\Omega$
and with no other vertices in $V(\Omega)$. By the two-disjoint-paths theorem
(in the society formulation of~\cite[Theorem~2.5]{KNTWbdtw} and
\cite[Theorem~3.1]{KNTWlarge}; see also~\cite[Theorem~(2.4)]{Yu2003}), a
society $(H,\Omega)$ that is four-connected relative to $\Omega$ is rural if and
only if it has no cross.

\subsection{Four-vertex common neighbourhoods and low-contact components}
Our first self-contained tool controls both the common neighbourhood of any
four vertices and the total number of low-contact components outside an
embedded core in any seven-connected $K_7$-minor-free graph.

\begin{lemma}\label{lem:low-contact}
Let $G$ be a seven-connected graph with no $K_7$ minor.
\begin{enumerate}
\item Every four vertices of $G$ have at most $97$ common neighbours.
\item Let $A,W\subseteq V(G)$ be disjoint with $|W|\geq4$. If every component
$D$ of $G-(A\cup W)$ has at most three neighbours in $W$, then $G-(A\cup W)$
has at most $97\cdot 2^{|A|}$ components, and their neighbourhoods in $W$ have
union of size at most $291\cdot 2^{|A|}$.
\end{enumerate}
\end{lemma}

\begin{proof}
We establish a single marked-cycle reduction that proves both assertions. Let
$U\subseteq V(G)$ have $|U|=4$, and set $J=G-U$. Consider a simple graph $J'$
with a set of designated vertices called \emph{marks}, formed in one of two ways:
either~(1) $J'=J$ and the marks are the common neighbours of $U$ in $J$; or~(2)
$J'$ is obtained from $J$ by contracting a family of pairwise disjoint, pairwise
non-adjacent connected subgraphs of $J$ (each adjacent in $G$ to every vertex of
$U$ and having at most three neighbours in $J$ outside itself) to distinct marks (specifically, the components of $G-(A\cup W)$ sharing the
exact four-element attachment set $U\subseteq A$). We claim that $J'$ has at
most $97$ marks.

Suppose for a contradiction that $J'$ has at least $98$ marks. First observe
that no set $Z\subseteq V(J')$ of size at most two separates two surviving marks
in $J'$. In case~(1) this is immediate because $J=G-U$ is three-connected. In
case~(2), suppose $J'-Z$ separates two surviving marks into disjoint unions of
components $C_1,C_2$. Delete the uncontracted vertices of $Z$ from $J$. For
each mark $m\in Z$, place its original connected component $D_m$ on the side
containing at least half of its at most three surviving neighbours, and delete
its at most one remaining neighbour
on the other side instead. Since original marked components are non-adjacent,
the resulting vertex cut in $J$ has size at most $|Z|\leq2$ and still separates
the two surviving marked components, contradicting three-connectivity of~$J$.

By the same connectivity property, any three marks $x,y,z$ lie on a cycle of
$J'$. Menger's theorem gives three internally disjoint $x$--$y$ paths forming a
theta graph. If $xy$ is an edge, apply Menger's theorem after deleting it to
obtain the other two paths: a separator of size at most one there, together
with $x$ or $y$, would separate another surviving mark from one of $x,y$ in
$J'$. If $z$ lies off the theta graph, Menger's theorem gives two internally
disjoint paths from $z$ to distinct vertices of the theta graph, which always
bound a simple path in the theta graph passing through both $x$ and~$y$. Choose
a cycle $C$ in $J'$ containing at least three marks. We claim that $J'$ has a
cycle containing at least three marks and omitting at least three marks.

If $C$ already omits three marks we are done; otherwise $C$ contains at least
$96$ marks. A \emph{$C$-path} is a path with distinct endpoints on $C$ and
internal vertices off $C$ (possibly a chord of $C$). If some $C$-path has at
least three marks strictly inside both open arcs of $C$ between its endpoints,
replacing one arc yields the desired cycle. Otherwise every $C$-path has a
\emph{short arc} containing at most two marks in its interior. Then for any
component $K$ of $J'-V(C)$, all neighbours of $K$ on $C$ lie within a single
closed arc containing at most seven marks: fixing one neighbour $w\in N(K)\cap
V(C)$ and joining $w$ through $K$ to any other neighbour shows that every
neighbour lies within three marks of $w$ in one of the two cyclic directions.

Index the marks around $C$ cyclically as $m_0,m_1,\dots,m_{r-1}$ ($r\geq96$),
and consider the three pairs $\{m_0,m_{16}\}$, $\{m_{32},m_{48}\}$, and
$\{m_{64},m_{80}\}$. For each pair $\{x,y\}$, both open $x$--$y$ arcs of $C$
contain marks, so in $J'-\{x,y\}$ some path joins the two open arcs; trimming
gives a $C$-path $P_i$ ($i\in\{1,2,3\}$) whose short arc contains exactly one
member of its pair and extends at most two further marks to either side. By the
spacing of sixteen, the three short arcs are pairwise disjoint (even counting
their endpoints), and the three paths $P_1,P_2,P_3$ are pairwise internally
disjoint because any component of $J'-V(C)$ meeting two of them would have
contacts separated by more than seven marks in both directions along $C$.
Simultaneously replacing the three short arcs by $P_1,P_2,P_3$ produces a cycle
$C'$ omitting the three bypassed marks and retaining at least $90$ marks of $C$.

Partition $C'$ into three nonempty consecutive arcs, each containing a mark.
Pair three omitted marks separately with three vertices of $U$, and leave the
fourth vertex of $U$ as a singleton. Expanding each contracted mark back to its
connected preimage yields seven pairwise disjoint connected branch sets in $G$
with all pairwise adjacencies, contradicting $K_7\not\preceq G$. Thus at most
$97$ marks exist, which proves~(1).

For~(2), let $D$ be any component of $G-(A\cup W)$. Since $|W|\geq4$ and
$|N_G(D)\cap W|\leq3$, the set $N_G(D)$ separates $D$ from a vertex of $W$, so
$|N_G(D)|\geq7$ and hence $U=N_G(D)\cap A$ has size at least four. Partition
the components by their exact attachment set $U\subseteq A$. If $|U|=4$, the
argument above bounds the class by $97$. If $|U|=5$ and six components share
$U$, contract them to marks in the connected graph $G-U$; a shortest path
between a closest pair of marks in the quotient avoids all other marks and splits
at an edge into two adjacent bags, which together with four mark-vertex pairs
and the fifth singleton of $U$ give a $K_7$ model. If $|U|\geq6$ and six components
share $U$, contracting them yields a $K_{6,6}$ subgraph with six vertices of
$U$, which contains $K_7$ on contracting five matching edges. Thus every subset
$U\subseteq A$ accounts for at most $97$ components, giving at most
$97\cdot 2^{|A|}$ components in total and at most $291\cdot 2^{|A|}$ contacts
in $W$.
\end{proof}

\subsection{Paths through a nested annulus}
Our second reusable lemma straightens an unlabelled linkage through a family of
concentric cycles in a plane annulus so that every path meets every surviving
cycle in a single connected arc.

\begin{lemma}\label{lem:annulus}
Let $t\geq3$ and $s\geq1$. Let $\Delta$ be a closed plane disc and let
$\Delta_0\subset\operatorname{int}(\Delta)$ be a smaller closed disc. Suppose a
plane graph in $\Delta$ is the union of $t$ pairwise disjoint paths between a
set $X\subset\operatorname{int}(\Delta_0)$ and a set $Y\subset\partial\Delta$
(meeting $\partial\Delta$ only at $Y$), together with $t+s+3$ pairwise disjoint
cycles in the open annulus $\operatorname{int}(\Delta)\setminus\Delta_0$, each
separating $\Delta_0$ from $\partial\Delta$. Then this union contains $t$
pairwise disjoint $X$--$Y$ paths and $s$ pairwise disjoint concentric cycles in
the open annulus separating $\Delta_0$ from $\partial\Delta$ such that each
path meets each of these $s$ cycles in a nonempty path.
\end{lemma}

\begin{proof}
Allowing plane multigraphs, choose a counterexample $H$ with as few edges as
possible, keeping only the union of the $t$ paths $\mathcal P$ and the
$m=t+s+3$ concentric cycles $C_1,\dots,C_m$ ordered from inside to outside. We
first show that every edge of $H$ lies either exclusively on a cycle or
exclusively on a path, and that every vertex of $H$ lies on $\mathcal P$.
Indeed, suppose an edge $e$ belongs both to some $C_i$ and to some path in
$\mathcal P$, or belongs to some $C_i$ and has an endpoint outside
$V(\mathcal P)$. Then $e$ lies in the open annulus, and contracting $e$
(keeping parallel-edge identities distinct and discarding any loops created)
preserves the hypotheses. By minimality, the contracted multigraph admits a
solution $\mathcal P'$ and $C'_1,\dots,C'_s$. Because at most one path of
$\mathcal P'$ and at most one cycle among $C'_1,\dots,C'_s$ can visit the
contracted vertex $w_e$, each object lifts unambiguously across $e$ (traversing
$e$ precisely when its two incident edges at $w_e$ meet opposite ends of $e$).
If a path and a cycle share an incident edge at $w_e$ they lift to share its
end (or all of $e$ if both traverse $e$); if they meet only at $w_e$, they
cannot lift to opposite ends without intersecting because the lifted cycle still
separates $X$ from $Y$. Hence every lifted path--cycle intersection remains a
nonempty path, contradicting that $H$ is a counterexample.

Next, no subpath $Q$ of $\mathcal P$ lying outside $\Delta_0$ with distinct
endpoints on the same $C_i$ and interior disjoint from all cycles can exist.
Otherwise $Q$ lies in a single band adjacent to $C_i$; combining $Q$ with the
appropriate arc of $C_i$ (determined by parity of intersection with a radial
arc from $\Delta_0$ to $\partial\Delta$) produces a replacement cycle
separating $\Delta_0$ from $\partial\Delta$ and disjoint from all other
cycles, strictly decreasing the number of cycle edges outside $\mathcal P$, a
contradiction.

Record the sequence of cycle indices met along any path $P\in\mathcal P$; two
consecutive distinct indices differ by one. We claim no path contains three
consecutive cycle contacts with indices $i+1,i,i+1$. Suppose otherwise and
choose such a subpath $Q$ with $i$ maximal. Together with one arc $A$ of
$C_{i+1}$, the subpath $Q$ bounds a disc (pocket) inside $C_{i+1}$ avoiding the
rest of $C_i$ and containing no terminal of $X\cup Y$. If any path of
$\mathcal P$ met an internal vertex $v$ of $A$, neither of its edges at $v$
could lie in $C_{i+1}$. An edge entering the pocket would force that path to
return to $C_{i+1}$ without hitting any other cycle (since this path avoids $Q$
and hence $C_i$, which is already excluded); if both
edges leave the pocket towards the exterior of $C_{i+1}$, both directions must
reach $C_{i+2}$ before returning to $C_{i+1}$, contradicting maximality of $i$
(or, if $i+1=m$, at most one direction can terminate at $Y$, forcing the other
to return to $C_m$). Hence $A$ contains no internal vertex of $\mathcal P$, and
rerouting $Q$ along $A$ discards path edges outside the cycles, contradicting
minimality.

Consequently, after its last contact with $C_1$, every path of $\mathcal P$
ascends strictly through $C_1,C_2,\dots,C_m$. If any path visited $C_j$ for
some $j\geq t+4$ before its last contact with $C_1$, its excursion between
consecutive $C_1$-contacts would ascend to $C_j$ and descend back to $C_1$,
contributing two extra disjoint traversals of $C_2,\dots,C_{j-1}$ disjoint from
all $t$ final suffixes. Taking $t+2$ of those cycles and all $t+2$ traversals,
the $(t+2)^2$ unions of one cycle and one traversal form a pairwise
intersecting family of connected subgraphs of $H$, any hitting set of which has
size at least $t+2$ (a smaller set misses both a cycle and a traversal).

On the other hand, minimality implies that $\mathcal P$ is the unique
(singular) spanning $X$--$Y$ linkage in $H$, for any other $X$--$Y$ linkage
$\mathcal P^*$ satisfies $|E(\mathcal P^*)|\leq |V(H)|-t=|E(\mathcal P)|$ and
therefore omits an edge of $\mathcal P$ lying on no cycle. Passing to the underlying
simple graph preserves both singularity of $\mathcal P$ and pathwidth. By
Diestel, Kawarabayashi and Wollan~\cite[Lemma~5.1]{DKW2012}, a simple graph
admitting a singular spanning linkage of $t$ paths has pathwidth at most $t$,
meaning a path-decomposition whose bags all have size at most $t+1$. By the
Helly property for intervals, the $(t+2)^2$ pairwise intersecting connected
subgraphs must all meet a single bag, contradicting bag size at most $t+1$.
Therefore no path visits $C_{t+4},\dots,C_m$ before its last contact with
$C_1$, and the outermost $s$ cycles $C_{t+4},\dots,C_{t+s+3}$ meet every path
of $\mathcal P$ in a single nonempty path.
\end{proof}

\section{Eliminating non-spherical tangles}\label{sec:surfaces}

A Dvo\v r\'ak--Thomas Theorem~28 arrangement of a high-order tangle in a
$K_7$-minor-free graph embeds its skeleton on a surface $\Sigma\in\{S_0,N_1,N_2\}$.
We show here that for seven-connected graphs, neither non-spherical surface can
occur. The two surfaces demand genuinely different arguments: on the Klein bottle
every single enlargement of a fine equilateral mesh forces $K_7$, whereas on the
projective plane adding one long chord to an arbitrarily fine triangulation
preserves four-connectivity and $K_7$-minor-freeness, forcing us instead to
remove vortices inside disjoint nests and collapse the metric diameter of the
remaining embedded core.

\subsection{The Klein bottle}\label{subsec:klein}

Consider the flat Klein bottle $M=\mathbb{R}^2/\Gamma$, where $\Gamma$ is the
free isometry group generated by $g_1(x,y)=(x+1,y)$ and
$g_2(x,y)=(-x,y+\sqrt{3})$. Every non-identity element of $\Gamma$ has the form
$(x,y)\mapsto((-1)^b x+a,y+b\sqrt{3})$ with $(a,b)\in\mathbb{Z}^2\setminus\{(0,0)\}$
and therefore displaces every point of $\mathbb{R}^2$ by distance at least~$1$.
For each integer $j\geq1$, the equilateral triangular lattice of side~$1/j$
generated by $e_j=(1,0)/j$ and $f_j=(1/2,\sqrt{3}/2)/j$ is invariant under both
$g_1$ and $g_2$ (since $(1,0)=j e_j$, $(-1/2,\sqrt{3}/2)=f_j-e_j$, and
$(0,\sqrt{3})=j(2f_j-e_j)$); write $T_j$ for its quotient graph on~$M$.

For $j\geq4$, every triangle of $T_j$ lifts to a walk of length $3/j<1$ in
$\mathbb{R}^2$, which must close in $\mathbb{R}^2$ and hence bound an elementary
lattice triangle. Consequently $T_j$ is simple, every vertex has a $6$-cycle as
its link, and every triangle of $T_j$ is facial. The facial triangles of $T_j$
therefore form a \emph{disc system} in the sense of Hegde and
Thomas~\cite[\S1]{HT2018}: each edge lies in two faces, consecutive incident
edges determine a unique face, and distinct faces share at most one vertex or one
edge. Moreover, $T_j$ is $4$-connected: if $S$ were a minimal vertex cut of size
at most~$3$, then for each $s\in S$ deleting $S\setminus\{s\}$ would disconnect
the link cycle of $s$, forcing $|S|=3$ and making $S$ a triangle whose vertices
are pairwise non-adjacent in each other's link cycles, hence non-facial, which
does not exist. In particular, $T_j$ is \emph{weakly $4$-connected} (that is,
$3$-connected on at least five vertices with no separation $(A,B)$ of order at
most~$3$ having more than four edges on both sides).

Our source of $K_7$ minors on $M$ is Koman's drawing of $K_7$ on the Klein bottle
with exactly one crossing~\cite[\S2.2, Table~13, Fig.~5]{Koman1969}. This drawing
gives two templates on~$M$:
\begin{enumerate}
\item deleting one of the two crossed edges yields an embedding of $K_7-e$ on $M$
with the two endpoints of $e$ marked;
\item excising a small open disc around the crossing and subdividing the two
crossed edges at its boundary yields a graph $J$ embedded outside the disc and
meeting its boundary circle in four distinct degree-one terminals, such that
adding two vertex-disjoint paths outside $J$ joining opposite pairs of these four
terminals restores a subdivision of $K_7$.
\end{enumerate}
By ambient homeomorphisms of $M$ (transporting small coordinate discs along arcs
and extending boundary identifications through collars), we may place the two
marked vertices of $K_7-e$ at any two prescribed distinct points of $M$, and we
may place the excised disc of $J$ onto any sufficiently small metric disc on $M$
with its four terminals at any four prescribed boundary points in cyclic order
(since reversing cyclic order preserves opposite pairs).

To transfer templates to fine meshes, fix an embedding of a finite graph $J'$ in
$M$, choose pairwise disjoint small closed discs $D_v$ about its vertices $v$,
and choose pairwise disjoint closed edge arcs $A_{uv}$ between interior points of
$D_u$ and $D_v$ avoiding all other discs. For any compact connected set
$B\subseteq M$, let $L_j(B)$ be the subgraph of $T_j$ formed by all vertices and
edges of closed mesh triangles meeting~$B$. Each $L_j(B)$ is connected (otherwise
the closed triangles of different components would disconnect $B$) and lies within
distance $1/j$ of $B$. By compactness, for all sufficiently large~$j$, the
subgraphs $L_j(D_v)$ are pairwise disjoint and each $L_j(A_{uv})$ meets only
$L_j(D_u)$ and $L_j(D_v)$, so trimming a path in each $L_j(A_{uv})$ produces a
$J'$-minor model in $T_j$ in which every mesh vertex of $D_v$ belongs to the
branch set of~$v$.

We also combine this mesh approximation with reserved paths in a local modification
of~$T_j$. Suppose two vertex-disjoint paths in an enlargement of $T_j$ have four
endpoints converging to four distinct points $x+r d_i$ ($i=1,2,3,4$) in cyclic
order around the circle of radius~$r$ about $x\in M$, paired oppositely, and
suppose all their mesh vertices outside a shrinking neighbourhood of $x$ lie on
four truncated lattice rays converging to the straight segments $[x,x+r d_i]$.
Place the excised disc of $J$ at radius $2r$ around $x$ with its four marks at
$x+2r d_i$, extend the four terminal edges radially inward to $x+r d_i$, and let
their arcs enter small terminal discs $D_i$ about $x+r d_i$ from the outward
side. Each incoming segment $[x,x+r d_i]$ avoids every other disc and arc, so
for sufficiently large~$j$ the reserved paths avoid all non-corresponding branch
sets and arc paths; trimming each reserved path between its last contact with one
terminal bag and its first contact with the opposite terminal bag completes a
$K_7$ minor.

Recall from~\cite[\S\S1--2]{HT2018} that a \emph{conforming split} of a vertex
$v$ in a disc system partitions its cyclic neighbourhood into two contiguous
intervals of size at least~$2$ along two incident faces, whereas a
\emph{non-conforming split} assigns four neighbours in cyclic order alternately
to the two new vertices.

\begin{lemma}\label{lem:ht-enlarge}
There exists $j_0\geq4$ such that for every $j\geq j_0$, every Hegde--Thomas
$i$-enlargement~\cite{HT2018} ($1\leq i\leq10$) of $T_j$ with respect to its
facial disc system contains a $K_7$ minor.
\end{lemma}

\begin{proof}
Because every face of $T_j$ is a triangle, two distinct vertices of $T_j$ are
confluent (lie on a common face) if and only if they are adjacent. Checking the
ten enlargement types of~\cite[\S\S1--2]{HT2018}, types~2, 4, 6, 7, 8, and~9 all
require either four vertices on one face or two non-adjacent confluent vertices,
and type~10 requires $T_j$ to be a $6$-vertex prism. Thus only type~1 (a
non-conforming jump $uv$ between non-adjacent vertices), type~3 (a non-conforming
split of one vertex), and type~5 (two conforming splits of adjacent vertices
followed by a non-conforming jump) can occur.

Suppose for a contradiction that $K_7$-minor-free enlargements of $T_j$ exist for
arbitrarily large~$j$. Passing to a subsequence, fix a single enlargement type
along which the modified vertex or vertices converge in the compact surface $M$,
and lift to a Euclidean coordinate chart of radius less than $1/10$ (well below the
least deck displacement~$1$) while fixing the local unit lattice directions. Fix
$r>0$ so that the disc of radius $2r$ around the limit point $x$ lies inside the
chart.

\emph{Type~1 (non-conforming jump $uv$).} If $u$ and $v$ converge to distinct
points of $M$, placing the two marked vertices of Koman's $K_7-e$ template at
those limit points puts $u$ and $v$ inside the two marked bags of the mesh
approximation for large~$j$, and the added edge $uv$ completes $K_7$. Suppose
instead that both $u$ and $v$ converge to~$x$. By lattice symmetry, write
$v-u=(ae+bf)/j$ for two consecutive unit lattice directions $e,f$ at angle
$60^\circ$ and integers $a,b\geq0$ with $a+b\geq2$. Setting $f'=e-f$ (also a unit
lattice vector), we have $v-u=((a+b)e-bf')/j$, so in the basis $(e,f')$ centred
at $u=(0,0)$, vertex $v$ has first coordinate $a+b\geq2$. Take the path
consisting of the lattice ray from $u$ in direction $-e$ (first coordinate
$\leq0$), the jump $uv$, and the ray from $v$ in direction $+e$ (first coordinate
$\geq a+b\geq2$), together with the full lattice line through $u+e/j=(1,0)$ in
directions $\pm f'$ (first coordinate identically~$1$). These two paths are
vertex-disjoint; truncating their four rays upon reaching radius $r$ around $x$
gives limit directions $+e,+f',-e,-f'$ pairing opposite points on the circle of
radius~$r$, so the cut-open template $J$ produces $K_7$ for large~$j$.

\emph{Type~3 (non-conforming split of $v$ into $v_1,v_2$).} Pick four neighbours
$n_1,n_2,n_3,n_4$ in cyclic order around $v$ with $n_1,n_3\in N(v_1)$ and
$n_2,n_4\in N(v_2)$. Form the two disjoint paths $n_1 v_1 n_3$ and $n_2 v_2 n_4$,
and extend each $n_i$ outward along its lattice ray from $v$ up to radius~$r$.
Since $v$ is absent, the four rays are pairwise disjoint and reach radius~$r$ in
cyclic order $(n_1,n_2,n_3,n_4)$ with opposite ends paired, again yielding $K_7$
via~$J$.

\emph{Type~5 (double conforming split plus jump).} Let $uv\in E(T_j)$ have
incident facial triangles $C_1=uvp$ and $C_2=uvq$. A conforming split replaces
$u$ by $u_1,u_2$ along $C_1$ and a conforming split replaces $v$ by $v_1,v_2$
along the face corresponding to $C_2$ so that $u_1v_1$ is kept and $u_2v_2$ is
added (the symmetric case swapping $C_1$ and $C_2$ follows by reflecting across
$uv$). In a chart lift with unit lattice vectors $e,f$ at angle $60^\circ$, place
$u=(0,0)$, $v=e/j$, $p=f/j$, $q=(e-f)/j$, $a=(f-e)/j$, and $b=(2e-f)/j$. In
anticlockwise cyclic order around $u$, the six neighbours are
$(v,p,a,-e/j,-f/j,q)$. Since the split of $u$ cuts along $C_1=uvp$ with
$v\in N(u_1)$ and $p\in N(u_2)$, both intervals having size at least~$2$ forces
$\{v,q\}\subseteq N(u_1)$ and $\{p,a\}\subseteq N(u_2)$. Thus $u_1vq$ remains the
face corresponding to $C_2$, and the cyclic neighbourhood of $v$ is
$(2e/j,(e+f)/j,p,u_1,q,b)$. Cutting along $u_1vq$ with $u_1\in N(v_1)$ and
$q\in N(v_2)$ similarly forces $\{u_1,p\}\subseteq N(v_1)$ and
$\{q,b\}\subseteq N(v_2)$. Hence in all nine block-size combinations, the
enlargement contains the two vertex-disjoint paths
\[
p v_1 u_1 q \qquad\text{and}\qquad a u_2 v_2 b.
\]
Extend $p,a,q,b$ outward along the lattice rays in directions $f$, $f-e$, $e-f$,
and $e$, respectively. In $(e,f)$-coordinates $(\xi,\eta)$ scaled by $j$, these
four rays are
\[
(0,1+k),\qquad (-1-k,1+k),\qquad (1+k,-1-k),\qquad (2+k,-1)\qquad (k\geq0).
\]
They are pairwise disjoint (comparing the first coordinate $\xi=0$, $\xi\leq-1$,
and $\xi\geq1$, and separating the last two rays by $\xi+\eta=0$ versus
$\xi+\eta\geq1$) and avoid $u=(0,0)$ and $v=(1,0)$ (where $\eta=0$). Their limit
angles around radius~$r$ are $0^\circ$ ($b$), $60^\circ$ ($p$), $120^\circ$
($a$), and $300^\circ$ ($q$), so the cyclic order is $(b,p,a,q)$ and the two
paths join opposite points. Applying the cut-open template $J$ gives $K_7$ for
large~$j$, a contradiction.
\end{proof}

\begin{theorem}\label{thm:klein-triang}
There exists a finite simple $4$-connected triangulation $T$ of the Klein bottle
such that every weakly $4$-connected graph containing $T$ as a minor either embeds
in the Klein bottle or contains a $K_7$ minor. In particular, no weakly
$4$-connected $K_7$-minor-free graph with minimum degree at least~$7$ contains $T$
as a minor.
\end{theorem}

\begin{proof}
Set $T=T_{j_0}$ from Lemma~\ref{lem:ht-enlarge}. Let $G$ be a weakly $4$-connected
graph with $T\preceq G$. Because $T$ is weakly $4$-connected and its facial
triangles form a disc system $\mathcal D$, Theorem~2.1 of Hegde and
Thomas~\cite{HT2018} implies that either $G$ contains some $i$-enlargement of $T$
as a minor, or $\mathcal D$ admits a \emph{locally planar extension} into~$G$.
In the first case Lemma~\ref{lem:ht-enlarge} gives $K_7\preceq G$. In the second
case, there is a conforming expansion $T_0$ of $T$ and a subdivision $S\subseteq G$
of $T_0$ whose induced disc system $\mathcal D_0$ is locally planar in $G$.
Realising each conforming split inside a small disc around its split vertex on $M$
embeds $T_0$ (and hence $S$) on $M$ with the cycles of $\mathcal D_0$ as its exact
face boundaries; local planarity then embeds all $S$-bridges assigned to each face
cycle $C\in\mathcal D_0$ simultaneously inside a closed disc bounded by $C$,
yielding an embedding of $G$ on~$M$. Finally, every simple graph on $n\geq3$
vertices embedded on the Klein bottle has at most $3n$ edges, contradicting
$\delta(G)\geq7$.
\end{proof}

\begin{remark}
While Lemma~\ref{lem:ht-enlarge} obtains $j_0\geq4$ conceptually by compactness on
the flat Klein bottle~$M$, the enlargement conclusion already holds at $j=4$:
every type-$1$, type-$3$, and type-$5$ enlargement of the $32$-vertex
triangulation $T_4$ contains a $K_7$ minor (so $T=T_4$ directly witnesses
Theorem~\ref{thm:klein-triang}), as certified by explicit branch sets in the
companion Lean~4 formalisation.
\end{remark}

\begin{corollary}\label{cor:klein-tangle}
There exists an integer $\theta_{N_2}\geq1$ such that no seven-connected
$K_7$-minor-free graph contains a minor whose underlying simple graph is the
underlying simple graph of a loopless $2$-cell embedded multigraph on $N_2$ of
representativity or respectful tangle order at least~$\theta_{N_2}$.
\end{corollary}

\begin{proof}
Apply Theorems~23 and~25 of Dvo\v r\'ak and Thomas~\cite{DT2014} to the fixed
triangulation $T$ of Theorem~\ref{thm:klein-triang} to obtain $\theta_{N_2}$ such
that every simple $2$-cell embedded graph on $N_2$ of representativity at least
$\theta_{N_2}$ contains $T$ as a minor. Let $C$ be a loopless $2$-cell embedded
multigraph on $N_2$ whose underlying simple graph is a minor of a seven-connected
$K_7$-minor-free graph~$G$. A respectful tangle of order at least $\theta_{N_2}$
in $C$ forbids noncontractible $C$-normal curves meeting fewer than $\theta_{N_2}$
vertices, so in either case $C$ has representativity at least $\theta_{N_2}$. Let
$C^*$ be the simple $2$-cell embedded graph on $N_2$ obtained by subdividing every
edge of $C$ once. Any noncontractible $C^*$-normal curve meeting $k$ vertices can
be pushed locally off each visited subdivision vertex to an original endpoint
(and shortcut at repeated points), giving a noncontractible $C$-normal curve with
at most $k$ contacts; hence $C^*$ has representativity at least $\theta_{N_2}$
and therefore contains $T$ as a minor. Since every vertex of $T$ has degree~$6$,
no branch set of a $T$-minor model in $C^*$ can consist solely of a degree-$2$
subdivision vertex. Discarding all subdivision vertices from every branch set
leaves nonempty connected branch sets in the underlying simple graph of $C$ with
all adjacencies preserved (any witness edge at a subdivision vertex connects its
other original endpoint in that bag to the neighbouring bag). Thus $T\preceq G$,
contradicting Theorem~\ref{thm:klein-triang}.
\end{proof}

\subsection{Vortex surgery preserving an embedded core}\label{subsec:vortex}

On the projective plane (and later on the sphere in Section~\ref{sec:high-tangle}),
we need to remove the vortices of a Dvo\v r\'ak--Thomas Theorem~28 arrangement
while preserving a literal embedded core whose respectful tangle remains conformal
with the original host tangle.

Before stating the surgery proposition, we note a geometric convenience for
nested zones in a $2$-cell embedded graph $H$ on $\Sigma\in\{S_0,N_1\}$ with a
respectful tangle $\mathcal T$ of order~$\theta$. Every boundary vertex or edge
of a $t$-zone lies within distance~$4$ of an incident interior face, so applying
Dvo\v r\'ak--Thomas Lemma~33 with successive radius parameters increasing by~$7$
produces strictly nested cycle-bounded zones whose open discs contain the
preceding closed discs (using the uniqueness of contractible discs on $N_1$, and
using a single far edge at distance~$\theta$ from the centre via Lemma~26 to fix
the exterior on~$S_0$).

\begin{lemma}\label{lem:single-vortex-surgery}
Let $c$ be the universal constant of~\cite[Lemma~31]{TW2022}, let
$s\geq 12\cdot 18^2+c$ and $p\geq1$, and set $\theta_*=\max\{2s,p,18\}$.
Suppose $H_0$ is a simple $2$-cell embedded collar in a closed disc $\Delta$
bounded externally by a cycle $C_s$, with a single inner distinguished face
containing a society $(G_0,\Omega_0)$ meeting $H_0$ only in $\Omega_0$ and
having either $|\Omega_0|\leq3$ or Dvo\v r\'ak--Thomas vortex depth at most~$p$,
and suppose $H_0$ contains $s$ strictly nested cycles $C_1,\dots,C_s$ enclosing
that inner face. If $G_{\mathrm{disc}}=G_0\cup H_0$ has no $K_7$ minor, then
there exist a cycle $C'$ of $H_0$ enclosing the inner face and a vertex
separation $(U,V)$ of order at most $12\theta_*(18-1)$ of the interior subgraph
$G_{\mathrm{in}}\subseteq G_{\mathrm{disc}}$ (consisting of $G_0$ together with
all edges of $H_0$ drawn in the closed disc $\Delta'\subseteq\Delta$ bounded by
$C'$, excluding chords of $C'$ drawn in $\Delta\setminus\Delta'$) such that
$V(C')\subseteq U$ and the society $(G_{\mathrm{in}}[U\setminus V],\Omega')$,
where $\Omega'$ inherits the cyclic order of $V(C')\setminus V$ along $C'$,
admits a vortex-free disc rendition.
\end{lemma}

\begin{proof}
If $|\Omega_0|\leq3$, the distinguished inner face is not a vortex: taking
$C'=C_s$, $U=V(G_{\mathrm{disc}})$, and $V=\varnothing$ already leaves a
vortex-free disc rendition of $(G_{\mathrm{disc}},V(C_s))$ in which the inner
face is a single cell of size at most~$3$ and every edge of $H_0$ is a thin
two-node cell.

Assume now that $|\Omega_0|\geq4$. Represent each edge of $H_0$ by a thin
two-node cell with its lens on the inside of $C_s$ and route the disc boundary
trace along the outer side of every $C_s$-edge lens. This gives a cylindrical
rendition of $(G_{\mathrm{disc}},V(C_s))$ in the sense
of~\cite[Definitions~12--14, 19 and~25]{TW2022} whose boundary circle meets the
drawing exactly in $V(C_s)$ in cyclic order, with grounded nested cycles
$C_1,\dots,C_s$. Moreover, the transaction depth of $(G_0,\Omega_0)$
in~\cite[\S2.1, after Proposition~17]{TW2022} coincides with its
Dvo\v r\'ak--Thomas vortex depth (enlarging two disjoint boundary segments to
complementary intervals gives one inequality, and trimming paths from last
contact in one interval to first contact in the other gives the reverse), and is
therefore at most~$p\leq\theta_*$.

Inside the collar, choose an $s$-nest $(C'_1,\dots,C'_s)$ of grounded cycles
minimising the lexicographic sequence of pairs
$(\text{closed node count},\text{open node count})$ for the successive discs
bounded by $C'_1,\dots,C'_s$, specialising~\cite[Theorem~27 and
Lemma~28]{TW2022} to our literal collar. Changing which side of a thin edge-cell
lens a trace uses fixes all vertices and crosses no other node or vortex, so
both closed and open node counts (and nesting) are invariant under lens shifts;
any inward detour either cuts off a boundary vertex (dropping the closed node
count) or bypasses a single collar edge via an internal vertex of the simple
collar (keeping the closed count fixed while strictly reducing the open count).
Setting $C'=C'_s$ and restricting by edge ownership to the interior society
$(G_{\mathrm{in}},\Omega)$ inside the closed disc $\Delta'$ bounded by $C'$
(keeping $C'$-edge lenses inside and all exterior chords outside) therefore
produces a $\theta_*$-tight rendition: a smaller nest inside $G_{\mathrm{in}}$
would yield a smaller nest in the original collar.

In~\cite[Definition~1]{TW2022}, the shallow vortex grid $S_r$ consists of
$P_r\square C_{4r}$ with both diagonals added in each successive disjoint
four-vertex block of one end cycle, and $K_7\preceq S_{18}$
by~\cite[\S\S1.3 and~3.4]{TW2022}. Applying~\cite[Lemma~31]{TW2022} to
$(G_{\mathrm{in}},\Omega)$ (with vortex depth at most $\theta_*$, nest length
$s\geq 12\cdot 18^2+c$, and $18\leq\theta_*$) therefore cannot produce an
$S_{18}$ minor, so it yields a vertex separation $(U,V)$ of $G_{\mathrm{in}}$ of
order at most $12\theta_*(18-1)$ with $V(C')=\Omega\subseteq U$ (equivalently
$\Omega\cap V\subseteq U\cap V$) such that $(G_{\mathrm{in}}[U\setminus V],\Omega')$
admits a vortex-free disc rendition.
\end{proof}

\begin{proposition}\label{prop:vortex-cut}
Fix the constants $k_0\geq0$ and $p_0\geq1$ of Dvo\v r\'ak--Thomas
Theorem~28~\cite{DT2014} for $M=K_7$. For every integer $a\geq0$, there exist
constants $a_1(a),u_1(a),b_1(a)\geq0$, and for every $h\geq1$ there exists
$b_0(a,h)\geq1$, with the following property. Suppose $G$ is a seven-connected
$K_7$-minor-free graph, $\mathcal T$ is a tangle in $G$, and an arrangement
satisfying Theorem~28 on $\Sigma\in\{S_0,N_1\}$ is given for $\mathcal T$ with
exceptional set $A_0$ of size at most~$a$, whose linked skeleton carries a
respectful tangle of order at least $b_0(a,h)$ conformal with $\mathcal T-A_0$
(in the natural linked-cell model) and has distinct vortex faces at pairwise
tangle distance at least $b_0(a,h)$. Then there exist disjoint sets
$A_1,W\subseteq V(G)$ with $A_0\subseteq A_1$ and $|A_1|\leq a_1(a)$ such that:
\begin{enumerate}
\item $G[W]$ embeds in $\Sigma$ and contains a connected, $2$-cell embedded
subgraph $Q$ with a respectful tangle of order at least~$h$ conformal with
$\mathcal T-A_0$ for the literal inclusion of~$Q$;
\item all edges of $G$ between $W$ and $V(G)\setminus(W\cup A_1)$ have their
$W$-endpoint in a single set $T\subseteq W$ of size at most $u_1(a)$; and
\item there exist a set $A_{\mathrm{maj}}\subseteq A_0$ of size at most~$2$ on
$S_0$ (and $0$ on $N_1$) and at most $b_1(a)$ designated faces of $Q$ such that
every closed disc in $\Sigma$ bounded by a cycle of $Q$ avoiding the open
interiors of the designated faces forms a genuine disc portion of
$G-A_{\mathrm{maj}}$ (every edge of $G-A_{\mathrm{maj}}$ incident with a strict
interior vertex lies in the disc drawing of~$Q$, with chords between boundary
vertices permitted outside).
\end{enumerate}
\end{proposition}

\begin{proof}
We may assume $h\geq4$. Let $c$ be the universal constant
of~\cite[Lemma~31]{TW2022}, fix $s\geq 12\cdot 18^2+c$, and set $R=4+7s$ and
$b=k_0+2a|E(K_7)|$. Apply Dvo\v r\'ak--Thomas Lemma~32~\cite{DT2014} with the
spacing function
\[
f(t)=(12t+2)(b+1)+2R+20,
\]
and let $t_a\geq2$ bound its output radius parameter across $\Sigma\in\{S_0,N_1\}$.
Define recursively $p^{(0)}=p_0$, $p^{(j+1)}=3t_a+4p^{(j)}$, and $p_a=p^{(b)}$,
and set $\theta_*=\max\{2s,p_a,18\}$.

\medskip\noindent\emph{Stage~1: Extending vortices and exposing a literal skeleton.}
In the degenerate case $b=0$ (so $a=k_0=0$), every cell is already linked and no
extension or surgery is needed; the seven-connectivity check below gives
$A_1=A_{\mathrm{maj}}=T=\varnothing$, zero designated faces, and $W=V(G)$ with
$Q=G$. Otherwise, for $b_0(a,h)$ above the threshold of Lemma~32, Lemma~32
selects $n\leq b$ society representatives (including all original distinguished
vortices) at pairwise distance at least $f(t)$ for some $2\leq t\leq t_a$, such
that every non-major apex in $A_0$ has all its neighbours outside $A_0$ inside
societies at distance strictly less than $t$ from these $n$ representatives,
while the set $A_{\mathrm{maj}}\subseteq A_0$ of major apices has size at most~$2$
on $S_0$ and $0$ on $N_1$ (one less than the apex number of $K_7$ on~$\Sigma$).
If $n=0$, no surgery is needed and the same skeleton check below gives $A_1=A_0$,
$W=V(G)\setminus A_0$, $T=\varnothing$, zero designated faces, and $Q=G[W]$.

Assume now that $1\leq n\leq b$. Perform the $t$-extensions on the $n$ selected
representatives in the order of the proof of Dvo\v r\'ak--Thomas
Lemma~36~\cite{DT2014}, stopping immediately before the final triangle cleanup.
At step $j+1$ ($0\leq j<n$), Lemma~35 takes a tangle-central segregation with
$p^{(j)}$-vortices, conformal respectful order at least $18t+20p^{(j)}+2$, and
spacing greater than $12t+2$; each extension reduces both order and remaining
spacings by at most $12t+2$, absorbs all small cells within distance $t$ of its
representative, leaves unchanged cells linked, and produces a vortex of depth at
most $3t+4p^{(j)}\leq 3t_a+4p^{(j)}=p^{(j+1)}$. Choosing $b_0(a,h)$ large enough to pay all
$n\leq b$ losses while remaining above $18t_a+20p_a+2$, we obtain $n$ separated
vortex faces, each bounded by a cycle and pairwise at tangle distance greater
than $2R+10$, absorbing all neighbours of non-major apices off~$A_0$.

At this point the linked skeleton $H$ of the extended segregation is literally a
simple subgraph of $G-A_0$. Indeed, if any surviving linked cell had an interior
vertex, its boundary of size at most~$3$ together with the at most~$2$ major
apices would form a cut of size at most~$5$ separating that interior from the
rest of $H$ (which has vertices outside the cell boundary by high respectful
order), contradicting seven-connectivity of $G$. Hence every surviving linked
cell has empty interior and is a complete graph on its boundary; since cells are
edge-disjoint, no parallel edges arise in $H$, and every edge of $H$ is
represented by itself in the natural linked-cell model. Conformality of the
respectful tangle of $H$ with $\mathcal T-A_0$ (for the literal inclusion of $H$)
follows directly from Lemma~35(2) and transitivity.

\medskip\noindent\emph{Stage~2: Clearing disjoint collars and applying single-vortex surgery.}
About the $i$-th extended vortex face ($1\leq i\leq n$), apply Lemma~33 with
successive parameters $2,2+7,\dots,2+7s$ to build $s+1$ strictly nested
cycle-bounded zones with boundary cycles $C_{i,1},\dots,C_{i,s+1}$, where the
outer disc of $C_{i,s+1}$ is an $R$-zone. These $n$ outer closed discs are
pairwise disjoint: if two closed discs $\Delta_i$ and $\Delta_j$ met, then
either their boundary cycles shared a vertex, or else their boundary cycles were
disjoint and (by connectedness of the two discs and their boundaries) at least
one boundary cycle lay wholly inside the other closed disc; in either case some
boundary vertex of one disc lay in the other closed disc, placing their face
centres within distance $(R+4)+(R+4)=2R+8$ by the triangle inequality and
contradicting spacing greater than $2R+10$. Clear the $n$ outer $R$-zones from
$H$ in turn using Lemma~34 (each clearing preserves $R$-zone status of the
remaining disjoint discs since distances between surviving atoms do not
increase), obtaining a $2$-cell embedded subgraph $Q\subseteq H$ with respectful
order reduced by at most $b(4R+2)$ and still conformal with $\mathcal T-A_0$ via
literal edges. Choosing $b_0(a,h)$ large enough ensures $Q$ has respectful order
at least~$h$.

Inside each closed disc bounded by $C_{i,s}$ ($1\leq i\leq n$), let $H_{0,i}$ be
the subgraph of $H$ formed by all literal edges drawn inside or on $C_{i,s}$
(leaving any exterior chord of $C_{i,s}$ outside), and let $G_{\mathrm{disc},i}$
be the union of $H_{0,i}$ with the $i$-th distinguished vortex society. Applying
Lemma~\ref{lem:single-vortex-surgery} independently to each
$G_{\mathrm{disc},i}$ (with $p=p_a$) produces a nested collar cycle $C'_i$ of
$H_{0,i}$ enclosing the $i$-th vortex face and a vertex separation $(U_i,V_i)$
of the interior subgraph $G_{\mathrm{in},i}$ of order at most
$12\theta_*(18-1)$ such that $V(C'_i)\subseteq U_i$ and
$(G_{\mathrm{in},i}[U_i\setminus V_i],\Omega'_i)$, where
$\Omega'_i$ inherits the cyclic order of $V(C'_i)\setminus V_i$ along $C'_i$,
admits a vortex-free disc rendition.

\medskip\noindent\emph{Stage~3: Gluing the embedded core and bounding contacts.}
For each $1\leq i\leq n$, glue the vortex-free rendition of
$(G_{\mathrm{in},i}[U_i\setminus V_i],\Omega'_i)$ into the closed disc of $C'_i$
by a disc homeomorphism matching $\Omega'_i$ in cyclic order (reflecting the
local disc if necessary), place $U_i\cap V_i$ into $A_1$, and discard
$V_i\setminus U_i$. Because every modification stays strictly inside the discs
bounded by $C_{i,s+1}$, every literal edge of $Q$ survives untouched, as does
every exterior chord of $C'_i$ joining two vertices of $\Omega'_i$.

Including $A_0$ in $A_1$, we have
\[
|A_1|\leq a_1(a):=a+12b\theta_*(18-1).
\]
Let $W$ be the union of the surviving rendition nodes across all glued
vortex-free discs and all surviving vertices of the exterior drawing (including
each annulus between $C'_i$ and $C_{i,s+1}$). Every edge of $G[W]$ is either an
unchanged exterior edge (drawn outside the discs of $C'_i$) or an edge of some
$G_{\mathrm{in},i}[U_i\setminus V_i]$; each edge of the latter type joins two
nodes of a unique cell of the glued vortex-free rendition, whose boundary has at
most three nodes and therefore accommodates all actual edges among its boundary
nodes inside its open cell disc without crossings. Thus $G[W]$ embeds in
$\Sigma$, extending the $2$-cell embedding of~$Q$, establishing~(1). Every
component of $G-(A_1\cup W)$ lies either strictly inside a single retained cell
(so it has at most three neighbours in $W$) or inside a discarded strict shore
$V_i\setminus U_i$ (which has no neighbour in $W$ because all exterior contacts
of $G_{\mathrm{in},i}$ lie in $V(C'_i)\subseteq U_i$ and
$U_i\cap V_i\subseteq A_1$). Since $Q$ has respectful order at least~$4$,
$|W|\geq4$. Lemma~\ref{lem:low-contact}(2) now yields a contact set
$T\subseteq W$ of size at most $u_1(a):=291\cdot 2^{a_1(a)}$ establishing~(2).
Finally, designating the $n\leq b=:b_1(a)$ cleared faces of $Q$ bounded by
$C_{1,s+1},\dots,C_{n,s+1}$ establishes~(3): all non-major apex neighbours, all
newly deleted vertices $A_1\setminus A_0$, and all vortices and retained/discarded
cell interiors lie strictly inside those $n$ closed discs, whereas every
surviving linked cell of $H$ outside them has empty interior and supplies only
literal edges of~$Q$.
\end{proof}

\subsection{The projective plane and sphere-only high-order tangles}\label{subsec:proj}

We now show that no seven-connected $K_7$-minor-free graph can support a high-order
embedded core on the projective plane $N_1$. First we root $K_5$ minors inside an
embedded projective graph at five terminals escaping a metric ball.

\begin{lemma}\label{lem:proj-root}
Fix $d_0\geq5$ and $\lambda\geq d_0+20$. There exists $\theta_0=\theta_0(d_0,\lambda)$
with the following property. Let $F$ be a simple connected $2$-cell embedded graph
on $N_1$ with a respectful tangle $\mathcal T$ of order at least $\theta_0$, and
let $x\in V(F)$. Suppose $\Delta_0$ is a zone about $x$ containing every vertex
at distance at most $d_0$ from $x$ in its open interior, $\Delta_*$ is a
$\lambda$-zone about $x$, and there are $15$ pairwise disjoint concentric cycles
of $F$ strictly between $\partial\Delta_0$ and $\partial\Delta_*$. If a set $Y$
of vertices at distance at most $d_0$ from $x$ admits six pairwise disjoint paths
in $F\cap\Delta_*$ (the subgraph of $F$ drawn in $\Delta_*$) to
$\partial\Delta_*$, then $F$ contains a $K_5$-minor model rooted at five
distinct vertices of $Y$ and avoiding a sixth vertex of $Y$.
\end{lemma}

\begin{proof}
Recall that a subset $X$ of size $r$ in a graph with a tangle of order greater
than $r$ is \emph{free} if no small side of a separation of order less than $r$
contains all of $X$. Trim the six paths at their first contacts on
$\partial\Delta_*$. Applying Lemma~\ref{lem:annulus} with $t=s=6$ (using the
$t+s+3=15$ concentric cycles) produces six pairwise disjoint paths from six
distinct vertices of $Y$ to $\partial\Delta_*$ and six concentric cycles
$C_1,\dots,C_6$ (ordered outward) in the open annulus between $\partial\Delta_0$
and $\partial\Delta_*$, each meeting each path in a nonempty path.

Clear the innermost cycle $C_1$ from $F$ (retaining its boundary $C_1$) by
Dvo\v r\'ak--Thomas Lemma~34. Because $C_1$ encloses $\Delta_0$ and lies inside
$\Delta_*$, it bounds a $\lambda$-zone; the resulting $2$-cell embedded graph
$F'$ has respectful order at least $\theta_0-(4\lambda+2)$. Choose five of the
six paths, let $u_1,\dots,u_5$ be their first contacts with $C_1$, keep their
prefixes inside $C_1$ (which meet $F'$ only at $\{u_1,\dots,u_5\}$), and keep
their tails in $F'$ from $u_1,\dots,u_5$ to $\partial\Delta_*$. The starting
vertex of the sixth path lies strictly inside $C_1$ and avoids all five paths.

We claim that $\{u_1,\dots,u_5\}$ is free in $F'$. Suppose a separation of $F'$
of order at most~$4$ had $\{u_1,\dots,u_5\}$ on its small side. One of the five
disjoint tails avoids the separator and therefore lies entirely on the small side.
By the radial-cycle characterisation of Liu and Thomas~\cite[Theorem~5.2]{LT2019},
some simple cycle $R$ of the radial drawing of $F'$, meeting $F'$ in at most~$4$
separator vertices, encloses the first edge (and hence the entire tail) inside its
unique contractible disc on $N_1$. One of the five outer cycles $C_2,\dots,C_6$
avoids the separator and therefore avoids $R$. Because the tail starts inside
this outer cycle and ends outside it on $\partial\Delta_*$, the radial cycle $R$
cannot lie inside the outer cycle; hence the closed disc bounded by $R$ contains
the entire closed disc of that outer cycle, and $R$ uses only unchanged faces of
$F$. In the original tangle metric of $F$, this places the outer endpoint of the
tail (on $\partial\Delta_*$) at distance at most~$5$ from $x$ (since a radial
cycle through at most~$4$ graph vertices has radial length at most~$8$, giving
Dvo\v r\'ak--Thomas distance at most~$5$), contradicting that every vertex at
distance at most $d_0\geq5$ lies inside $\Delta_0$. Thus $\{u_1,\dots,u_5\}$ is
free in~$F'$.

Let $\eta=\eta(N_1,11,25)$ be the threshold of Liu and
Thomas~\cite[Theorem~5.8]{LT2019}. By Dvo\v r\'ak--Thomas Lemma~26, some edge
$e^*$ of $F'$ lies at distance equal to the respectful order of $F'$ from the
cleared face bounded by $C_1$. Take a path $P$ in $F'$ from $u_1$ to an endpoint
$z$ of $e^*$. Consecutive edges along $P$ change the distance to the cleared face
by at most~$8$, so for $\theta_0$ sufficiently large we may select ten edges
$e_1,\dots,e_{10}$ along $P$ at distance levels spaced by at least $\eta+20$ from
one another and from both $u_1$ and $z$. Then any faces $f_1,\dots,f_{10}$
incident with $e_1,\dots,e_{10}$ are pairwise at distance at least $\eta$ from
one another and from the cleared face (in both the Dvo\v r\'ak--Thomas and
Liu--Thomas metrics, which differ by at most~$1$). Moreover, the two endpoints of
each $e_j$ form a free pair in $F'$: if a separation of order at most~$1$ put
both endpoints on its small side, then $e_j$ would lie in the disc of a radial
cycle meeting $P$ in at most one separator vertex (deleting $e_j$ splits $P$ into
two vertex-disjoint subpaths to $u_1$ and $z$, at least one of which avoids that
single separator vertex), so either $u_1$ or $z$ would connect to $e_j$ inside
that disc without crossing the radial cycle, placing $e_j$ within distance~$2$
of $u_1$ or $z$, a contradiction.

Place a closed disc inside the cleared face of $C_1$ meeting $F'$ exactly at
$u_1,\dots,u_5$ in cyclic order, and place a small closed disc inside each $f_j$
meeting $F'$ exactly at the two endpoints of $e_j$ ($1\leq j\leq10$). To verify
topological feasibility for Liu--Thomas Theorem~5.8, start from the cellular
triangulation of $N_1$ by $K_6$ on $\{\infty\}\cup\mathbb{Z}/5\mathbb{Z}$ with
faces $(\infty,i,i+1)$ and $(i,i+1,i+3)$. Removing the open star of $\infty$
leaves an embedding of $K_5$ in a M\"obius band meeting the boundary circle
precisely at its five vertices in cyclic order (pushing the five rim edges
slightly into the interior while keeping their endpoints on the boundary, and
relabelling them to match the cyclic order of $u_1,\dots,u_5$). Cut each of the ten edges of this $K_5$ across a small
disc, assigning each cut half-edge to its incident $K_5$-vertex; the five
resulting stars have pairwise disjoint disc neighbourhoods meeting the eleven
discs exactly at the prescribed contacts. Transporting these eleven discs onto
our actual eleven discs in $N_1$ by an ambient homeomorphism matching boundary
cyclic orders certifies feasibility. Liu--Thomas Theorem~5.8 therefore supplies
five pairwise disjoint connected subgraphs of $F'$ realising the prescribed
contacts, so the ten edges $e_1,\dots,e_{10}$ join all ten pairs among them.
Attaching the five disjoint prefixes inside $C_1$ yields a $K_5$-minor model in
$F$ rooted at five vertices of $Y$ and avoiding the sixth starting vertex.
\end{proof}

\begin{proposition}\label{prop:proj-core}
For all integers $a,u\geq0$ there exists an integer $L(a,u)\geq1$ such that if
$G$ is a $K_7$-minor-free graph with $\delta(G)\geq7$, $F\subseteq G$ is a
connected subgraph $2$-cell embedded on $N_1$, $A\subseteq V(G)\setminus V(F)$
has size at most~$a$, and $T\subseteq V(F)$ has size at most~$u$ such that every
edge of $G$ incident with $V(F)\setminus T$ either belongs to $F$ or joins
$V(F)\setminus T$ to $A$, then every respectful tangle of $F$ has order less than
$L(a,u)$.
\end{proposition}

\begin{proof}
Fix $d_0\geq5$ at least the threshold $\eta(K_6,N_1)$ of Dvo\v r\'ak--Thomas
Theorem~27 for $K_6$ on $N_1$, and set $\lambda=d_0+115$. Suppose $F$ carries a
respectful tangle of order~$\theta$ exceeding $\theta_0(d_0,\lambda)$ from
Lemma~\ref{lem:proj-root} and large enough to build $\lambda$-zones via
Lemma~33. No vertex $v\in A$ can have six neighbours in $F$ at pairwise tangle
distance at least $d_0$, as Theorem~27 would root a $K_6$ minor at them and $v$
would complete $K_7$. By maximal packing, for each $v\in A$ the set $N_G(v)\cap V(F)$
is covered by at most five closed metric balls of radius $d_0$ in $F$.

For each unordered pair $\{v,w\}\subseteq A$, intersect $N_G(v)\cap N_G(w)\cap V(F)$
with the at most five radius-$d_0$ balls covering $N_G(v)\cap V(F)$; this yields
at most $5\binom{a}{2}$ common-neighbour groups $Y$, each contained in some
closed radius-$d_0$ ball about a centre $x\in V(F)$. For each group $Y$ (with its
centre $x$), apply Dvo\v r\'ak--Thomas Lemma~33 with parameters $t_j=d_0+1+7j$
($0\leq j\leq16$): the innermost zone $\Delta_0$ (radius $d_0+3$) contains the
entire closed ball of radius $d_0$ strictly in its open interior, the boundaries
for $1\leq j\leq15$ give $15$ pairwise disjoint concentric cycles, and the outer
zone $\Delta_*$ has radius $t_{16}+2=d_0+115=\lambda$. (The zones for different
groups may overlap.) If some group $Y$ admits six pairwise disjoint paths in
$F\cap\Delta_*$ to $\partial\Delta_*$, then Lemma~\ref{lem:proj-root}
provides a $K_5$ minor in $F$ rooted at five vertices of $Y$ and avoiding a sixth
vertex $y_6\in Y$; adjoining $\{v\}$ and $\{w\}$ (merging $y_6$ into $\{v\}$ if
$vw\notin E(G)$) gives a $K_7$ minor in $G$, a contradiction.

Hence for every group $Y$, Menger's theorem supplies a separator $Z_Y$ of size at
most~$5$ in $F\cap\Delta_*$ separating $Y$ from $\partial\Delta_*$.
Delete from $F$ every vertex in a component of $(F\cap\Delta_*)-Z_Y$
that meets $Y\setminus Z_Y$ (every such vertex lies within original distance
$\lambda$ of $x$, and its neighbours in $F$ outside the deleted components lie in
$Z_Y$). Perform this deletion for all at most $5\binom{a}{2}$ groups, leaving a
subgraph $F_0\subseteq F$, and let $S=(T\cap V(F_0))\cup\bigcup_Y (Z_Y\cap V(F_0))$.
Then $|S|\leq\sigma:=u+25\binom{a}{2}$. Every vertex $w\in V(F_0)\setminus S$
retains all its $F$-neighbours (so it sees at most one vertex of $A$, since no
common-neighbour group survives outside $S$) and has no neighbours outside
$V(F)\cup A$. Because $\delta(G)\geq7$, every vertex of $V(F_0)\setminus S$ has
degree at least~$6$ in $F_0$, and degree at least~$7$ if it has no neighbour in
$A$. Since $F_0$ is a simple graph embedded on $N_1$, Euler's bound gives
$2|E(F_0)|\leq 6|V(F_0)|$, whence
\[
\sum_{w\in V(F_0)\setminus S}(\deg_{F_0}(w)-6)
\leq \sum_{w\in S}(6-\deg_{F_0}(w)) \leq 6|S|\leq 6\sigma.
\]
Consequently at most $6\sigma$ vertices of $V(F_0)\setminus S$ have no neighbour
in~$A$.

It follows that the entire vertex set $V(F)$ is covered by at most $5a$ closed
balls of radius $\lambda$ (enlarging the at most $5a$ balls from radius $d_0$ to
$\lambda$, which share the same centres as all groups $Y$ and therefore cover
both $N_G(A)\cap V(F)$ and every deleted group component) together with at most
$7\sigma$ singletons (for $S$ and the non-$A$-adjacent vertices of
$F_0\setminus S$). Assign each vertex of $F$ to one
of these covering sets (viewing singletons as balls of radius~$0$). Since $F$ is
connected, the auxiliary graph joining two nonempty covering classes whenever an
edge of $F$ connects them is connected; since adjacent vertices of $F$ lie at
tangle distance at most~$4$, the centres of adjacent classes lie at distance at
most $2\lambda+4$. Therefore every two vertices of $F$ have tangle distance at
most $(5a+7\sigma+1)(2\lambda+4)$. On the other hand, Dvo\v r\'ak--Thomas
Lemma~26 supplies an edge at distance $\theta$ from any vertex of $F$, and its
endpoints lie at distance at least $\theta-4$. Taking $L(a,u)$ larger than both
$(5a+7\sigma+1)(2\lambda+4)+4$ and the fixed zone/Lemma~\ref{lem:proj-root}
threshold completes the proof.
\end{proof}

We can now exclude a fixed projective-plane triangulation and force all
sufficiently rich Theorem~28 arrangements onto the sphere.

\begin{theorem}\label{thm:proj-triang}
There exists a finite simple triangulation $P$ of the projective plane such that
every seven-connected graph containing $P$ as a minor contains a $K_7$ minor.
Consequently, there exists $R_1\geq1$ such that no seven-connected
$K_7$-minor-free graph has a projective-plane minor of representativity at
least~$R_1$.
\end{theorem}

\begin{proof}
We first set the threshold parameters. Using the functions $a_1,u_1,b_0$ of
Proposition~\ref{prop:vortex-cut}, $L$ of Proposition~\ref{prop:proj-core}, and
$\theta_{N_2}$ of Corollary~\ref{cor:klein-tangle}, choose for each $a\geq0$ an
integer $h(a)>\max\{a_1(a)+u_1(a)+3,\,L(a_1(a),u_1(a))\}$, and let $\varphi(a)$
be a nondecreasing positive majorant of $\max\{b_0(a,h(a)),\theta_{N_2}\}$.
Dvo\v r\'ak--Thomas Theorem~28 for $M=K_7$ and $\varphi$ returns constants
$\Theta_0>\alpha\geq0$; set
\[
\Theta=\max\Bigl\{\Theta_0,\,\max_{0\leq a\leq\alpha}(a_1(a)+u_1(a))+1\Bigr\}
\qquad\text{and}\qquad b=3(\Theta-1).
\]

We next construct a finite simple triangulation $P$ of $N_1$ such that for every
$Z\subseteq V(P)$ of size at most~$b$, the graph $P-Z$ has a unique non-planar
component. Take a sequence of successively finer simplicial subdivisions of a
fixed triangulation of $N_1$ whose maximum face diameter tends to~$0$. If
infinitely many terms became planar after deleting at most~$b$ vertices, pass to
a subsequence along which the deleted sets converge to a finite set $X\subset N_1$
of size at most~$b$. Embed $K_5$ on $N_1\setminus X$ (by moving $X$ off a fixed
embedding of $K_5$ via an ambient homeomorphism), choose small disjoint closed
discs about its vertices and disjoint edge arcs avoiding $X$ by positive
clearance, and approximate them by closed mesh triangles just as in
Subsection~\ref{subsec:klein}; for sufficiently small face diameter this yields
a $K_5$ minor disjoint from the deleted set, contradicting planarity. Uniqueness
of the non-planar component follows because if $H_1,H_2$ were disjoint non-planar
subgraphs of $P$ on $N_1$, then $H_1$ would contain a one-sided simple closed
curve $C$ (otherwise $H_1$ would lift to the spherical double cover of $N_1$ and
be planar); cutting $N_1$ along $C$ leaves an open disc containing $H_2$, a
contradiction.

Suppose for a contradiction that a seven-connected $K_7$-minor-free graph $G$
contains $P$ as a minor, and fix a $P$-minor model in $G$. For every separation
$(A,B)$ of $G$ of order less than~$\Theta$, let $Z(A,B)\subseteq V(P)$ be the set
of vertices of $P$ whose branch sets meet $V(A)\cap V(B)$. Since
$|Z(A,B)|\leq\Theta-1\leq b$, the graph $P-Z(A,B)$ has a unique non-planar
component, whose connected image in $G-(V(A)\cap V(B))$ lies entirely inside one
strict shore of $(A,B)$. Orienting $(A,B)$ so that this image lies in $B\setminus A$
defines a tangle $\mathcal T$ of order~$\Theta$ in $G$: for any three small
separations $(A_i,B_i)$, the union $Z=\bigcup_{i=1}^3 Z(A_i,B_i)$ has size at
most $3(\Theta-1)=b$, so the unique non-planar component of $P-Z$ embeds inside
the chosen non-planar component for each $i$ and therefore avoids
$A_1\cup A_2\cup A_3$.

Apply Dvo\v r\'ak--Thomas Theorem~28 with function $\varphi$ to $\mathcal T$,
yielding an exceptional set $A_0$ of size $a\leq\alpha$ and a $(\mathcal T-A_0)$-central
arrangement on a surface $\Sigma\in\{S_0,N_1,N_2\}$ whose linked skeleton has
respectful order at least $\varphi(a)$. By Corollary~\ref{cor:klein-tangle},
$\Sigma\neq N_2$. Suppose $\Sigma=N_1$. Applying Proposition~\ref{prop:vortex-cut}
with order parameter $h(a)$ produces disjoint sets $A_1,W\subseteq V(G)$ with
$|A_1|\leq a_1(a)$ and $T\subseteq W$ with $|T|\leq u_1(a)$, and a $2$-cell
embedded subgraph $Q\subseteq G[W]$ on $N_1$ of respectful order at least $h(a)$.
Let $F$ be the component of $G[W]$ containing $Q$. Then $F$ is a connected
extension of the $2$-cell drawing $Q$, so its embedding on $N_1$ is $2$-cell;
every noncontractible $F$-normal curve is $Q$-normal and therefore meets $Q$ in
at least $h(a)$ vertices. By Dvo\v r\'ak--Thomas Theorem~24, $F$ admits a
respectful tangle of order at least $h(a)>L(a_1(a),u_1(a))$. Since $G[W]$ is
induced, every edge of $G$ incident with $V(F)\setminus T$ either belongs to $F$
or joins $F$ to $A_1$, contradicting Proposition~\ref{prop:proj-core}.

Therefore $\Sigma=S_0$. Apply Proposition~\ref{prop:vortex-cut} on $S_0$ with
parameter $h(a)$ to obtain $A_1,W,T,Q$ as above, with $G[W]$ planar. Put
$S=A_1\cup T$; then $|S|\leq a_1(a)+u_1(a)<\min\{\Theta,h(a)\}$. Consider the
separation $(C,D)$ of $G$ with $V(C)\cap V(D)=S$, strict shore
$V(D)\setminus S=W\setminus T$, strict shore $V(C)\setminus S=V(G)\setminus(W\cup A_1)$,
and all edges with both endpoints in $S$ placed in $D$. Then $Q\subseteq D$. In the deleted tangle $\mathcal T-A_0$, the induced separation $(C-A_0,D-A_0)$
of $G-A_0$ has order at most $|S|-|A_0|<h(a)$ and puts all edges of $Q$ on the
$(D-A_0)$-side. Its restriction to $Q$ is the separation $(\overline{Q},Q)$ of
order less than $h(a)$, where $\overline{Q}$ is edgeless on
$V(Q)\cap(S\setminus A_0)$; by~(T1) and~(T3) for the respectful tangle
$\mathcal T_Q$ of $Q$, we have $(\overline{Q},Q)\in\mathcal T_Q$, so conformality
with $\mathcal T-A_0$ forces $(C-A_0,D-A_0)\in\mathcal T-A_0$. Consequently
$(C,D)\in\mathcal T$ (as noted in Section~\ref{sec:prelim}, reassigning edges
inside $S$ cannot reverse the orientation). By definition of the mesh tangle
$\mathcal T$, the non-planar component of $P-Z(C,D)$ has its entire minor model
inside $V(D)\setminus S=W\setminus T$, contradicting that $G[W]$ is planar. This
proves $P\not\preceq G$.

Finally, applying Dvo\v r\'ak--Thomas Theorem~23 to the fixed projective graph $P$
yields $R_1\geq1$ such that every graph embedded on $N_1$ with representativity
at least $R_1$ contains $P$ as a minor, and therefore cannot be a minor of~$G$.
\end{proof}

\begin{theorem}\label{thm:sphere-only}
There exists an integer $\theta_1\geq1$ such that for every seven-connected
$K_7$-minor-free graph $G$, every Dvo\v r\'ak--Thomas Theorem~28
arrangement~\cite{DT2014} of $G$ whose linked skeleton has respectful tangle
order at least $\theta_1$ has surface~$S_0$.
\end{theorem}

\begin{proof}
Set $\theta_1=\max\{R_1,\theta_{N_2}\}$ from Theorem~\ref{thm:proj-triang} and
Corollary~\ref{cor:klein-tangle}. The linked skeleton $C$ of any Theorem~28
arrangement is a loopless $2$-cell embedded multigraph on $\Sigma\in\{S_0,N_1,N_2\}$
whose underlying simple graph is a minor of $G$ (obtained by contracting each
linked cell onto its boundary vertices). Corollary~\ref{cor:klein-tangle} rules
out $\Sigma=N_2$. If $\Sigma=N_1$, then $C$ has representativity at least
$\theta_1\geq R_1$; subdividing every edge of $C$ once yields a simple $2$-cell
embedded graph $C^*$ on $N_1$ of representativity at least $R_1$ (by the same
local-homotopy argument as in Corollary~\ref{cor:klein-tangle}), which therefore
contains $P$ as a minor by Dvo\v r\'ak--Thomas Theorem~23. Because every vertex
of the triangulation $P$ has degree at least~$3$, discarding all degree-$2$
subdivision vertices from the branch sets lifts $P$ to a minor of the underlying
simple graph of $C$ and hence of $G$, contradicting Theorem~\ref{thm:proj-triang}.
Thus $\Sigma=S_0$.
\end{proof}

Theorem~\ref{thm:sphere-only} is sharp as a surface restriction: for every five-connected
planar triangulation $H$ of arbitrarily large treewidth (such as a triangulated
cylinder with capped ends), the join $K_2\vee H$ is seven-connected and
$K_7$-minor-free, and carries arbitrarily high-order spherical arrangements with
two major apices. In the next section we show that every high-order tangle in a
seven-connected $K_7$-minor-free graph forces global two-apex planarity.

\section{High-order spherical tangles force two-apex planarity}\label{sec:high-tangle}

By Theorem~\ref{thm:sphere-only} and Proposition~\ref{prop:vortex-cut}, a
sufficiently high-order tangle in a seven-connected $K_7$-minor-free graph $G$
produces an induced planar subgraph $F\subseteq G$ containing a high-order
$2$-cell embedded core $Q$, outside whose bounded family of designated faces only
the at most two original major apices attach. In
Subsections~\ref{subsec:two-disp} and~\ref{subsec:one-disp} we dispose of
dispersed major apices and clear any remaining ones to expose an
\emph{unlabelled} clean disc (that is, one whose strict interior vertices are
disjoint from $N_G(A)$). Crucially, concentrated apex neighbourhoods still occur
at unbounded treewidth (for instance, joining $K_2$ to the outer two rings of an
expanding triangulated disc keeps every neighbour of both apices within distance
two of a single vertex). Subsections~\ref{subsec:torso}
and~\ref{subsec:pinwheel} overcome this obstruction by passing to an internally
four-connected torso whose degree surplus under Euler's formula survives
arbitrary bounded vertex deletions, assembling a $104$-rung circular ladder into
the pinwheel theorem of Norin and Thomas.

\subsection{Two dispersed apices}\label{subsec:two-disp}

\begin{lemma}\label{lem:annular-cross}
Let $J$ be a four-connected graph written as $J=M_0\cup J_{\mathrm{ext}}$, where
$M_0$ is embedded in a closed plane disc bounded by a cycle $D$ and
$V(M_0)\cap V(J_{\mathrm{ext}})=V(D)$. Suppose $M_0$ contains a cycle $C$
strictly inside $D$, five pairwise vertex-disjoint cycles strictly between $C$
and $D$ each separating $C$ from $D$, and four pairwise vertex-disjoint paths in
the closed annulus between $C$ and $D$ joining four distinct vertices
$x_1,x_2,x_3,x_4$ (in cyclic order on $C$) to $D$. If $J$ is non-planar, then the
graph $J_0$ obtained from $J$ by deleting the open disc bounded by $C$ (retaining
$C$) contains vertex-disjoint $x_1$--$x_3$ and $x_2$--$x_4$ paths (which may use
further vertices of~$C$).
\end{lemma}

\begin{proof}
Suppose no such pair of paths exists in $J_0$. By the two-disjoint-paths
theorem~\cite[Definition~(2.3) and Theorem~(2.4)]{Yu2003}, there is a family of
pairwise disjoint, pairwise non-adjacent vertex sets in $V(J_0)\setminus\{x_1,x_2,x_3,x_4\}$,
each having at most three neighbours in $J_0$, such that deleting these sets and
completing each neighbourhood to a clique yields a planar graph $J_0^*$.
Replacing each set by its connected components (and completing their
neighbourhoods separately) keeps a subgraph of $J_0^*$, so we may assume every
deleted set $U$ is connected.

Every deleted component $U$ must meet $C$; otherwise $N_{J_0}(U)$ has size at
most~$3$ and separates $U$ from $\{x_1,x_2,x_3,x_4\}$ in $J$, contradicting
four-connectivity of $J$. Moreover, since $|N_{J_0}(U)|\leq3$, at least one of
the four disjoint annular paths avoids $N_{J_0}(U)$ and therefore avoids $U$
entirely (as its $C$-endpoint lies outside $U$). If $U$ reached the fourth of
the five intervening cycles (ordered from $C$ towards $D$), connectivity of $U$
from $C$ would make $U$ meet each of the first four cycles; since each of those
four disjoint cycles also meets the surviving annular path outside
$U\cup N_{J_0}(U)$, each would contain a vertex of $N_{J_0}(U)$, impossible as
$|N_{J_0}(U)|\leq3$. Thus every deleted component $U$ lies strictly inside the fourth intervening
cycle and every clique-completion edge has both endpoints inside or on that
cycle, leaving the fifth cycle and the collar adjacent to $D$ completely
untouched.

Consider the bridges of $D$ in $J$. The bridge $M$ of $D$ containing $C$ lies on
the disc side, and every modification occurs strictly inside $M$. Deleting the
open disc of $C$ keeps the interior component of $M$ connected (any path crossing
the open disc can follow $C$), and replacing traversals of deleted components $U$
by edges of their clique completions preserves connectivity off $D$ while leaving
the collar at $D$ unchanged. Thus in $J_0^*$ the modified bridge $M^*$ still
forms a single bridge of $D$ with the exact same attachment set on $D$, and all
other bridges of $D$ are unchanged. In a sphere drawing of $J_0^*$, $M^*$ lies on
one side of $D$; choosing a tree inside $M^*-V(D)$ spanning one neighbour of each
attachment and appending one leaf edge to each attachment, after deleting all
edges of $M^*$ outside this tree a sufficiently thin closed disc around this
tree (tapered at its leaves) meets the rest of the drawing only at the
attachments of $M$ on $D$, whose cyclic order agrees up to reversal with their
order on $D$. Replacing this thin disc by the original planar disc drawing of
$M$ embeds $J$ in the sphere, a contradiction.
\end{proof}

\begin{theorem}\label{thm:two-dispersed}
Fix an integer $b\geq0$. There exist constants $d,m\geq1$, depending only on $b$,
with the following property. Let $G$ be a seven-connected $K_7$-minor-free graph,
let $a,b_0\in V(G)$ be distinct, and let $Q\subseteq G-\{a,b_0\}$ be a connected
$2$-cell embedded sphere graph with a respectful tangle of order at least~$d$.
Suppose at most $b$ faces of $Q$ are designated, such that every closed disc
bounded by a cycle of $Q$ avoiding the open interiors of the designated faces
forms a genuine planar disc portion of $G-\{a,b_0\}$ (that is, every edge of
$G-\{a,b_0\}$ incident with a strict interior vertex lies in the disc drawing,
while chords between boundary vertices may lie outside). If each of $a$ and $b_0$
has $m$ neighbours in $Q$ pairwise at tangle distance at least $2d+1$, then
$G-\{a,b_0\}$ is planar.
\end{theorem}

\begin{proof}
Set $p=b+1$. Build a fixed planar graph $L$ of maximum degree~$3$ by joining $p$
identical copies of a ringed gadget via an exterior subcubic tree. Each copy
contains eight concentric $8$-cycles $R_0,\dots,R_7$, where the vertices of $R_j$
appear in cyclic order as $p_{j,0},q_{j,0},\dots,p_{j,3},q_{j,3}$, together with
column edges $q_{j,i}p_{j+1,i}$ ($0\leq j\leq6$, $0\leq i\leq3$). Inside $R_0$,
place a central $4$-cycle matched to $p_{0,0},\dots,p_{0,3}$; outside $R_7$,
match $q_{7,0},\dots,q_{7,3}$ to an outer $4$-cycle, and attach the joining
subcubic tree by a single edge to a subdivision vertex of this outer $4$-cycle in
each copy. Mark twelve pendant leaves in each copy as follows: subdivide each of
the four inner matching edges twice and attach a pendant leaf at each new vertex;
do the same on one edge of the central $4$-cycle; and attach a stem at a third
subdivision vertex of the central $4$-cycle ending in a fork with two leaves.
In each of these six leaf pairs, label one leaf for $a$ and the other for $b_0$.

Let $d=\eta(L,S_0)$ be the threshold of Dvo\v r\'ak--Thomas
Theorem~27~\cite{DT2014} for $L$ on the sphere, and set $m=12p$. Because the
candidate neighbours of each apex are pairwise at tangle distance at least
$2d+1$, each root we select eliminates at most one candidate from each apex's
supply within distance less than~$d$ (by the triangle inequality). Greedy
selection therefore chooses $12p$ distinct roots in $Q$ at pairwise distance at
least~$d$, with every $a$-leaf placed at a neighbour of $a$ and every $b_0$-leaf
placed at a neighbour of $b_0$. Theorem~27 supplies a rooted $L$-minor model in
$Q$, which lifts to a subdivision of $L$ in $Q$ preserving all $12p$ leaves
because $L$ is subcubic and all prescribed roots are leaves.

In the sphere drawing of $Q$, each ring $R_j$ separates the connected inner and
outer structures of its copy because they attach in alternating cyclic order on
$R_j$, and every other copy lies on the exterior tree side of $R_7$. Hence the
$p=b+1$ closed discs bounded by the copies of $R_7$ on their inner sides are
pairwise disjoint, so at least one copy has its closed disc disjoint from the
open interiors of all $b$ designated faces. In this clean copy, set $C=R_1$,
$D=R_7$, and $x_i=p_{1,i}$ ($i\in\mathbb{Z}/4\mathbb{Z}$). The five rings
$R_2,\dots,R_6$ and the four radial columns satisfy the hypotheses of
Lemma~\ref{lem:annular-cross} in the five-connected graph $J=G-\{a,b_0\}$.

If $J$ is non-planar, Lemma~\ref{lem:annular-cross} provides vertex-disjoint
$x_0$--$x_2$ and $x_1$--$x_3$ paths in $J$ avoiding the open disc of $C$. Inside
$C$, form five pairwise disjoint connected branch sets: the central $4$-cycle
together with its two nominated leaves (excluding the stem and fork), and four
rim bags formed by splitting $R_0$ into the four consecutive arcs containing
$p_{0,i},q_{0,i}$, each extended inward along its inner matching edge (absorbing
its two nominated leaves) and outward along its column to $x_i$. These five bags
form a $4$-wheel meeting $C$ only at $\{x_0,x_1,x_2,x_3\}$, and every bag sees
both $a$ and $b_0$. Assigning the interiors of the two cross paths to one
endpoint bag apiece supplies both missing diagonals of the rim, giving a $K_5$
model wholly inside $J$. Finally, take $\{a\}$ and $\{b_0\}$ as two further bags;
if $ab_0\notin E(G)$, add the path between the two leaves of the reserved fork to
the bag of $a$ (it avoids the central bag and unused stem, joins to $a$ at its
$a$-leaf, and sees $b_0$ at its $b_0$-leaf). This yields a $K_7$ minor in $G$,
a contradiction.
\end{proof}

\subsection{One dispersed apex and clearing to an unlabelled disc}\label{subsec:one-disp}

When only one major apex has a dispersed neighbourhood in $Q$, we cannot simply
route a single planar cross to complete $K_7$: we must extract a $K_6$ minor in
$G-a$ whose six branch sets all acquire neighbours of $a$. We achieve this by
combining the six-connected society theorem of Kawarabayashi, Norin, Thomas and
Wollan~\cite{KNTWlarge} with annular linkage combing~\cite{GST2022} and a minimal
annular separator fed into the DeVos--Seymour disc bound~\cite{DS2003}.

We first extract the combinatorial core of the KNTW~\cite{KNTWlarge} boundary
configurations: each reduces to a small forest with at most five leaves per
tree, and that five-leaf bound allows us to upgrade any $K_6$ minor formed across
a labelled receiver disc to a $K_7$ minor by shifting a single branch set down
one doubly subdivided port arm.

\begin{lemma}\label{lem:kntw-forest}
Let $L\geq1$ be the absolute nesting constant of~\cite[Theorems~11.1
and~11.2]{KNTWlarge}.
\begin{enumerate}
\item Every planar truncation $(E_*,\Omega_*)$ carrying one of the four boundary
configurations of~\cite[Theorem~1.8]{KNTWlarge} (\emph{three crossed paths}, a
\emph{gridlet}, a \emph{separated doublecross}, or a \emph{turtle}) contains a
witnessing forest $F_0$ with at most $12$ specified boundary toes, at most $5$
leaves per component tree, and at most $40$ edges after suppressing ordinary
degree-$2$ vertices, such that attaching a private terminal edge at each toe
preserves the configuration on the new boundary, and consequently prolonging
those toes in the same cyclic order across an $(L+2)$-cylinder yields a graph
containing a $K_6$ minor.
\item Let $J=G-a$, and suppose $H$ is a minor of $J$ (with a fixed minor model
in $J$) formed as the union of an outer forest $F_{\mathrm{out}}$ and an inner
graph $R_{\mathrm{disc}}$ meeting only at a set $P$ of interface vertices
(\emph{ports}), such that each component tree of $F_{\mathrm{out}}$ meets $P$ in
at most $5$ ports and each port $x\in P$ enters $R_{\mathrm{disc}}$ via a
private degree-$2$ path $x m_1(x) m_2(x)$ whose only vertex with neighbours in
$R_{\mathrm{disc}}\setminus\{x,m_1(x),m_2(x)\}$ is $m_2(x)$. If $H$ contains a
$K_6$ minor and the branch set in $J$ of every vertex of $R_{\mathrm{disc}}$
(including $m_1(x)$ and $m_2(x)$ for each $x\in P$) contains a neighbour of~$a$,
then $G$ contains a $K_7$ minor.
\end{enumerate}
\end{lemma}

\begin{proof}
For~(1), we inspect each of the four configurations on a cyclic boundary:
\begin{itemize}
\item \emph{Three crossed paths and a gridlet:} prolong all toes directly,
except that in a gridlet where $v_2=u_4$, omit that shared foot from the
boundary list and concatenate $P_2$ and $P_4$ there to obtain three crossed
paths with ends $u_1,u_2,u_3,v_1,v_4,v_3$.
\item \emph{Separated doublecross:} retain the four bumps and their connecting
path. An endpoint of the connecting path lying on $P_1$ or $P_3$ stays there
when the bumps are prolonged (even if it was originally a toe), while an
endpoint off the bumps is prolonged at its own position in its prescribed open
boundary interval (adding one toe while the bumps retain their two toes apiece).
Thus the total number of toes is at most $10\leq12$, and any component tree has
at most $4$ toes.
\item \emph{Turtle:} retain the two legs and the neck (if a split neck has a
common intermediate end $x=y$, concatenate the two pieces and drop that end; if
one piece already joins $u_3$ to $v_3$, keep that bump alone). For the two body
paths (whose starts lie outside the closed interval $Z$ and off $\{u_3,v_3\}$),
if they intersect then replace them by a minimal subtree of their union joining
one valid start to their two distinct ends $q_1,q_2$; otherwise keep both paths.
Again, any $q_i$ on a leg remains attached to that leg under prolongation, while
an off-leg $q_i$ is prolonged in its open interval. A tree joining both legs has
at most the four leg toes plus one body start (at most $5$ leaves), and in the
disjoint case the definition forbids both body paths from hitting the same leg.
\end{itemize}
In every case $F_0$ has at most $12$ toes, at most $5$ leaves per tree, and
hence at most $40$ edges after suppressing ordinary degree-$2$ vertices;
prolonging the toes across an $(L+2)$-cylinder produces an $L$-nested society
carrying the configuration, which has a $K_6$ minor by~\cite[Theorems~11.1
and~11.2]{KNTWlarge}.

For~(2), take a $K_6$-minor model $(B_1,\dots,B_6)$ in $H$, and let $F^+$ be the
forest obtained from $F_{\mathrm{out}}$ by adjoining the single pendant vertex
$m_1(x)$ (and edge $x m_1(x)$) at each port $x\in P$. Because each $m_1(x)$ has
degree~$2$ in $H$ with neighbours $x$ and $m_2(x)$, the induced subgraph
$H[V(F^+)]$ is literally the forest $F^+$ (each component tree of which still
has at most $5$ ports), and the only edges between $F^+$ and
$R_{\mathrm{core}}:=R_{\mathrm{disc}}\setminus V(F^+)$ (which contains every
$m_2(x)$) are the edges $m_1(x)m_2(x)$ for $x\in P$. Call a branch set $B_i$
\emph{unlabelled} if $B_i\subseteq V(F^+)$, that is, if $B_i$ avoids
$R_{\mathrm{core}}$. There cannot be three unlabelled branch sets, as the
induced forest $H[V(F^+)]=F^+$ has no triangle minor. If there were two
unlabelled branch sets, they would be adjacent in $F^+$ and hence lie in the
same component tree $T$ of $F^+$; each of their four common neighbours in $K_6$
would need to enter $T$ from $R_{\mathrm{core}}$ to reach both branch sets via
two distinct edges $m_1(x)m_2(x)$ (since $T$ already contains the unique path
between the two branch sets), requiring $8$ distinct ports on $T$, contradicting
that $T$ has at most $5$ ports.

If every branch set meets $R_{\mathrm{core}}$, then all six branch sets lift in
the fixed minor model of $H$ in $J$ to connected subgraphs meeting $N_G(a)$.
Suppose instead that precisely one branch set $B$ is unlabelled, lying in a
component tree $T$ of $F^+$. If $B$ already meets $P$ or contains $m_1(x)$ for
some $x\in P$ (so $B$ meets $R_{\mathrm{disc}}$), then $B$ again lifts to a
branch set seeing~$a$ in $J$. Otherwise $B\subseteq V(F_{\mathrm{out}})\setminus P$
is a connected subtree of $T$, so each component of $T-B$ has a unique edge to
$B$, and every port $x\in P\cap V(T)$ together with its leaf $m_1(x)$ lies in
$T-B$. Each of the five neighbours of $B$
in $K_6$ meets $R_{\mathrm{core}}$ and must therefore reach $B$ through a
distinct component of $T-B$ containing at least one port of $T$. Since $T$ has
at most $5$ ports, each of those five components contains a unique port $x$ of
$T$. Fix one such component $S_x$ and its neighbour $B'$ of $B$. Because the
only edge between $S_x$ and $H-(V(S_x)\cup B)$ is $m_1(x)m_2(x)$, the connected
branch set $B'$ must contain both $m_2(x)$ and the entire unique path $Q_x$ in
$S_x$ from the unique neighbour of $B$ in $S_x$ through $x$ to $m_1(x)$.
Moreover, no other branch set $B''\notin\{B,B'\}$ can enter $S_x$, as $B''$
meets $R_{\mathrm{core}}$ and is separated from $S_x$ by
$B\cup\{m_2(x)\}\subseteq B\cup B'$. Replace $B$ by $\widetilde B:=B\cup Q_x$
and replace $B'$ by $\widetilde B':=B'\setminus V(S_x)$ (pruning any branches
of $B'$ inside $S_x$ off $Q_x$ along with $Q_x$). Then $\widetilde B$ and
$\widetilde B'$ remain disjoint and connected (any path in $B'$ between
vertices of $\widetilde B'$ visiting $S_x$ enters and leaves through the single
vertex $m_2(x)$ and shortcuts there), $\widetilde B$ and $\widetilde B'$ remain
adjacent via $m_1(x)m_2(x)$, $\widetilde B'$ retains every adjacency to all
other branch sets (none of which enter $S_x$), and $\widetilde B$ now contains
$m_1(x)$. Lifting all six branch sets through the fixed minor model of $H$ in
$J$ and adding $\{a\}$ yields a $K_7$ minor in~$G$.
\end{proof}

\begin{proposition}\label{prop:one-dispersed}
Fix an integer $b\geq0$. There exist constants $m,d\geq1$, depending only on $b$,
with the following property. Let $G$ be a seven-connected $K_7$-minor-free graph,
let $a\in V(G)$, set $J=G-a$, and let $Q\subseteq J$ be a connected $2$-cell
embedded sphere graph satisfying the genuine-disc hypothesis of
Theorem~\ref{thm:two-dispersed} in $J$ with at most $b$ designated faces. If $Q$
has respectful tangle order at least~$d$ and $a$ has $m$ neighbours in $Q$
pairwise at tangle distance at least $2d+1$, then $J$ is apex (and hence $G$ is
two-apex).
\end{proposition}

\begin{proof}
We recall the society framework of Kawarabayashi, Norin, Thomas and
Wollan~\cite{KNTWlarge}. For each nesting parameter $s\geq1$, their
Theorem~1.8 (proved on~\cite[authors' copy, pp.~38--39]{KNTWlarge}, choosing
$k=k(s)$ via Corollary~5.4) supplies an integer $k=k(s)\geq1$ such that every
six-connected, $k$-cosmopolitan, $s$-nested society either is \emph{nearly
rural} (becomes rural after deleting at most one vertex), becomes rural on
deleting the edges of a triangle, or admits an $s$-nested planar truncation
containing one of the four boundary configurations of
Lemma~\ref{lem:kntw-forest}(1). Let $L\geq1$ be the absolute nesting constant
of~\cite[Theorems~11.1 and~11.2]{KNTWlarge}.

\begin{figure}[t]
\centering
\begin{tikzpicture}[scale=0.84, every node/.style={font=\footnotesize}]
  \fill[black!6] (0,0) circle (3.18);
  \fill[white] (0,0) circle (2.42);

  \fill[blue!10] (0,0) circle (0.84);
  \draw[blue!65!black, thick] (0,0) circle (0.84);
  \draw[blue!45!black, thin] (30:0.84) -- (210:0.84) (90:0.84) -- (330:0.84) (150:0.84) -- (270:0.84);
  \node[blue!65!black, font=\scriptsize\bfseries, fill=blue!10, inner sep=1.4pt, rounded corners=2pt] at (0,0) {Receiver};

  \draw[black, thick] (0,0) circle (1.14);
  \foreach \ang in {30,90,150,210,270,330} {
    \draw[black, thin] (\ang:0.84) -- (\ang:1.14);
    \fill[blue!65!black] (\ang:0.84) circle (1.3pt);
    \fill[black] (\ang:1.14) circle (1.7pt);
  }

  \draw[blue!70!black, very thick]
    (224:1.29) -- (234:1.37) -- (244:1.28) -- (254:1.37);
  \foreach \p in {(224:1.29),(234:1.37),(244:1.28),(254:1.37)} {
    \fill[blue!70!black] \p circle (1.4pt);
  }

  \draw[black, semithick] (0,0) circle (1.50);
  \draw[black!70, dashed] (0,0) circle (1.68);
  \draw[black, semithick] (0,0) circle (1.86);

  \foreach \ang in {30,90,150,210,270,330} {
    \draw[black!75, semithick] (\ang:1.14) -- (\ang:1.90);
  }

  \draw[blue!65!black, very thick] (0,0) circle (2.12);

  \draw[black!70, thin] (0,0) circle (2.46);
  \draw[black!55, densely dotted] (0,0) circle (2.54);
  \draw[red!45!black, very thin] (0,0) circle (2.68);
  \draw[red!55!black, thin] (0,0) circle (2.75);
  \draw[red!75!black, very thick] (0,0) circle (2.82);
  \draw[red!55!black, thin] (0,0) circle (2.89);
  \draw[red!45!black, very thin] (0,0) circle (2.96);
  \draw[black, thick] (0,0) circle (3.18);

  \foreach \ang in {30,90,150,330} {
    \draw[red!75!black, thick] (\ang:2.46) -- (\ang:3.38);
    \draw[red!65!black, semithick, densely dashed] (\ang:1.90) -- (\ang:2.46);
    \fill[red!75!black] (\ang:2.82) circle (2.1pt);
    \fill[white] (\ang:0.71) circle (1.5pt);
    \draw[red!75!black, semithick] (\ang:0.71) circle (1.5pt);
    \fill[white] (\ang:0.57) circle (1.5pt);
    \draw[red!75!black, semithick] (\ang:0.57) circle (1.5pt);
  }
  \foreach \ang in {210,270} {
    \draw[black!35, thin] (\ang:1.90) -- (\ang:3.18);
  }

  \coordinate (j1) at (120:3.58);
  \draw[red!75!black, thick] (90:3.38) .. controls (104:3.57) .. (j1)
                             (150:3.38) .. controls (136:3.57) .. (j1)
                             (j1) -- (120:3.84);
  \fill[red!75!black] (j1) circle (2pt);

  \coordinate (j2) at (0:3.60);
  \draw[red!75!black, thick] (30:3.38) .. controls (16:3.57) .. (j2)
                             (330:3.38) .. controls (344:3.57) .. (j2)
                             (j2) -- (0:3.86);
  \fill[red!75!black] (j2) circle (2pt);

  \node[anchor=east, align=right] (L1) at (-3.75, 2.35) {Receiver ($a$-labelled, \\[-1pt] {\scriptsize with $m_1,m_2$ inside slot arms})};
  \draw[-{Stealth[length=4pt]}, blue!65!black, thin] (L1.east) -- (124:0.86);

  \node[anchor=east, align=right] (L2) at (-3.75, 1.15) {Gateway ring ($q$ gateways)};
  \draw[-{Stealth[length=4pt]}, black!70, thin] (L2.east) -- (162:1.16);

  \node[anchor=east, align=right] (L3) at (-3.75, 0.15) {Inner protective cycle $D$};
  \draw[-{Stealth[length=4pt]}, black!70, thin] (L3.east) -- (178:1.52);

  \node[anchor=east, align=right] (L4) at (-3.75, -0.95) {Cut cycle $C$ \\[-1pt] {\scriptsize($K$ inside, $(E,\Omega)$ outside)}};
  \draw[-{Stealth[length=4pt]}, blue!65!black, thin] (L4.east) -- (196:2.14);

  \node[anchor=east, align=right] (L5) at (-3.75, -2.10) {Protected path $P_{\mathrm{prot}}$};
  \draw[-{Stealth[length=4pt]}, blue!70!black, thin] (L5.east) -- (236:1.37);

  \node[anchor=west, align=left] (R1) at (3.75, 2.55) {Forest $F_0$ \\[-1pt] {\scriptsize(junctions outside band)}};
  \draw[-{Stealth[length=4pt]}, red!75!black, thin] (R1.west) -- (30:3.38);

  \node[anchor=west, align=left] (R2) at (3.75, 1.50) {Band boundary $C_0$};
  \draw[-{Stealth[length=4pt]}, black!70, thin] (R2.west) -- (22:3.20);

  \node[anchor=west, align=left] (R3) at (3.75, 0.65) {Middle cycle $C_{\mathrm{mid}}$ \\[-1pt] {\scriptsize($5$-cycle belt, $t\le q$ ports)}};
  \draw[-{Stealth[length=4pt]}, red!75!black, thin] (R3.west) -- (14:2.84);

  \node[anchor=west, align=left] (R4) at (3.75, -0.55) {$q$ guard cycles};
  \draw[-{Stealth[length=4pt]}, black!70, thin] (R4.west) -- (348:2.48);

  \node[anchor=west, align=left] (R5) at (3.75, -1.65) {$q+1$ protective cycles \\[-1pt] {\scriptsize and $q$ planted rails}};
  \draw[-{Stealth[length=4pt]}, black!70, thin] (R5.west) -- (318:1.88);
\end{tikzpicture}
\caption{Concentric ring architecture of Proposition~\ref{prop:one-dispersed}.
The planted $a$-labelled receiver (carrying the marked subdivisions $m_1,m_2$
inside its slot arms), gateway ring, protected path $P_{\mathrm{prot}}$
inside~$D$, and $q+1$ protective cycles lie inside the cut cycle~$C$ (defining
the disc graph~$K$ and exterior society $(E,\Omega)$). Outside~$C$, a
junction-free annular band bounded by $C_0$ (shaded) isolates all junctions of
the witnessing forest~$F_0$ from the middle $5$-cycle belt around
$C_{\mathrm{mid}}$; combing routes the $t\leq q$ active arms radially across
$C_{\mathrm{mid}}$, and Menger's theorem links their ports across the $q$ guard
cycles to the gateways of the receiver.}\label{fig:receiver}
\end{figure}
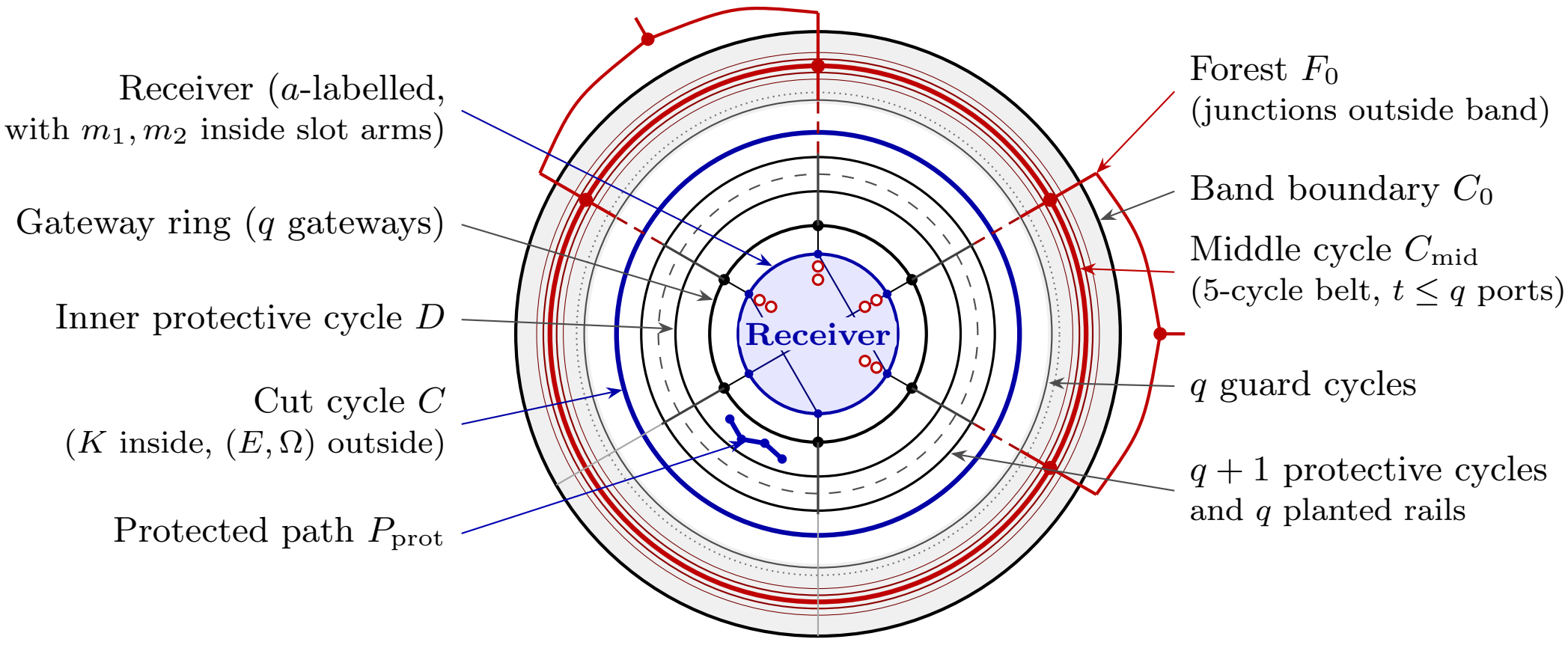

\medskip\noindent\emph{Stage~1: Constants and receiver planting.}
We fix the annulus constants in exact dependency order. Set $k_0=40$. Apply
Corollary~1 of Golovach, Stamoulis and Thilikos~\cite{GST2022} for linkages of
size at most $k_0$ with odd middle belt width~$5$, choosing an odd integer
$p\geq f_3(k_0)+5$ and an integer
$q\geq\max\{3,\lceil 5f_2(k_0)/2\rceil,f_2(k_0)+1\}$ (where $f_2$ is the
unique-linkage bound~\cite[Theorem~1]{KW2010} and $f_3$ is the combing function
of~\cite[Corollary~1]{GST2022}): in any partially annulus-embedded graph with a
$(p,q)$-railed annulus containing no linkage terminals, any linkage of size at
most $k_0$ can be replaced by an equivalent linkage using no new edges outside
the annulus and using only rail edges inside the middle $5$-cycle belt. Set
$s=82(p+2q+15)$ (which partitions any $s$-nest into $81$ disjoint closed bands
of $p+2q+10$ cycles separated from one another and from the ends by spare
cycles, so at least one closed band avoids all at most $80$ endpoints of the
suppressed edges of $F_0$). Now that $s$ is fixed, let $k=k(s)\geq1$ be the
cosmopolitan integer from~\cite[Theorem~1.8]{KNTWlarge}. Write
$f_{\mathrm{DS}}(t)=t^2/12+t/2+1$ for the DeVos--Seymour disc
bound~\cite[Theorem~3.1]{DS2003} (in the rural-society
form~\cite[Theorem~2.5]{KNTWlarge}), and fix
\[
P=\bigl\lfloor f_{\mathrm{DS}}(\max\{6k,\,q-1\})\bigr\rfloor+1.
\]

Construct a single finite planar \emph{receiver} graph with $q$ slots on its
outer boundary, before choosing the tangle threshold~$d$. Take every possible
finite disc template formed as follows: cut a forest on at most $12$ original
leaves and $40$ suppressed edges at at most $q$ distinct port vertices on a
separating circle, keep the portion on the side of the original boundary feet
(drawn in a planar annulus), attach the $(L+2)$-cylinder at those feet capped by
an empty disc, suppress unmarked degree-$2$ vertices, and subdivide each port arm
twice in succession on the disc side. Since the sizes of these graphs are bounded
in terms of $q$ and $L$ alone, there are finitely many such disc templates and
cyclic placements of their ports into subsets of the $q$ boundary slots (in
either orientation). Overlay one plane drawing of each feasible placement in
general position inside the disc, subdividing all crossings between different
drawings, to obtain a single finite plane receiver graph containing every
template at its assigned slots.

Assemble the concentric template sketched in Figure~\ref{fig:receiver}: enclose
the receiver inside a gateway ring having $q$ gateways joined by disjoint inward
spokes to the $q$ slots; around the gateway ring, plant $q+1$ concentric
protective cycles with $q$ disjoint rails running outward from the gateways
across all $q+1$ protective cycles, and place a connected path
$P_{\mathrm{prot}}$ on $P$ vertices strictly inside the innermost protective
cycle $D$ (inside a spare face); surround the outermost protective cycle by a
cycle $C$, and outside $C$ plant $s+2$ further concentric cycles and a final
enclosing cycle. To plant this fixed plane graph in $Q$ with every vertex of the
receiver carrying a private neighbour of~$a$, triangulate the drawing, take its
barycentric subdivision (so every triangle is facial and non-separating),
replace each vertex disc by the cycle of its incident half-edges to obtain a
subcubic graph, and attach a private pendant leaf to each receiver vertex cycle
(preserving nesting and cyclic orders up to reversal when contracting vertex
cycles back). Join $b+1$ copies of this completed subcubic template on their
exterior sides via a subcubic tree exactly as in Theorem~\ref{thm:two-dispersed},
prescribing a distinct neighbour of $a$ at every receiver leaf. Let $m$ be the
total number of marked leaves and $d$ be the Dvo\v r\'ak--Thomas Theorem~27
threshold for this template. By greedy root selection and Theorem~27, $Q$
contains a rooted subdivision of the template, and at least one copy has its
entire working disc disjoint from the open interiors of all $b$ designated faces.
In this clean copy, every vertex of the embedded receiver is represented by a
connected bag containing a private neighbour of $a$, and inside the final
enclosing cycle every edge of $J$ incident with a strict interior vertex lies in
the clean disc drawing.

\medskip\noindent\emph{Stage~2: Applying the six-connected society theorem.}
Cut $J$ along $C$ into the disc graph $K$ (containing $C$ and all edges drawn on
the receiver side of $C$) and the complementary graph $E$ (containing all other
edges of $J$, plus any isolated vertices of $C$), and let $\Omega$ be the cyclic
order on $V(C)$. Because $J$ is six-connected and $K-V(C)$ is nonempty, the
society $(E,\Omega)$ is six-connected; cutting at the outermost of the $s+2$
cycles outside $C$ exhibits an $s$-nest around $(E,\Omega)$. To verify that
$(E,\Omega)$ is $k$-cosmopolitan, take any planar truncation $(E_0,\Omega_0)$ of
$(E,\Omega)$ and glue its rural neighbourhood to $K$ along $\Omega$, forming a
simple plane disc graph $K_0$ on $n\geq P$ vertices with $\ell=|V(\Omega_0)|$
boundary vertices whose strict interior vertices all retain their full
$J$-degree, at least~$6$. By the DeVos--Seymour disc
bound~\cite[Theorem~2.5]{KNTWlarge}, $f_{\mathrm{DS}}(6k)<P\leq n\leq f_{\mathrm{DS}}(\ell)$,
so $\ell>6k$. Letting $u$ count the vertices of $\Omega_0$ with at least two
neighbours in $E_0$, each of the remaining $\ell-u$ vertices of $\Omega_0$ has
degree at least~$5$ in $K_0$. Adding an exterior vertex adjacent to all of
$\Omega_0$ gives a simple planar graph on $n+1$ vertices, whence
\[
6(n-\ell)+5(\ell-u)\leq 2|E(K_0)|\leq 6(n+1)-12-2\ell=6n-6-2\ell,
\]
and therefore $5u\geq\ell+6>6k$, giving $u\geq k$.

Now apply~\cite[Theorem~1.8]{KNTWlarge} to $(E,\Omega)$. If $(E,\Omega)$ is
nearly rural, gluing its rural drawing (after deleting at most one vertex) to $K$
along $\Omega$ planarises $J$ after at most one deletion, making $G$ two-apex.
If deleting the edges of a triangle makes $(E,\Omega)$ rural, the same gluing
makes $J$ planar after deleting three edges, giving $|E(J)|\leq 3|V(J)|-3$, which
contradicts $\delta(J)\geq6$.

\medskip\noindent\emph{Stage~3: Finding $q$ annular rails and combing the forest.}
In the remaining outcome, $(E,\Omega)$ has an $s$-nested planar truncation
$(E_*,\Omega_*)$ containing one of the four configurations and hence its
witnessing forest $F_0$ from Lemma~\ref{lem:kntw-forest}(1) (with at most $12$
toes, at most $5$ leaves per tree, and at most $40$ suppressed edges). Inside
the $s$-nest of $(E_*,\Omega_*)$, select one of the $81$ closed bands of
$p+2q+10$ cycles avoiding all endpoints of the suppressed edges of $F_0$; let
$C_0$ be its boundary cycle closest to the non-planar side (leaving at least one
spare ring on its far side).

We claim there exist $q$ pairwise vertex-disjoint paths in the genuine closed
annulus between $D$ and $C_0$. Suppose not, and choose an inclusion-minimal
$D$--$C_0$ separator $Z$ of size at most $q-1$ in that closed annulus (endpoints
permitted). In the closed disc bounded by $C_0$ on the receiver side, add a new
exterior vertex $s_0$ adjacent to all of $C_0$, forming a simple plane graph. In
$J-Z$, the component $U$ containing the connected protected path
$P_{\mathrm{prot}}$ strictly inside $D$ cannot meet $C_0$, for a path from $D$
to $C_0$ would contain an annular $D$--$C_0$ segment avoiding $Z$. By the
genuine-disc property, every edge of $J$ incident with $U$ lies inside this disc,
so $T_0:=N_J(U)\subseteq Z$. Moreover, every vertex $z\in Z$ is adjacent to the
component $H_0$ of $s_0$ after deleting $Z$: this is immediate if $z\in V(C_0)$,
and otherwise minimality of $Z$ gives an annular $D$--$C_0$ path meeting $Z$
only at $z$, whose suffix from $z$ to $C_0$ lies in $H_0$. Keeping all edges
incident with $U$ and contracting $H_0$ to a single vertex (retaining one edge
to each vertex of $T_0$), then deleting a tapered open neighbourhood of this
star, draws $U\cup T_0$ (with all edges incident with $U$) in a closed disc with
$T_0$ on the boundary and every vertex of $U$ retaining its full $J$-degree, at
least~$6$. The DeVos--Seymour disc bound~\cite[Theorem~3.1]{DS2003} now yields
\[
P\leq |U\cup T_0|\leq f_{\mathrm{DS}}(|T_0|)\leq f_{\mathrm{DS}}(q-1)<P,
\]
a contradiction.

Therefore $q$ disjoint $D$--$C_0$ paths exist. By Menger's theorem, there exist
$q$ pairwise vertex-disjoint paths from $C_0$ to the $q$ gateways meeting the
receiver only at the gateways: any cut of size less than $q$ misses one of the
$q$ paths from $C_0$ to $D$, one of the $q$ planted rails from the gateways, and
one of the $q$ protective cycles outside $D$, which connects them. Trimming each
path to the segment from its last visit to $C_0$ before its first visit to the
opposite end cycle of the junction-free band and applying Lemma~\ref{lem:annulus}
inside the band produces $p+q$ concentric cycles orthogonal to $q$ disjoint
rails across the band (keeping the $q$ original paths to the gateways separately
for the final link). Reserve the $q$ cycles closest to the receiver as guards,
and use the remaining $p$ cycles as a $(p,q)$-railed annulus for linkage combing.

Split each junction of $F_0$ (all lying outside the shortened closed annulus)
into separate terminals for its incident forest edges, turning the at most $40$
suppressed edges of $F_0$ into a linkage with prescribed terminal pairs. Applying
Corollary~1 of~\cite{GST2022} and identifying the split terminals back replaces
$F_0$ by a subdivision of the same forest using no new edges outside the annulus
and meeting the middle $5$-cycle belt strictly along rails. Consequently every
active rail crossing the central ring $C_{\mathrm{mid}}$ of the belt traverses
the belt once. Cut each active rail at its last vertex on $C_{\mathrm{mid}}$
towards the receiver, calling these $t\leq q$ vertices \emph{ports}.

\medskip\noindent\emph{Stage~4: Linking to the receiver and upgrading to $K_7$.}
On the non-planar side of the $t$ ports, every component of the retained outer
forest $F_{\mathrm{out}}$ is a tree meeting the port set in at most $5$ ports
(each exit edge leads to a distinct original leaf of $F_0$ in the full tree). On
the receiver side of the ports, the remaining forest portion together with the
formal prolongations to the $(L+2)$-cylinder (and the two successive marked
subdivision vertices on each port arm) forms one of the finite disc templates
$R_{\mathrm{disc}}$ embedded in our planted receiver.

By Menger's theorem, the $t$ ports link disjointly to $t$ of the $q$ gateways
strictly between $C_{\mathrm{mid}}$ and the receiver (any cut of size less than
$t$ misses a receiverward rail tail from an active port, one of the $q$ paths to the
gateways, and one of the $q$ reserved guard cycles connecting them). Disjointness
in the annulus preserves the cyclic order of the $t$ ports up to reversal and
cyclic shift. Realising the corresponding disc template $R_{\mathrm{disc}}$
inside the planted receiver and attaching the $t$ disjoint linking paths produces
a minor $H=F_{\mathrm{out}}\cup R_{\mathrm{disc}}$ of $J$ containing $F_0$
prolonged to the $(L+2)$-cylinder (and hence a $K_6$ minor by
Lemma~\ref{lem:kntw-forest}(1)) in which every vertex of $R_{\mathrm{disc}}$
(including the two successive marked subdivision vertices on each port arm) has
a connected preimage in $J$ containing a neighbour of~$a$.
Lemma~\ref{lem:kntw-forest}(2) now yields a $K_7$ minor in $G$, a contradiction.
\end{proof}

We now combine Theorem~\ref{thm:two-dispersed} and
Proposition~\ref{prop:one-dispersed} to clear all remaining dispersed major
apices and expose a completely unlabelled clean disc in~$F$.

\begin{lemma}\label{lem:clean-disc}
Fix an integer $a\geq0$, and let $A_1,W,Q,T,A_{\mathrm{maj}}$ be the spherical
output of Proposition~\ref{prop:vortex-cut} (with $|A_1|\leq a_1(a)$,
$|T|\leq u_1(a)$, and at most $b_1(a)$ designated faces of $Q$). Set $A=A_1$,
let $F$ be the connected component of $G[W]$ containing $Q$, and fix any finite
plane system of concentric cycles and pairwise disjoint guarded discs each
enclosing a prescribed square grid. If the respectful order $h$ of $Q$ is
sufficiently large (in terms of $a$ and the prescribed system), then either $G$
is two-apex, or $F$ contains a closed disc whose strict interior vertices have
no neighbour in $A$ and which contains a subdivision of the prescribed system of
cycles and guarded expanded grids (each containing the prescribed square grid as
a minor).
\end{lemma}

\begin{proof}
Suppose $G$ is not two-apex, and set $b=b_1(a)$. Note that $F$ is an induced
connected planar subgraph of $G$ whose edges to $V(G)\setminus(V(F)\cup A)$ all
have their $F$-endpoint in $T\cap V(F)$. If $|A_{\mathrm{maj}}|=2$, then by
Theorem~\ref{thm:two-dispersed} (with face bound $b$ and constants $d_1,m_1$)
at least one of the two major apices fails to have $m_1$ neighbours in $Q$
pairwise at distance at least $2d_1+1$. A maximal packing of its neighbours at
pairwise distance at least $2d_1+1$ has size at most $m_1-1$, so its entire
neighbourhood in $Q$ is covered by at most $m_1-1$ balls of radius $2d_1$
(diameter at most $4d_1$). Clear these groups successively using
Dvo\v r\'ak--Thomas Lemmas~33 and~34: since distances between surviving atoms
never increase under a clearing, at each step any nonempty surviving group lies
within a $(4d_1+4)$-zone about one of its survivors; clearing it costs at most
$4(4d_1+4)+2$ in respectful order and adds one designated face (while carrying
old designated open faces into the faces now containing them). After at most
$m_1-1$ clearings, we have at most $b'=b+m_1-1$ designated faces, and only the
single remaining major apex can see strict interior vertices of clean discs.

Next apply Proposition~\ref{prop:one-dispersed} to this remaining major apex with
face bound $b'$ (if $|A_{\mathrm{maj}}|=1$ originally, begin at this step with
$b'=b$; if $A_{\mathrm{maj}}=\varnothing$, set $Q_0=Q$ and $b''=b$ directly).
Because $G$ is not two-apex, this apex also fails the dispersion test of
Proposition~\ref{prop:one-dispersed} (with constants $d_2,m_2$), so at most
$m_2-1$ further zone clearings of radius $4d_2+4$ remove all of its neighbours
from the surviving $2$-cell drawing $Q_0\subseteq Q$, leaving at most
$b''=b'+m_2-1$ designated faces outside which \emph{no} vertex of $A$ sees any
strict interior vertex. All order losses depend only on $a$.

To plant the prescribed plane system, expand each square grid into a subcubic
plane graph by replacing every grid vertex by a small cycle (with one vertex per
incident grid edge, or a triangle at degree-$2$ corners), embed the entire
prescribed system of concentric cycles and disjoint guarded expanded grids in a
plane disc, and join $b''+1$ copies of this disc on their exterior sides by a
subcubic tree (fixing the rotation inside each copy by barycentric triangulation
and vertex-cycle replacement just as in Proposition~\ref{prop:one-dispersed}).
For sufficiently large respectful order of $Q_0$, Dvo\v r\'ak--Thomas Theorem~27
plants this subcubic template in $Q_0$; at least one of the $b''+1$ disjoint
closed copies avoids all $b''$ designated open faces, giving the required
unlabelled clean disc in~$F$.
\end{proof}

\subsection{Anchored torsos and deletion-robust short stars}\label{subsec:torso}

The remaining obstruction on the sphere is a pair of concentrated apices whose
neighbourhoods stay bounded inside a small region of the drawing. Here we use
Euler's formula to obtain configurations that survive bounded deletions, in four
steps: the unlabelled grids in the clean disc of Lemma~\ref{lem:clean-disc} have degree at least~$7$ in the
plane torso, creating an arbitrarily large degree surplus; an internally
four-connected torso with a bounded marked set and a bounded facial cover
(Lemma~\ref{lem:torso}) prevents triple-apex incidences from absorbing that
surplus; a quantitative Euler inequality (Lemma~\ref{lem:euler-surplus}) then
forces an unmarked degree-$5$ vertex with exactly two apex neighbours and a
short five-wheel closed star even after deleting an \emph{arbitrary} bounded
vertex set $H$ (Lemma~\ref{lem:short-star}); and survival under bounded
deletions lets us pack arbitrarily many disjoint configurations sharing a single
apex pair in Subsection~\ref{subsec:pinwheel}.

\begin{lemma}\label{lem:torso}
Let $G$ be a seven-connected $K_7$-minor-free graph, let $F\subseteq G$ be a
connected induced plane subgraph, and let $T\subseteq V(F)$ and
$A\subseteq V(G)\setminus V(F)$ satisfy $N_G(F-T)\setminus V(F)\subseteq A$.
Write $l=|A|$, $t=|T|$, $s=\binom{l}{3}$, $q=\binom{l}{4}$, and set
\[
r=3s \qquad\text{and}\qquad e=4t+97q+15s+291\cdot 2^{l+t+3s}.
\]
Suppose $n>t+3$ and $F$ contains a subgraph $K$ of treewidth at least $n+r$
every vertex of which has at most one neighbour in $A$. Then there exist a
simple $3$-connected plane torso $B$ on a subset of $V(F)$ (obtained as an
anchored plane minor of $F-R$ for a reserved set $R\subseteq V(F)$ of size at
most~$r$), a marked set $E\subseteq V(B)$ of size at most $4e$, and a family
$\mathcal F$ of at most $15s$ faces of $B$, such that:
\begin{enumerate}
\item $B$ is internally $4$-connected (every $3$-vertex cut of $B$ has a
singleton strict shore) and contains at least $n+1$ literal vertices of $K$;
\item every vertex $v\in V(B)\setminus E$ retains its exact $F$-neighbourhood by
actual edges of $F$ in their original cyclic order, has at most three neighbours
in $A$, and lies in no non-facial triangle of $B$;
\item writing $L(x)=N_G(x)\cap A$, every vertex $v\in V(B)\setminus E$ with
$d_F(v)\leq5$ and $|L(v)|\geq3$ lies on the boundary of some face in
$\mathcal F$.
\end{enumerate}
\end{lemma}

\begin{proof}
For each $3$-set $U\subseteq A$, greedily choose up to $3$ distinct vertices
$v\in V(F)\setminus T$ with $d_F(v)\leq5$ and $U\subseteq L(v)$ (stopping only
when no further such vertex exists), and let $R\subseteq V(F)$ be the union of
the chosen vertices across all $s$ triples. Then $|R|\leq 3s=r$, at most
$5r=15s$ vertices of $F-R$ have a neighbour in $R$, and
$\tw(K-R)\geq\tw(K)-r\geq n$.

Decompose $F-R$ recursively into simple plane torsos as follows. First separate
connected components and cutvertices; next split $2$-connected blocks along
$2$-cuts, adding the separator edge to both sides (each discarded open component
sees both vertices of the $2$-cut, so the virtual edge lifts through that
component). When a torso is $3$-connected, split along any $3$-cut $S$ having at
least two vertices in each strict shore, completing $S$ to a triangle on both
sides; each child remains $3$-connected (after deleting at most two vertices of
a child, paths through the omitted shore shortcut across the surviving separator
clique). To verify that the added triangle lifts as a simultaneous anchored
minor model on the omitted side, note that every omitted component sees all
three vertices of $S$. Two singleton omitted components already suffice
(assigning one to each of two roots). If an omitted component $D$ has at least
two vertices, we claim that $D$ together with $S$ contains a triangle minor
rooted at $S$: in the block-cut tree of the graph obtained from $D$ and $S$ by
keeping all $D$--$S$ edges (omitting edges inside $S$) and attaching a pendant
leaf to each vertex of $S$, the median of the three leaves cannot be a cutvertex
$c\in V(D)$ (otherwise $c$ and at most one vertex of $S$ would separate another
vertex of $D$ from the rest of $S$, contradicting $3$-connectivity), so it is a
$2$-connected block receiving three disjoint links from $S$; taking a cycle
through two of the three ports and (if needed) a $2$-fan from the third port to
that cycle yields a rooted triangle minor. Simplifying parallel edges and
composing these anchored lifts along any branch of the recursion shows that
every final torso is an anchored plane minor of $F-R$ (fixing each retained
vertex inside its own branch set) and is internally $4$-connected.

All splits strictly decrease vertex count, and gluing the children's
tree-decompositions at bags containing their separator cliques gives a
tree-decomposition of $F-R$ whose bags are the final torsos. Since
$\tw(K-R)\geq n$, some final torso $B$ contains at least $n+1$ literal vertices
of $K$. Moreover, every component $D$ of $(F-R)-V(B)$ has at most three contacts
on $B$ (by induction along the splits, the surviving contacts of any discarded
component form a clique of size at most~$3$, and every virtual edge of $B$ joins
two contacts of some discarded component).

We now build the marked set $E\subseteq V(B)$. Start with $E_0$ consisting of:
\begin{itemize}
\item all surviving vertices of $T\cap V(B)$ (at most $t$);
\item all vertices of $B$ with $|L(v)|\geq4$ (at most $97q$ by
Lemma~\ref{lem:low-contact}(1));
\item all neighbours of $R$ in $B$ (at most $15s$); and
\item all contacts on $B$ of every component of $(F-R)-V(B)$.
\end{itemize}
To bound the last item, each component of $(F-R)-V(B)$ containing a vertex of $T$
contributes at most $3$ contacts (at most $3t$ in total). Every remaining
component of $(F-R)-V(B)$ avoids $T$ and is therefore an actual component of
$G-(A\cup T\cup R\cup (V(B)\setminus T))$ with at most $3$ contacts in
$V(B)\setminus T$. Since $|V(B)\setminus T|\geq n+1-t\geq4$,
Lemma~\ref{lem:low-contact}(2) bounds their total contacts in $V(B)\setminus T$
by $291\cdot 2^{l+t+r}$. Hence $|E_0|\leq 4t+97q+15s+291\cdot 2^{l+t+3s}=e$.
Every vertex $v\in V(B)\setminus E_0$ is incident with no virtual edge and no
discarded component or vertex of $R$, so it retains its exact $F$-neighbourhood
in its original cyclic order, has $|L(v)|\leq3$, and satisfies
$d_B(v)=d_F(v)\geq 7-3=4$. In particular, every degree-$3$ vertex of $B$ lies in
$E_0$. Let $E$ be obtained from $E_0$ by adding all torso neighbours of
degree-$3$ vertices of $B$; then $|E|\leq 4e$. Because $B$ is internally
$4$-connected, any non-facial triangle of $B$ separates a singleton of degree~$3$
from the rest of $B$, so no non-facial triangle contains any vertex outside~$E$.

Finally, fix a $3$-set $U\subseteq A$ and consider all surviving vertices
$v\in V(B)\setminus E$ with $d_F(v)\leq5$ and $U\subseteq L(v)$. If any such
vertex exists, it avoided $R$ and $T$, so $R$ already contains $3$ distinct
vertices seeing all of $U$. Greedily choose a maximal subset of these unmarked
vertices in $B$ that are pairwise non-cofacial. We claim at most $3$ vertices
are chosen. If $4$ were chosen, then since $B$ is a simple $3$-connected plane
graph, Theorem~9 of Fabila-Monroy and Wood~\cite{FMW2013} would supply a
$K_4$-minor model in $B$ rooted at those four vertices. Lifting through the
anchored minor model of $B$ in $F-R$ yields four pairwise adjacent connected
bags in $F-R$ each seeing all three vertices of $U$; assigning the three
reserved vertices in $R$ to supply any missing edges among the vertices of $U$
completes a $K_7$ minor in $G$, a contradiction. By maximality, every surviving
unmarked vertex $v\in V(B)\setminus E$ with $d_F(v)\leq5$ and $U\subseteq L(v)$
lies on a face of $B$ incident with one of the at most $3$ chosen vertices.
Since each chosen vertex lies outside $E$ and has $d_B(v)=d_F(v)\leq5$, it is
incident with at most $5$ faces of $B$. Collecting these at most $15$ faces over
all $s=\binom{l}{3}$ triples yields the required family $\mathcal F$ of at most
$15s$ faces.
\end{proof}

Before applying Lemma~\ref{lem:torso}, we isolate the underlying Euler-counting
inequality for a $3$-connected plane graph with bounded markings.

\begin{lemma}\label{lem:euler-surplus}
Let $B$ be a simple $3$-connected plane graph, let $E\subseteq V(B)$, and let
$\mathcal P$ be a family of $p$ faces of $B$. Suppose every vertex
$v\in V(B)\setminus E$ has $d_B(v)\geq4$, and every vertex
$v\in V(B)\setminus E$ lying on no face of $\mathcal P$ has $d_B(v)\geq5$. Let
$U$ be the set of vertices $x\in V(B)\setminus E$ of degree~$5$ lying on no face
of $\mathcal P$ such that every face of $B$ incident with $x$ has length at
most~$5$ and avoids $E$. Writing $\Phi_+=\sum_{v\in V(B)}(d_B(v)-6)^+$ and
$\Phi_E=\sum_{v\in E}(d_B(v)-6)^+$, we have
\[
|U|\geq 12 + \Phi_+ - \Phi_E - 9|E| - 6p.
\]
\end{lemma}

\begin{proof}
Write $d_v=d_B(v)$. Because $B$ is a simple $3$-connected plane graph, every
face boundary is a simple cycle of length at least~$3$ and Euler's formula gives
\[
\sum_{v\in V(B)}(6-d_v)^+ = 12 + \Phi_+ + 2\sum_{f}(|f|-3).
\]
On the left-hand side, each $v\in E$ has $d_v\geq3$ and contributes at most~$3$
(at most $3|E|$ in total). Each $v\notin E$ lying on a face of $\mathcal P$ has
$d_v\geq4$ (so $(6-d_v)^+\leq2$), contributing at most $2\sum_{f\in\mathcal P}|f|$
in total. Every remaining deficient vertex $v$ lies outside $E$ and off
$\mathcal P$, so by hypothesis $d_v=5$ (contributing~$1$). If $v\notin U$, then
$v$ is either adjacent to $E$ (which includes every unmarked vertex on a
triangular face meeting $E$), or lies on an unselected face $f\notin\mathcal P$
of length $|f|\geq6$, or lies on an unselected face $f\notin\mathcal P$ of
length $|f|\in\{4,5\}$ containing some $u\in E$ without being in $E\cup N_B(E)$.
The vertices adjacent to $E$ number at most $\sum_{u\in E}d_u\leq 6|E|+\Phi_E$.
On any unselected face $f$ with $|f|\geq6$, we have $|f|\leq 2(|f|-3)$; on any
unselected face $f$ with $|f|\in\{4,5\}$ containing $u\in E$, the simple cycle
$\partial f$ already has $u$ and its two distinct neighbours on $\partial f$ in
$E\cup N_B(E)$, leaving at most $|f|-3\leq 2(|f|-3)$ further vertices on~$f$.
Summing these bounds gives
\[
\sum_{v\in V(B)}(6-d_v)^+ \leq 3|E| + 2\sum_{f\in\mathcal P}|f| + |U|
+ (6|E|+\Phi_E) + 2\sum_{f\notin\mathcal P}(|f|-3).
\]
Comparing with Euler's formula and using
$2\sum_{f\in\mathcal P}|f|-2\sum_{f\in\mathcal P}(|f|-3)=6p$ yields
$|U|\geq 12+\Phi_+-\Phi_E-9|E|-6p$.
\end{proof}

We now show that planting enough disjoint guarded grids inside the clean disc of
Lemma~\ref{lem:clean-disc} guarantees a genuine short five-wheel closed star and
a four-fan to the grids even after deleting an \emph{arbitrary} bounded set
$H\subseteq V(F)$.

For a vertex $x$ in a plane graph, its \emph{closed star} is the union of all
edges incident with $x$ and the boundaries of all faces incident with~$x$. We
shall call a closed star \emph{short} if $x$ has degree~$5$, all five faces
incident with $x$ are bounded by simple cycles of length at most~$5$, and their
union is a closed disc whose rim is a cycle (just as in a $3$-connected plane
graph). Since the path along each incident face between consecutive neighbours of
$x$ has length at most~$3$, every short closed star has at most $16$ vertices. A
\emph{$k$-fan} from $x$ to a set $Y$ is a family of $k$ paths meeting only at $x$
and terminating at $k$ distinct vertices of~$Y$.

Fix integers $a_*,j\geq0$ bounding $|A|$ and $|T|$. Inside the unlabelled clean
disc of Lemma~\ref{lem:clean-disc}, place an innermost circle enclosing a region
containing $g$ pairwise disjoint guard discs, each strictly enclosing a
subdivided expanded grid of width $w$, and let $Y$ denote the union of the vertex
sets of these $g$ grids. Around this innermost circle, place any prescribed
number of concentric working cycles, followed by $20$ further buffer cycles
strictly inside the clean disc. Because every vertex of $Y$ has no neighbour in
$A$ and any short closed star centred at a vertex seeing $A$ has at most $16$
vertices (diameter at most $15$), no such short closed star can reach the working
annulus across the $20$ buffer cycles.

\begin{lemma}\label{lem:short-star}
For every integer $h\geq0$, the number $g$ and width $w$ of the guarded grids in
the clean disc can be chosen (depending only on $h,a_*,j$) so that for
\emph{every} set $H\subseteq V(F)$ of size at most~$h$, there exists a vertex
$x\in V(F)\setminus H$ of degree~$5$ in $F$ with $|N_G(x)\cap A|=2$ whose closed
star in $F$ is short and disjoint from $H$, together with a $4$-fan from $x$ to
$Y$ in $F-H$.
\end{lemma}

\begin{proof}
Set $g=h+1$. For any $H\subseteq V(F)$ with $|H|\leq h$, at least one of the
$h+1$ disjoint closed guard discs avoids $H$; let $K$ be its enclosed grid, which
has no neighbour in $A\cup H$. Let $F'$ be the component of $F-H$ containing $K$.
Apply Lemma~\ref{lem:torso} to the connected induced plane graph $F'$ with
exceptional set $A'=A\cup H$ (of size at most $a_*+h$) and boundary
$T'=T\cap V(F')$ (of size at most $j$). This produces an internally $4$-connected
simple plane torso $B$, a marked set $E\subseteq V(B)$, and a facial cover
$\mathcal F$ of sizes bounded purely in terms of $a_*+h$ and $j$.

Endow $B$ with the plane embedding inherited from its anchored plane minor
construction in $F'$. For each face $f$ of the connected plane graph $F'$ that
contains at least one point of $H$, all surviving vertices of $V(B)$ lying on
$\partial f$ lie on a single face of $B$: placing a dummy star vertex inside $f$
joined to one corner at each such anchor and carrying that star through the plane
minor operations (keeping its centre untouched) embeds the star in a single face
of $B$. Adding one such face of $B$ to $\mathcal F$ for each of the at most $h$
faces of $F'$ containing a point of $H$ yields an augmented face family
$\mathcal P$ of size $p=|\mathcal P|\leq |\mathcal F|+h$, such that every
surviving neighbour in $F'$ of any vertex of $H$ lies on a face of $\mathcal P$.
Choosing the grid width $w$ large enough in terms of the uniform upper bounds on
$|E|$ and $p$, we ensure via Lemma~\ref{lem:torso}(1) that $B$ contains at least
$n+1$ literal vertices of $K$, where $n>10|E|+6p+j+5$.

We verify the hypotheses of Lemma~\ref{lem:euler-surplus} on $(B,E,\mathcal P)$.
By Lemma~\ref{lem:torso}(2), every $v\in V(B)\setminus E$ retains its exact
$F'$-degree and has at most three neighbours in $A'$, so
$d_B(v)=d_{F'}(v)\geq 7-3=4$. If in addition $v$ lies on no face of $\mathcal P$
and $d_B(v)\leq5$, then $v$ has no neighbour in $H$ (as all neighbours of $H$
lie on $\mathcal P$) and at most two neighbours in $A'$ by
Lemma~\ref{lem:torso}(3), so $\delta(G)\geq7$ forces $d_B(v)=5$ and
$|N_G(v)\cap A|=2$. Each of the at least $n+1-|E|$ literal vertices of $K$ in
$V(B)\setminus E$ has no neighbour in $A'$ and therefore has degree at least~$7$
in $B$, contributing at least~$1$ to $\Phi_+-\Phi_E$. Thus
Lemma~\ref{lem:euler-surplus} gives
\[
|U|\geq 12 + (n+1-|E|) - 9|E| - 6p > 12,
\]
so $U$ contains a vertex $x\in V(B)\setminus E$ lying on no face of $\mathcal P$,
of degree~$5$ in $B$ with $|N_G(x)\cap A|=2$, such that every face of $B$
incident with $x$ has length at most~$5$ and avoids~$E$.

Every vertex on the five faces of $B$ incident with $x$ lies outside $E$, so by
Lemma~\ref{lem:torso}(2) each retains its exact $F'$-edges in their original
cyclic order. Tracing the same facial corners shows that the five facial cycles
at $x$ in $B$ are actual facial cycles at $x$ in $F'$. None of these five open
faces can contain a point of $H$ (otherwise $x$ would lie on an augmented face of
$\mathcal P$); since $F'$ is an induced component of $F-H$, none of these five
open faces can contain any component of $F-V(F')$ either. Thus all five cycles
bound actual faces of $F$, and because $B$ is $3$-connected, $B-x$ is
$2$-connected and the rim of the closed star of $x$ is a cycle. Hence the closed
star of $x$ in $F$ is short and disjoint from~$H$.

Finally, $B$ admits a $4$-fan from $x$ to the set $K_B$ of literal vertices of
$K$ in $B$: any vertex cut $S\subseteq V(B)\setminus\{x\}$ of size at most~$3$
separating $x$ from $K_B$ leaves at least $n+1-3\geq2$ vertices of $K_B$ on one
side and at least $2$ vertices on the $x$-side (since $d_B(x)=5$), contradicting
internal $4$-connectivity of $B$. Lifting this $4$-fan through the anchored
minor model of $B$ in $F'$ (keeping $x$ as a singleton since $x\notin E$ has no
virtual or discarded incidences) yields a $4$-fan from $x$ to $Y$ in
$F'\subseteq F-H$.
\end{proof}

\subsection{Spider packing, circular ladders and the pinwheel theorem}\label{subsec:pinwheel}

\begin{lemma}\label{lem:many-fans}
For every integer $u\geq1$, the clean disc of Lemma~\ref{lem:clean-disc} can be
chosen so that $F$ contains $u$ pairwise vertex-disjoint $3$-fans to $Y$ whose
centres share the same pair of neighbours $\{a_1,a_2\}\subseteq A$ and have
pairwise vertex-disjoint short closed stars in~$F$.
\end{lemma}

\begin{proof}
Set $k=(u-1)\max\{1,\binom{a_*}{2}\}+1$ and $m=4k+1$. Let $z=z(m,4)$ be the
universal hitting-set constant of the spider packing theorem of Liu and
Thomas~\cite[Theorem~3.5]{LT2019} for $m$ disjoint $4$-fans, and choose the
guarded grids in Lemma~\ref{lem:short-star} for deletion budget $h=16km+z$. Note
that $|A|\geq2$ automatically if the clean disc exists (otherwise
Lemma~\ref{lem:short-star} with $H=\varnothing$ already gives a contradiction).

We run $k$ successive rounds. At the start of round $i$ ($1\leq i\leq k$), let
$W$ be the union of all short closed stars of the centres selected in earlier
rounds, so $|W|\leq 16(i-1)m\leq 16km$. Let $X_i$ be the set of all vertices
$x\in V(F)$ of degree~$5$ in $F$ with $|N_G(x)\cap A|=2$ whose closed star in $F$
is short and disjoint from $W$; note that $X_i\cap Y=\varnothing$ because $Y$ is
unlabelled. Apply~\cite[Theorem~3.5]{LT2019} in $F$ with source set $X_i$ and
target set $Y$: either there are $m$ pairwise vertex-disjoint $4$-fans from $X_i$
to $Y$, or there is a set $Z\subseteq V(F)$ of size at most $z$ meeting every
such $4$-fan. The second alternative is impossible, since
Lemma~\ref{lem:short-star} applied with $H=W\cup Z$ (of size at most $h$) yields
a $4$-fan from a centre in $X_i$ to $Y$ avoiding~$Z$. Thus each round produces
$m$ pairwise vertex-disjoint $4$-fans whose centres lie in $X_i$.

For each $4$-fan in round $i$, form a $4$-vertex \emph{block} consisting of its
centre together with the first neighbours of the centre along three of its four
arms. The union $U_i$ of all $m$ blocks of round $i$ links vertex-disjointly to
$Y$ (using the fourth arm from each centre and the tails of the other three arms
from the chosen neighbours). Moreover, because every centre of round $i$ has its
short closed star disjoint from all earlier stars, the blocks of round $i$ are
disjoint from all blocks of earlier rounds.

We now select one block from each round inductively so that the union $I_i$ of
the $i$ chosen blocks ($|I_i|=4i$) links vertex-disjointly to $Y$. Take any block
of round~$1$ for $I_1$. Given $I_{i-1}$ ($|I_{i-1}|=4(i-1)<m$), consider the
standard unit vertex-capacity flow network for vertex-disjoint paths to $Y$,
joining a supersource $s^*$ by unit-capacity arcs to every vertex in
$I_{i-1}\cup U_i$ (the two sets are disjoint). Start from an integral flow of
value $|I_{i-1}|$ saturating all source arcs into $I_{i-1}$, and augment to a
maximum integral flow. Augmenting paths never cancel a saturated outgoing arc at
$s^*$, so all arcs into $I_{i-1}$ remain saturated; meanwhile the maximum flow
has value at least $|U_i|=4m$ because $U_i$ is linkable to $Y$. Hence at most
$|I_{i-1}|<m$ arcs from $s^*$ into $U_i$ remain unsaturated, so by pigeonhole at
least one entire $4$-vertex block $B_i\subseteq U_i$ has all four of its vertices
saturated, allowing us to set $I_i=I_{i-1}\cup B_i$.

At the end of round $k$, take the $4k$ vertex-disjoint paths from $I_k$ to $Y$.
Discard the path starting at each chosen centre and connect that centre directly
by its three incident edges to the three chosen neighbours in its block; because
every block vertex was occupied by the joint linkage, the resulting $k$
three-fans are pairwise vertex-disjoint, and their centres have pairwise disjoint
short closed stars. By the pigeonhole principle, at least $u$ of these $k$
centres share the same pair $\{a_1,a_2\}\subseteq A$ of neighbours.
\end{proof}

\begin{figure}[t]
\centering
\begin{tikzpicture}[scale=0.88, every node/.style={font=\small}]
\begin{scope}[xshift=0cm]
  \draw[thick] (-2.2,0) -- (2.2,0) node[right] {$C$};
  \draw[thick] (-2.2,-1.1) -- (2.2,-1.1) node[right] {$D$};
  \coordinate (x) at (0,1.65);
  \coordinate (n1) at (-0.9,1.25);
  \coordinate (n2) at (0,1.0);
  \coordinate (n3) at (0.9,1.25);
  \coordinate (n4) at (0.65,2.25);
  \coordinate (n5) at (-0.65,2.25);
  \fill[black!7] (n1) -- (n2) -- (n3) -- (n4) -- (n5) -- cycle;
  \draw[dotted,black!60] (n1) -- (n2) -- (n3) -- (n4) -- (n5) -- cycle;
  \draw[black!45] (x) -- (n4) (x) -- (n5) (x) -- (n3);
  \draw[very thick] (-1.5,0) node[below] {$l$} .. controls (-1.3,0.7) .. (n1)
    -- (n5) -- (n4) -- (n3) .. controls (1.3,0.7) .. (1.5,0) node[below] {$r'$};
  \draw[very thick, densely dashed] (n1) -- (x) -- (n2) -- (0,0) -- (0,-1.1);
  \node[below left] at (0,0) {$m$};
  \fill (x) circle (2.2pt) node[above=2pt] {$x$};
  \fill (n1) circle (1.8pt) node[left=1pt] {$v$};
  \fill (n3) circle (1.8pt) node[right=1pt] {$w$};
  \fill (-1.5,0) circle (1.8pt) (0,0) circle (1.8pt) (1.5,0) circle (1.8pt) (0,-1.1) circle (1.8pt);
  \node[align=center] at (0,-1.95) {(a) Local star bypass (solid)\\and rung via $x$ (dashed)};
\end{scope}

\begin{scope}[xshift=7.8cm]
  \draw[thick] (-2.7,0) -- (2.7,0) node[right] {$C$};
  \draw[thick] (-2.7,-1.1) -- (2.7,-1.1) node[right] {$D$};
  \draw[dotted,thick] (0,-1.35) -- (0,2.25);
  \foreach \k/\lx/\rx/\h in {1/-2.2/2.2/2.05, 2/-1.5/1.5/1.45, 3/-0.8/0.8/0.85} {
    \draw[thick] (\lx,0) .. controls (\lx,\h) and (\rx,\h) .. (\rx,0);
    \fill (\lx,0) circle (1.8pt) (\rx,0) circle (1.8pt);
    \fill (0,{0.75*\h}) circle (2.2pt);
  }
  \draw[very thick] (-2.2,0) -- (-2.2,-1.1) -- (-0.8,-1.1) -- (-0.8,0) -- cycle;
  \draw[very thick] (0.8,0) -- (0.8,-1.1) -- (2.2,-1.1) -- (2.2,0) -- cycle;
  \node at (-1.5,-0.55) {\footnotesize arc $1$};
  \node at (1.5,-0.55) {\footnotesize arc $2$};
  \node[align=center] at (0,-1.95) {(b) Nested crossing intervals\\closed via $D$};
\end{scope}
\end{tikzpicture}
\caption{Routing the retained three-fans into a $104$-rung circular ladder in
Lemma~\ref{lem:ladder-pinwheel}: (a)~routing the $l$--$r'$ bypass around the
short closed star of $x$ away from $P_m$ so $x$ sits strictly inside the rung;
(b)~in the nested-interval alternative, closing the two endpoint arcs along
disjoint subarcs of~$D$.}\label{fig:bypass}
\end{figure}
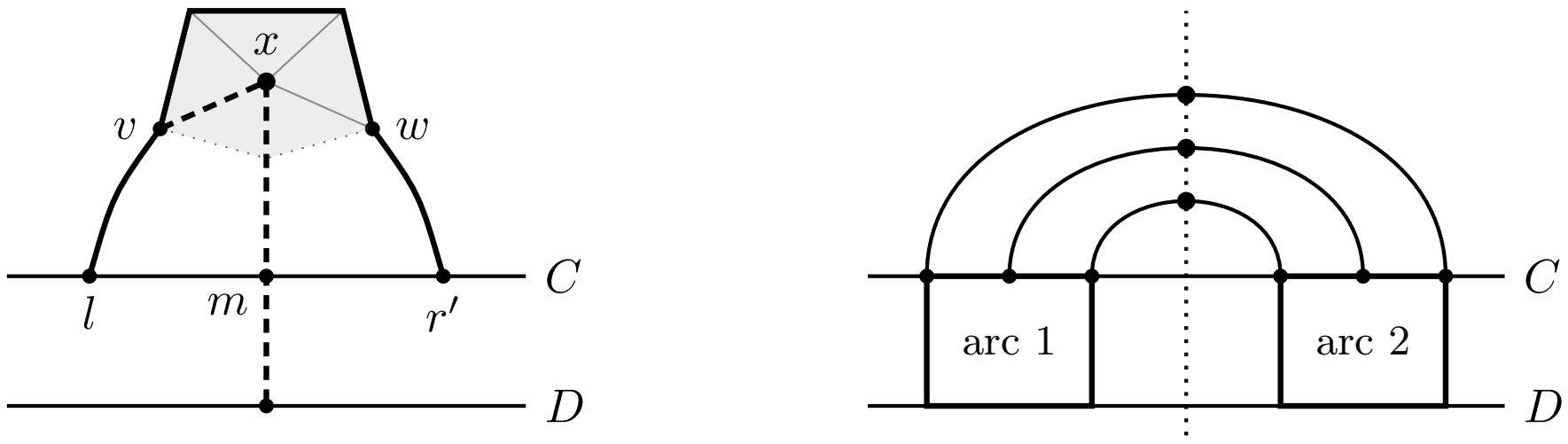

\begin{lemma}\label{lem:ladder-pinwheel}
Let $G$ be a seven-connected $K_7$-minor-free graph, let $a_1,a_2\in V(G)$ be
distinct, and let $F\subseteq G-\{a_1,a_2\}$ be a plane subgraph carrying the
clean disc and $u$ vertex-disjoint $3$-fans of Lemma~\ref{lem:many-fans} with
shared apex pair $\{a_1,a_2\}$. Put $r=104$, $N=(r-1)^2+1$, and $u=33N$. If the
clean disc contains at least $3u+5$ concentric working cycles between the
innermost circle enclosing $Y$ and the $20$ outer buffer cycles, then
$G-\{a_1,a_2\}$ is planar.
\end{lemma}

\begin{proof}
Truncate each of the $3u$ fan arms at its first contact with the innermost circle
enclosing $Y$, and remove its initial edge from the centre. The resulting $3u$
pairwise disjoint paths start at $3u$ distinct neighbours of the centres (all
strictly outside the $20$ buffer cycles) and meet the innermost circle only at
their endpoints. Viewing the sphere outside the innermost circle as a closed
plane disc (and the region outside the outermost working cycle as its inner disc,
containing all starts and all short closed stars), apply Lemma~\ref{lem:annulus}
with $t=3u$ and $s=2$ (using the $3u+5$ working cycles). This yields $3u$
pairwise disjoint paths with the same starting vertices and two disjoint
concentric cycles $C$ and $D$ (ordered outward from the centres towards $Y$) such
that each path meets both $C$ and $D$ in a nonempty path; reattach the initial
edges from the centres (which avoid the working annulus and all new paths).

Temporarily contract each intersection path of a fan arm with $C$ or $D$ to a
single vertex. In this plane minor, each $3$-fan stops at three distinct feet on
$C$ and continues via three private disjoint segments across the open annulus
between $C$ and $D$ to three feet on $D$, preserving cyclic order up to reversal;
every short closed star lies strictly on the centre side of $C$ and is untouched.
Because some rerouted fan arms may now pass through the short closed star of
another centre, form a directed conflict graph on the $u$ centres by putting an
arc from $x$ to $y$ whenever $x\ne y$ and the fan of $y$ meets the short closed star of $x$.
Since the $u$ fans are pairwise disjoint and each closed star has at most $16$
vertices, every vertex has outdegree at most $16$. Thus every induced subgraph of
the underlying conflict graph has average degree at most $32$, so greedy
colouring in reverse minimum-degree order extracts an independent set of at least
$u/33=N$ centres. Retain only these $N$ fans: now their short closed stars are
pairwise disjoint and each star avoids every other retained fan.

Next record a local bypass for any retained fan with centre $x$, arms
$P_l,P_m,P_{r'}$ truncated at their three feet $l,m,r'\in V(C)$
(Figure~\ref{fig:bypass}(a)). The path $P_l\cup P_{r'}$ splits the centre-side
disc of $C$ into two subdiscs. On the side not containing $P_m-x$, follow the
outer boundary arcs (away from $x$) of the consecutive faces incident with $x$
from the first edge of $P_l$ to the first edge of $P_{r'}$. Since these open
faces cannot cross $P_l\cup P_{r'}$ and their closures avoid both $C$ and
$P_m-x$, trimming this walk yields a path inside the closed star of $x$ from a
vertex $v\in V(P_l-x)$ to a vertex $w\in V(P_{r'}-x)$ meeting $P_l\cup P_{r'}$
only at $v,w$ and completely avoiding $x$ and $P_m$. Concatenating the tail of
$P_l$ from $l$ to $v$, this bypass from $v$ to $w$, and the tail of $P_{r'}$ from
$w$ to $r'$ yields an $l$--$r'$ path avoiding $x$ and $P_m$, while following
$P_l$ from $v$ to $x$ and then $P_m$ to $m$ forms a rung from the internal vertex
$v$ through $x$ strictly internally to $m$.

Cut the cyclic order on $C$ at an unused interior point of an edge, and associate
to each of the $N$ fans the closed linear interval on $C$ between its first and
last feet. If $r$ of these intervals are pairwise disjoint, label the three feet
of each chosen fan in order as $l,m,r'$ and apply the local bypass above: take
$D$ as one rim cycle, replace each $l$--$r'$ interval on $C$ by its $l$--$r'$
bypass to form the second rim cycle, and continue each $v$--$m$ rung along the
private $C$--$D$ segment of $m$ to $D$. This forms a subdivision of the $r$-rung
circular ladder in which every centre $x$ lies strictly inside its own rung.

Otherwise, no $r$ intervals are disjoint. Repeatedly picking the interval with
earliest right endpoint and discarding all intervals meeting that endpoint
selects at most $r-1$ points hitting all $N=(r-1)^2+1$ intervals; hence some
single point $p$ lies in at least $r$ intervals (and may be nudged slightly to
lie strictly inside all $r$ of them, since all endpoints are distinct). For each
of these $r$ fans, keep only the path through its centre $x$ joining its first
foot (to the left of $p$) to its last foot (to the right of $p$). Because these
$r$ paths are pairwise vertex-disjoint inside the centre-side plane disc of $C$,
no two pairs of endpoints can alternate around $C$; hence ordering the first feet
as $l_1<\dots<l_r<p$ automatically nests the last feet as $p<r_r<\dots<r_1$.
Take the two minimal subarcs of $C$ spanning $\{l_1,\dots,l_r\}$ and
$\{r_r,\dots,r_1\}$; close each subarc into a cycle using the private $C$--$D$
segments from its two extreme feet together with the subarc of $D$ matching the
same cyclic interval on $D$ as on $C$ (avoiding the other group's extreme feet,
as in Figure~\ref{fig:bypass}(b)). The $r$ paths between the paired feet form $r$
disjoint rungs matching the two rim cycles in the same cyclic order (up to
reversal), again with each centre $x$ strictly inside its rung.

Finally, uncontract every contracted intersection path on $C$ and $D$: at any
contracted path serving as a degree-$3$ ladder vertex, join its three incident
contacts along the path to their median (allocating the three segments to the
three incident ladder edges); at any contracted path traversed by a single ladder
edge, keep the subpath between its two contacts. Because all contracted paths are
disjoint and avoid every centre $x$, this produces a literal subdivision of the
$104$-rung circular ladder in $G-\{a_1,a_2\}$ with each of the $104$ centres
strictly inside its own rung. On every even rung, prescribe the apex set
$\{a_1,a_2\}$ together with the two edges from $\{a_1,a_2\}$ to that rung's
interior centre; distinct rungs have distinct centres, so all four feasibility
conditions for a pinwheel mould in~\cite[\S9]{NT2016} hold (using the
interior-attachment alternative in~(iv)). Since $G$ is seven-connected (in
particular $6$-connected), $104=8(6\cdot 2+1)$, and $K_7\not\preceq G$, Theorem~(10.2)
of Norin and Thomas~\cite{NT2016} (with $t=2$) implies that $G-\{a_1,a_2\}$ is
planar.
\end{proof}

We can now assemble the complete high-order tangle theorem.

\begin{theorem}\label{thm:high-tangle}
There exists an absolute integer $\Theta\geq1$ such that every seven-connected
$K_7$-minor-free graph admitting a tangle of order at least~$\Theta$ (and in
particular every seven-connected $K_7$-minor-free graph of treewidth at least
$3\Theta$) is two-apex.
\end{theorem}

\begin{proof}
For each integer $a\geq0$, let $a_*=a_1(a)$ and $j=u_1(a)$ be the upper bounds on
$|A_1|$ and $|T|$ from Proposition~\ref{prop:vortex-cut}. Set $r=104$,
$N=(r-1)^2+1$, and $u=33N$ as in Lemma~\ref{lem:ladder-pinwheel}; this fixes the
number of rounds $k$ and deletion budget $h_{\mathrm{del}}$ in
Lemma~\ref{lem:many-fans}, which in turn fixes the number $g$ and width $w$ of
the guarded grids in Lemma~\ref{lem:short-star}. Together with the $3u+5$ working
cycles and $20$ outer buffer cycles, this defines a single finite clean-disc
system for each $a\geq0$. Let $h(a)$ be a sufficiently large respectful-order
threshold for Lemma~\ref{lem:clean-disc} at this parameter $a$, and let
$\varphi(a)$ be a nondecreasing positive majorant of
$\max\{\theta_1,\,b_0(a,h(a))\}$, where $\theta_1$ is the sphere threshold of
Theorem~\ref{thm:sphere-only} and $b_0(a,\cdot)$ is the input order requirement
of Proposition~\ref{prop:vortex-cut}.

Apply Dvo\v r\'ak--Thomas Theorem~28~\cite{DT2014} with excluded minor $K_7$ and
function $\varphi$, obtaining an absolute tangle order threshold $\Theta$ (and
exceptional-set bound $\alpha$). Suppose $G$ is seven-connected and
$K_7$-minor-free and carries a tangle $\mathcal T$ of order at least~$\Theta$.
Theorem~28 supplies an arrangement of $G-A_0$ ($|A_0|=a\leq\alpha$) whose linked
skeleton has respectful order at least $\varphi(a)\geq\theta_1$. By
Theorem~\ref{thm:sphere-only}, the arrangement lies on $S_0$. Applying
Proposition~\ref{prop:vortex-cut} and Lemma~\ref{lem:clean-disc} either yields a
two-apex deletion of $G$ directly, or exposes the unlabelled clean disc in $F$;
in the latter case Lemmas~\ref{lem:many-fans} and~\ref{lem:ladder-pinwheel}
produce two vertices $a_1,a_2$ with $G-\{a_1,a_2\}$ planar. Finally, as noted in
Section~\ref{sec:prelim}, $\tw(G)\geq3\Theta$ implies the existence of a tangle
of order~$\Theta$ via the bramble duality theorem of Seymour and
Thomas~\cite[(1.4)]{ST1993}.
\end{proof}

\section{Bounded treewidth forces two-apex planarity}\label{sec:bounded-tw}

In this section we prove an explicit upper bound $N_0(w)$, avoiding
well-quasi-ordering, on the order of any seven-connected $K_7$-minor-free graph
of treewidth at most~$w$ that is not two-apex (Theorem~\ref{thm:bounded-tw}),
and combine it with Theorem~\ref{thm:high-tangle} to complete the proof of
Theorem~\ref{thm:main}. After extracting a long linked chain from a lean
tree-decomposition and proving a cylindrical closure theorem in
Subsection~\ref{subsec:lean}, Subsection~\ref{subsec:norm} addresses a subtle
defect in printed condition~\textnormal{(L6)} of~\cite[Theorem~3.8]{KNTWbdtw}
(Remark~\ref{rem:L6}) by normalising bridges directly after stationary deletion
and proving a self-contained Return Lemma in $(2q+1)$-section collars, reducing
every advancing component to a cycle or a path. Subsection~\ref{subsec:path}
then closes cyclic and path components alike.

\subsection{Lean tree-decompositions and cylindrical portions}\label{subsec:lean}

\begin{lemma}\label{lem:lean-chain}
Let $w\geq7$ and $M\geq2$, and put $D=5\binom{w+1}{6}$. Every seven-connected
$K_7$-minor-free graph $G$ with $\tw(G)\leq w$ and
\[
|V(G)|>(w+1)\sum_{i=0}^{M^{w-6}-1}D^i
\]
admits a sequence of $M$ adhesions of the same size $k$ ($7\leq k\leq w$) along a
path in a reduced lean tree-decomposition of width at most~$w$, saturated in
order by $k$ pairwise vertex-disjoint paths (allowing a path to meet consecutive
adhesions at the same vertex).
\end{lemma}

\begin{proof}
By Bellenbaum and Diestel~\cite[Theorem~3]{BD2002}, $G$ admits a lean
tree-decomposition $(T,(W_t)_{t\in V(T)})$ of width at most~$w$, satisfying their
linkage condition~(T4$'$). Repeatedly contract any edge $tu\in E(T)$ with
$W_t\subseteq W_u$, keeping the larger bag~$W_u$. Running intersection preserves
all other adhesions, and leanness survives: any path between surviving bags that
used the contracted edge also crossed another edge incident with the smaller bag,
whose adhesion has size at most $|W_t|$. Every remaining edge of $T$ separates
two nonempty strict shores, so seven-connectivity forces every adhesion to have
size between $7$ and~$w$.

If a bag $W_t$ has $r\geq2$ incident branches in $T$, pick one component of
$G-W_t$ inside each branch. These $r$ components are pairwise disjoint, and each
has at least $7$ neighbours in $W_t$; mark $6$ such neighbours per component. No
$6$-subset of $W_t$ can be marked by $6$ components, as contracting those $6$
components would yield $K_{6,6}\succeq K_7$ (contract five matching edges and
keep the two remaining vertices separate). Hence $\Delta(T)\leq 5\binom{w+1}{6}=D$.

Root $T$ arbitrarily. Since $|W_t|\leq w+1$ for every $t\in V(T)$, the order
hypothesis forces $T$ to contain a path of at least $M^{w-6}$ edges. Consider the
word of adhesion sizes along this path, taking values in $\{7,\dots,w\}$. We
claim that any word over $\{k,\dots,w\}$ avoiding $M$ occurrences of the same
letter with no strictly smaller letter between them has length at most
$M^{w-k+1}-1$: by downward induction on $k$, the letter $k$ occurs at most $M-1$
times, splitting the word into at most $M$ subwords over $\{k+1,\dots,w\}$ each
of length at most $M^{w-k}-1$. Thus our path of length $M^{w-6}$ contains $M$
edges of equal adhesion size $k\in\{7,\dots,w\}$ with no smaller adhesion between
them. Applying~(T4$'$) to the first and last of these $M$ adhesions (viewed in
the two bags facing inward) yields $k$ pairwise disjoint paths; each intervening
adhesion separates the two ends and is met exactly once by each path, in order
along the nested shores.
\end{proof}

Notice that when $\tw(G)<7$, a leaf of a reduced tree-decomposition (or a sole
bag) always contains a vertex of degree at most $\tw(G)<7$, so no seven-connected
graph has treewidth less than~$7$.

\begin{remark}\label{rem:L6}
In~\cite[Theorem~3.8]{KNTWbdtw}, Kawarabayashi, Norin, Thomas and Wollan
introduce a stabilised linear decomposition satisfying properties~(L1)--(L8).
However, condition~(L6) as printed is triggered by a \emph{single edge} between
an advancing path and a stationary vertex, whereas the proof of their
Lemma~3.2 checks bridges only after deleting stationary vertices. At $p=7$ this
distinction is genuine: take a triangulated cylinder of circumference~$6$ with
$r\geq3$ rings (adding the same diagonal in every quadrilateral), cap both end
rings by vertices joined to their entire rings, and take the join of this
five-connected planar triangulation with~$K_2$. The resulting graph $G$ is
seven-connected, has bounded treewidth (bags consisting of consecutive pairs of
rings plus the two universal vertices and the relevant cap), excludes $K_7$
(deleting $K_2$ leaves a planar graph), and has both universal vertices in every
strict adhesion. In any long stabilised linear decomposition, some rail advances
and has a single edge to a universal stationary vertex; printed~(L6) together
with~(L8) would then force that rail to have five stationary neighbours, which we
show below forces~$K_7$. We therefore bypass~(L6) altogether, normalising bridges
directly after stationary deletion (Lemma~\ref{lem:normalise}) and proving the
Return Lemma directly (Lemma~\ref{lem:returns}).
\end{remark}

We next treat cylindrical portions. Let $S\subseteq V(G)$. A \emph{cylindrical
portion} of length $m$ and circumference $t\geq3$ in $G-S$ consists of a union
$H=H_1\cup\cdots\cup H_m$ of connected subgraphs of $G-S$ together with pairwise
disjoint ordered $t$-element portal sets $D_0,\dots,D_m$, such that consecutive
layers $H_i,H_{i+1}$ meet precisely in $D_i$, non-consecutive layers are
disjoint, $G-S=H\cup H_{\mathrm{ext}}$ with
$V(H)\cap V(H_{\mathrm{ext}})=D_0\cup D_m$, and each layer $H_i$ contains a
$C_t$-minor model whose $t$ branch sets appear in cyclic order with the $j$-th
bag containing the $j$-th vertices of both $D_{i-1}$ and~$D_i$. The portion is
\emph{drawn} if $H$ is embedded in $m$ consecutive closed plane annuli with each
$D_i$ placed in its given cyclic order on the $i$-th boundary circle and no
further intersections with those circles.

\begin{theorem}\label{thm:cylinders}
Let $G$ be a seven-connected $K_7$-minor-free graph, let $S\subseteq V(G)$ have
size~$s$, let $t\geq3$, and set $h=1000(t+1)^3$. If $G-S$ has a drawn
cylindrical portion of length at least $h^{s+1}s!$, then $G$ is two-apex.
\end{theorem}

\begin{proof}
We first collect three elementary minor operations inside any cylindrical
portion. Since each layer $H_i$ is connected, we may enlarge its $t$ cyclic bags
one edge at a time until they partition $V(H_i)$; any vertex of $H_i$ adjacent to
$S$ then belongs to a designated bag. Amalgamating consecutive layers merges
corresponding bags at shared portals and yields a coarser cylindrical portion.
In an odd number $2n-1$ of consecutive layers, using the odd layers as rings and
splitting the $t$ disjoint paths across each even layer at an edge produces a
$C_t\square P_n$-minor model whose end rings contain the bounding portals in
their nominated bags and whose ring layers preserve all $S$-contacts inside
nominated bags.

Inside $C_t\square P_n$, up to $t-1$ labelled vertex-disjoint longitudinal paths
can rotate around the rings while advancing along the length: in one step,
advance all paths to a fresh ring and shift one path adjacent to a vacancy one
step around the ring. Rotating $p\leq t-1$ occupied positions clockwise by one
step takes $p$ fresh rings (advancing the path next to a vacancy first in each
contiguous run); hence for $p\leq4$ active paths, in at most $4(t-1)$ fresh
rings any chosen path can visit any prescribed rail position, and in at most
$4(t-1)$ further rings all paths return to their original rails. In particular,
each of up to four active paths can collect contacts from prescribed vertices of
$S$ in dedicated rings.

We also use a $4$-bag $K_4$ handoff inside $C_t\square P_n$ ($t\geq3$). Pick two
adjacent rails $X,Y$ and three consecutive rings $0,1,2$. Run two left bags along
$X,Y$ stopping at $X_0$ and $Y_1$, and start two right bags at $X_1$ and $Y_2$.
The edges $X_0X_1$, $Y_1Y_2$, and $Y_1X_1$ give three of the four left-to-right
adjacencies; for the fourth ($X_0$ to $Y_2$), follow the complementary arc of
ring~$0$ from $X_0$ to the neighbour of $Y_0$ away from $X_0$, follow that rail
to ring~$2$, and take its edge to $Y_2$, absorbing the interior into the $X_0$
bag. Each pair on its own side has an $XY$ edge on a separate ring, giving a
$K_4$ model whose four bags can each make excursions on their respective sides of
the three rings to collect contacts from up to three vertices of~$S$.

Now record for each layer the subset of $S$ having a neighbour in that layer; by
the interval lemma of Kawarabayashi, Norin, Thomas and
Wollan~\cite[Lemma~3.4]{KNTWbdtw}, there exist $h$ consecutive nonempty blocks
of layers all sharing the same union $A\subseteq S$ of records. Amalgamating
each block into a single layer and moving $S\setminus A$ together with the
unused ends of the portion into the exterior yields a drawn cylindrical portion
of length~$h$ in $G-A$ in which every vertex of $A$ sees every layer. Note that
half of the $h$ layers supplies more than $12(8t+3)+20$ odd ring layers, ample
for all excursions and transitions below (preserving endpoints by dropping or
amalgamating one end layer if needed).

\emph{Case 1: $|A|\geq3$.} Choose three vertices of $A$. Perform the $4$-bag $K_4$
handoff in the interior, letting each of the four bags collect a contact from all
three vertices of $A$ in $12$ dedicated rings. On three earlier disjoint rings,
add a connected ring segment between the contacts of each non-adjacent pair in
$A$ to one of its two apex bags, completing $A$ to a clique and yielding~$K_7$.

\emph{Case 2: $|A|=2$, say $A=\{a,b\}$.} Put $J=G-A$. Suppose first that some
path in $H_{\mathrm{ext}}$ joins $D_0$ to $D_h$; trim it to avoid $D_0\cup D_h$
internally. Build the $4$-bag $K_4$ handoff in the interior so that each of the
four bags collects contacts from both $a$ and $b$, and place a whole ring on each
side of the handoff connected to the exterior path to form a fifth bag adjacent
to all four handoff bags and seeing both $a$ and $b$. To realise the edge $ab$
disjointly if $ab\notin E(G)$, use the rightmost ring for the right end of the
fifth bag, place its left whole ring several rings inward from $D_0$, and on an
intervening reserved ring pick a rail $r$ distinct from an $a$-contact and a
$b$-contact (possible since $t\geq3$). Route the exterior path around the first
ring to $r$ and straight along $r$ through the reserved ring to the left whole
ring; the remaining connected arc of the reserved ring connects $a$ to $b$
disjointly from the fifth bag, yielding $K_7$.

Thus no exterior path joins $D_0$ to $D_h$, so every component of
$H_{\mathrm{ext}}$ attaches to only one end. Split $H$ at a middle portal $D_i$
into two shores $L$ and $R$ meeting precisely at $D_i$. Since $J$ is
five-connected and both strict shores are nonempty, $t\geq5$. Viewing $L$ and $R$
as societies with the cyclic order on $D_i$, if both are rural then gluing their
disc drawings embeds $J$ in the sphere. Otherwise, say $L$ is non-rural; $L$ is
four-connected relative to $D_i$ (any cut of order at most~$3$ separating a
pocket from $D_i$ would separate it in $J$), so~\cite[Theorem~2.5]{KNTWbdtw}
gives a cross in $L$ on $D_i$. Build a cylinder into $R$ from $D_i$, partition
its first ring into four consecutive arcs containing the four cross ends, absorb
the two cross interiors into one endpoint bag apiece to form $K_4$, extend the
four bags from their four rails (using the fifth vacant rail for excursions) to
collect contacts from both $a$ and $b$, terminate them against a whole ring as a
fifth bag, and use a later disjoint ring to realise $ab$ if missing. This gives
$K_7$, settling Case~2.

\emph{Case 3: $|A|=0$.} Here we use the annular drawing of $H$. Every vertex of
$H$ outside $B=D_0\cup D_h$ ($|B|=2t$) retains its full $G$-degree in $H$, at
least~$7$. Since $H$ is planar, $7(|V(H)|-2t)\leq 2|E(H)|\leq 6|V(H)|-12$,
contradicting $|V(H)|\geq(h+1)t$.

\emph{Case 4: $|A|=1$, say $A=\{a\}$.} Put $J=G-a$. Every vertex of $H-B$ has
degree at least~$6$ in $H$, and at least~$7$ if it is not adjacent to $a$; by
Euler's bound $2|E(H)|\leq 6|V(H)|-12$, at most $12t-12$ vertices of $H-B$ miss
$a$. Each such vertex belongs to at most two layers, so at most $24t$ layers
contain a vertex missing~$a$. Set $d=t^2+3t+4$ and ignore the first $d$ and last
$d$ layers. Since $h-2d>41(24t+1)+24t$, the remaining middle layers contain $41$
consecutive clean layers every vertex of which is adjacent to $a$; let $U,W$ be
the two end portal sets of this clean block.

If the exterior of this clean block in $J$ contains two vertex-disjoint $U$--$W$
paths, trim them to avoid $U\cup W$ internally; together with the $21$-ring
minor on the clean block (contracting longitudinal edges down to $12$ rings) and
absorbing each path's interior at one end, \cite[Lemma~4.1]{KNTWbdtw} produces a
$K_6$ minor in which every branch set contains a clean cylinder vertex and hence
sees $a$, giving $K_7$.

Otherwise, a set $Z\subseteq V(J)$ of size at most~$1$ separates $U$ from $W$ in
the exterior of the clean block (allowing $Z$ to meet $U\cup W$). Split the
exterior into shores containing $U$ and $W$ meeting only in $Z$, and step both
interfaces one layer inward into the clean block, assigning the two stepped-over
layers to their respective caps $L_1,L_2$; their new rims $U',W'$ avoid $Z$, the
caps meet only at $Z$, and $39$ clean layers (giving $20$ clean rings) remain
between $U'$ and $W'$. Since $J$ is six-connected and $U'\cup Z$ separates the
strict left tail from the clean interior, $t\geq5$. Moreover, at least $t-1$
longitudinal paths through the left tail avoid $Z$ and cross $d$ disjoint
portals, so $|V(L_i)|>t^2/2+3t/2+1$ for $i=1,2$. Each society $(L_i-Z,\Omega_i)$
is four-connected relative to its rim (as $|Z|\leq1$ and $J$ is six-connected).
If both $L_1-Z$ and $L_2-Z$ are rural, gluing their disc drawings to the clean
annular drawing embeds $J-Z=G-(\{a\}\cup Z)$ in the sphere, showing that $G$ is
two-apex (note that the second deleted vertex in $Z$ may lie outside the original
set~$S$).

Otherwise, one cap, say $L_1-Z$, is non-rural and therefore has a cross avoiding
$Z$ by~\cite[Theorem~2.5]{KNTWbdtw}. We claim the other cap $L=L_2$ also has a
cross (possibly using $Z$). If $Z=\varnothing$, take $L'=L$; if $Z=\{z\}$ and
$\deg_L(z)\leq3$, take $L'=L-z$ (four-connected relative to its rim, with total
interior degree deficiency $\sum_{v\notin V(\Omega_2)}(6-\deg_{L'}(v))^+\leq3$);
if $Z=\{z\}$ and $\deg_L(z)\geq4$, take $L'=L$ itself (any pocket off the rim
behind a cut of size at most~$3$ could contain only $z$, ruled out by
$\deg_L(z)\geq4$, and the total interior degree deficiency is at most~$2$). In
all three cases, the disc order bound~\cite[Theorem~7.3]{KNTWbdtw} rules out a
rural drawing of $L'$ (since $|V(L')|>t^2/2+3t/2$), so~\cite[Theorem~2.5]{KNTWbdtw}
supplies a second cross in $L'$, necessarily vertex-disjoint from the first cross
in $L_1-Z$. Absorbing the four cross path interiors into their endpoints on the
$20$-ring clean cylinder gives a double-crossed $t$-cylinder with at least $16$
rings, which contains $K_6$ by~\cite[Lemma~8.1]{KNTWbdtw} with every branch set
seeing~$a$, yielding $K_7$.
\end{proof}

\subsection{Bridge normalisation, the Return Lemma and advancing components}\label{subsec:norm}

We now fix the explicit parameters for $w\geq7$:
\begin{gather*}
u=w+\binom{w}{2},\qquad F(n)=(n+2)^{u+1}(u+1)!,\qquad
H_*=\bigl(1000(w+1)^3\bigr)^{w+1}w!,\\
g=100(w+2)^2,\qquad B_*=10^5(w+2)^6,\qquad
L=10^9(w+2)^8(H_*+1),\\
M=F\bigl(F(g(B_*+1)(L+5)+10)\bigr).
\end{gather*}
Apply Lemma~\ref{lem:lean-chain} with this~$M$. Taking the unions of bags between
consecutive selected edges (together with their off-path branches) produces a
linear decomposition whose internal \emph{sections} meet consecutive sections in
portals of size $q=k\in\{7,\dots,w\}$, with the end sections containing the rest
of $G$. The $q$ saturating paths (called \emph{rails}) cover every portal, so no
off-rail component crosses a portal. Every section strictly contains each of its
incident portals (by the bag suppression in Lemma~\ref{lem:lean-chain} when two
adjacent portals coincide).

A \emph{bridge} of the rails in a section is either a component off the rails
together with its incident edges to the rails, or a single off-rail edge joining
two rail vertices; two rails are \emph{adjacent} in a section if some bridge
there attaches to both. Recording in each section which rails advance (use at
least one edge) and which pairs of rails are adjacent, one application of
\cite[Lemma~3.4]{KNTWbdtw} (at cost bounded by $F$) homogenises these records
over a consecutive block (merging unused ends into the two end sections). Every
rail is now either \emph{stationary} (a single vertex common to all remaining
portals) or \emph{advancing} (uses an edge in every internal section, so its
segments in non-consecutive sections are vertex-disjoint). Let $\Gamma$ be the
graph of recurrent bridge adjacencies on the $q$ rails.

Observe first that at least two rails advance and no advancing rail has five
stationary neighbours. If no rail advances, all portals coincide and each
internal section contains a distinct component off the portal with at least $7$
neighbours in the portal, so at most $5\binom{q}{6}$ sections can exist (by the
$K_{6,6}$ argument of Lemma~\ref{lem:lean-chain}). If an advancing rail $P$ has
$5$ stationary neighbours, $10$ separated segments of $P$ can each reach a
prescribed pair of those $5$ stationaries to complete them to a $K_5$ (merging
each segment into one endpoint bag), while $2$ further segments of $P$ joined
along $P$ each reach all $5$ stationaries, giving $K_7$. Consequently no
advancing component of $\Gamma$ can be a single rail $P$: otherwise its interior
segment and attached bridges would be separated from the rest of $G$ by its two
endpoints and at most $4$ stationary neighbours, violating seven-connectivity.

\begin{lemma}[Bridge normalisation]\label{lem:normalise}
After rerouting the advancing rails inside each internal section (keeping all
portal endpoints fixed) and applying a second homogenisation~$F$, every internal
section has the property that after deleting the stationary vertices, no bridge
attaches exclusively to a single advancing rail.
\end{lemma}

\begin{proof}
In each internal section, keep the advancing portal endpoints fixed, temporarily
delete the stationary vertices (along with components meeting no advancing rail,
which remain in $G$), and temporarily add an artificial edge between every pair
of portal endpoints belonging to \emph{different} advancing rails. Perform the
proper linkage reroutings in the proof of~\cite[Lemma~2.1]{KNTWbdtw}. Each
artificial edge is a stable bridge (it joins distinct rails), so it is never used
for a proper rerouting and keeps every portal endpoint incident with a stable
bridge. If an unstable bridge remains on a single advancing rail $P$ after
normalisation, the consecutive stable attachments on $P$ bracketing its
attachments cut off a nonempty pocket (avoiding all portal endpoints and all
other moving rails, hence incident with no artificial edge). In $G$, every exit
from this pocket outside those two vertices on $P$ goes to a stationary vertex;
seven-connectivity forces at least $5$ stationary neighbours of the pocket, all
adjacent to $P$ in $\Gamma$, contradicting the five-stationary exclusion above.
Concatenating the rerouted segments at the unchanged portals, homogenising pair
records once more via~$F$ (a single-rail bridge in an amalgamated section comes
from one unamalgamated section, so its exclusion persists), and re-checking the
one-rail and five-neighbour exclusions completes the proof.
\end{proof}

Group $g=100(w+2)^2$ consecutive normalised sections at a time; we henceforth
call these groups \emph{sections} while retaining their $g$ fine sections inside
each group (so distinct recurrent adjacencies needed in the same section can be
realised in disjoint fine sections). The next lemma routes connections supplied
by connectivity into the end collars so that they avoid the protected middle
rails.

\begin{lemma}[Return Lemma]\label{lem:returns}
In the stabilised linear decomposition above, delete $d$ stationary vertices and
protect $f$ advancing rails, including two nominated rails, where $f+2\leq 7-d$.
Inside any interval of at least $4q+4$ consecutive sections, reserve a collar of
$2q+1$ consecutive sections at each end, leaving an interface $I$ strictly
between the two inner collar portals. Then there exist two vertex-disjoint paths in $G$ (avoiding the $d$
deleted stationaries) joining the two nominated vertices on the near inner collar
portal to the two nominated vertices on the far inner collar portal (in some
pairing), contained in the union of the two enlarged end graphs (each original
end graph together with its collar) and the unprotected advancing rails, and
meeting the protected rail segments between the inner portals only at the four
nominated vertices.
\end{lemma}

\begin{figure}[htbp]
\centering
\begin{tikzpicture}[
  >=Stealth,
  scale=0.86,
  every node/.style={font=\scriptsize}
]
\fill[black!5] (0,0) rectangle (1.50,3.25);
\fill[black!5] (11.70,0) rectangle (13.20,3.25);
\draw[black!45] (0,0) rectangle (1.50,3.25);
\draw[black!45] (11.70,0) rectangle (13.20,3.25);
\node at (0.75,2.85) {End $G_L$};
\node at (12.45,2.85) {End $G_R$};

\draw[black!35] (1.50,0) rectangle (4.85,3.25);
\draw[black!35] (8.35,0) rectangle (11.70,3.25);

\fill[black!13] (2.65,0) rectangle (3.60,3.25);
\draw[dashed,black!55] (2.65,0) -- (2.65,3.25) (3.60,0) -- (3.60,3.25);
\node[align=center] at (3.12,3.62) {clean even\\section};

\fill[black!13] (9.60,0) rectangle (10.55,3.25);
\draw[dashed,black!55] (9.60,0) -- (9.60,3.25) (10.55,0) -- (10.55,3.25);
\node[align=center] at (10.08,3.62) {clean even\\section};

\draw[line width=0.9pt,black!70] (4.85,-0.10) -- (4.85,3.35);
\draw[line width=0.9pt,black!70] (8.35,-0.10) -- (8.35,3.35);
\draw[dashed,line width=0.9pt,black!80] (6.60,-0.10) -- (6.60,3.35);
\node[below,align=center] at (4.85,-0.14) {near inner\\portal};
\node[below,align=center] at (6.60,-0.14) {interface\\$I$};
\node[below,align=center] at (8.35,-0.14) {far inner\\portal};
\node[below] at (3.18,-0.92) {left collar ($2q+1$ sections)};
\node[below] at (10.02,-0.92) {right collar ($2q+1$ sections)};

\foreach \y/\lbl in {2.70/$X$, 2.10/$Y$, 1.50/prot.}{
  \draw[line width=0.75pt,black!65] (1.50,\y) -- (4.85,\y);
  \draw[line width=0.75pt,black!65] (8.35,\y) -- (11.70,\y);
  \draw[dotted,line width=0.85pt,black!45] (4.85,\y) -- (8.35,\y);
  \draw[line width=0.85pt] (6.52,\y-0.08) -- (6.68,\y+0.08)
                           (6.52,\y+0.08) -- (6.68,\y-0.08);
  \node[anchor=east,black!70] at (4.76,\y+0.15) {\lbl};
}

\foreach \y in {0.88, 0.36}{
  \draw[line width=0.7pt,black!60] (1.50,\y) -- (11.70,\y);
  \fill[white] (6.60,\y) circle (2.0pt);
  \draw[black!75] (6.60,\y) circle (2.0pt);
}
\node[anchor=east,black!70] at (4.76,0.62) {unprot.};

\foreach \x in {4.85, 8.35}{
  \foreach \y in {2.70, 2.10}{
    \node[rectangle,draw,fill=black,minimum size=4.2pt,inner sep=0pt] at (\x,\y) {};
  }
  \fill[black!80] (\x,0.88) circle (2.0pt) (\x,0.36) circle (2.0pt);
}

\draw[->,very thick,black]
  (4.85,2.70) -- (3.42,2.70) -- (2.82,1.50) -- (1.50,1.50)
  .. controls (0.45,1.50) and (0.45,0.88) .. (1.50,0.88)
  -- (4.85,0.88);
\draw[->,very thick,black] (4.85,0.88) -- (8.35,0.88);
\draw[->,very thick,black]
  (8.35,0.88) -- (9.78,0.88) -- (10.35,2.70) -- (8.35,2.70);

\draw[line width=2.8pt,white] (3.42,2.10) -- (3.00,0.36);
\draw[line width=2.8pt,white] (10.35,1.50) -- (9.80,2.10);
\draw[->,very thick,dashed,black!80]
  (4.85,2.10) -- (3.42,2.10) -- (3.00,0.36) -- (4.85,0.36);
\draw[->,very thick,dashed,black!80] (4.85,0.36) -- (8.35,0.36);
\draw[->,very thick,dashed,black!80]
  (8.35,0.36) -- (11.70,0.36)
  .. controls (12.75,0.36) and (12.75,1.50) .. (11.70,1.50)
  -- (10.35,1.50) -- (9.80,2.10) -- (8.35,2.10);
\end{tikzpicture}
\caption{Geometry of the Return Lemma (Lemma~\ref{lem:returns}): deleting the
$f$ protected vertices on the interface~$I$ (marked~$\times$) leaves two
Menger paths between the nominated terminals (filled squares) on the inner
collar portals. Transferring piece incidences from~$I$ to the inner collar
portals, rerouting each moving component's $s\leq q$ pairs inside its collar
(where any candidate separator of size $<s$ misses some clean even section,
shaded), and restoring the unprotected segments across~$I$ yields two
vertex-disjoint return paths meeting the protected middle segments (dotted)
only at the four nominated terminals. Broken line crossings inside collars are
non-incidences.}\label{fig:returns}
\end{figure}
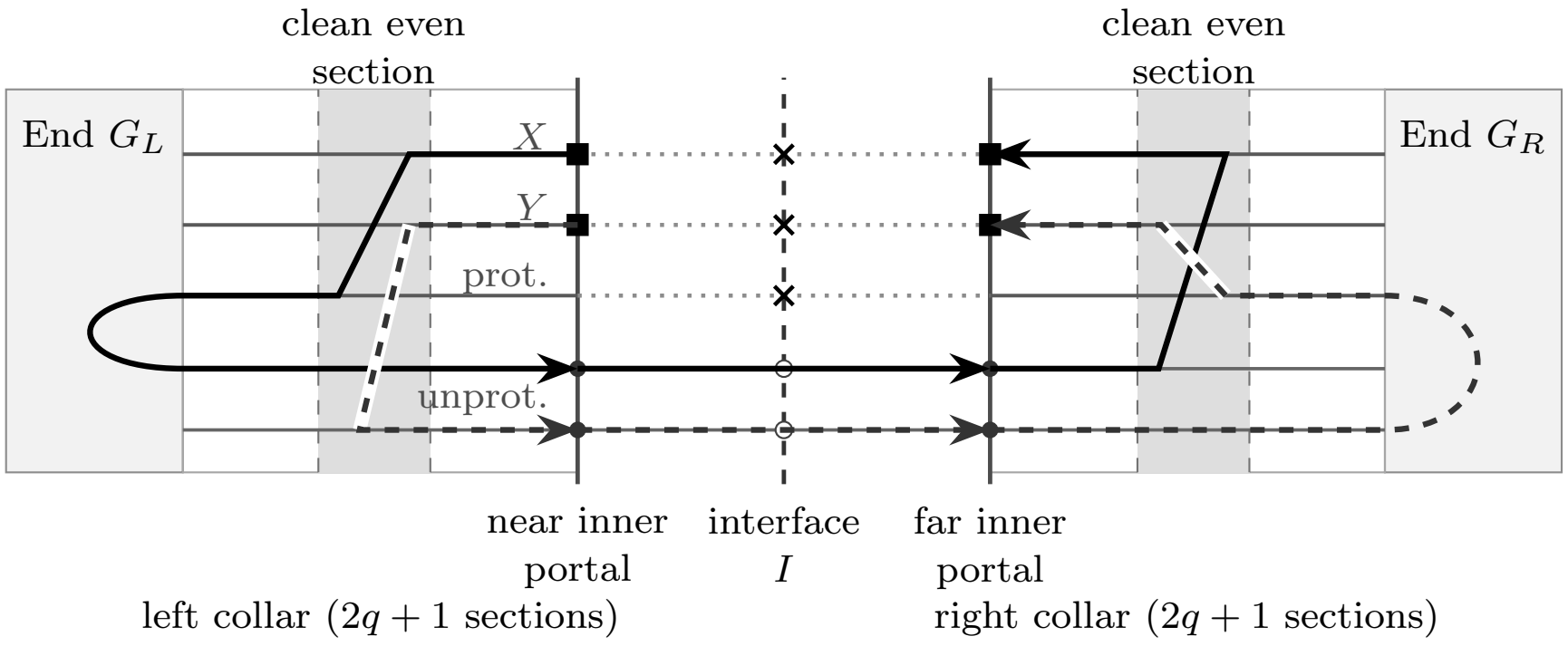

\begin{proof}
Absorb the intervals outside the chosen interval into the two original end
graphs. Deleting the $d$ stationary vertices preserves all advancing segments and
all surviving recurrent bridge adjacencies. Call each component of $\Gamma$
induced by the advancing rails a \emph{moving component}.

Temporarily delete the $f$ protected moving vertices of $I$. Since $d+f\leq5$,
the remaining graph is $2$-connected and contains all four distinct nominated
vertices. By Menger's theorem, there exist two vertex-disjoint paths from the
near pair to the far pair. Orient both paths from near to far, and split them
into elementary pieces at every vertex they visit on the two outer collar
portals, on $I$, among the surviving stationary vertices, and at the four
nominated terminals. Retain all pieces lying inside an original end graph. Every
other piece lies strictly on one side of $I$ between $I$ and the corresponding
outer collar portal (allocating any edge inside a portal arbitrarily).

If a collar-side piece visits any advancing rail, all advancing rails it visits
belong to a single moving component (between rail visits it traverses one bridge,
as its interior avoids stationaries); assign the piece to that moving component,
noting that any stationary endpoint of the piece is adjacent in $\Gamma$ to that
component. If a piece avoids all advancing rails, it joins two stationary
vertices through a single bridge; assign it to any moving component adjacent to
both ends if one exists, and otherwise keep it as a \emph{pure stationary pair}.
Because the original two paths are vertex-disjoint, every splitting vertex has
at most one incoming and one outgoing piece incidence.

On each side of $I$, transfer every piece incidence at a moving vertex of $I$ to
that same rail's vertex on the inner collar portal (these images are distinct,
unprotected, and disjoint from the four terminals, outer portals, and
stationaries). For each moving component on this side, collect the transferred
start and end incidences of its assigned pieces; their counts are equal, and if
some vertex occurs as both a start and an end for the same component, cancel that
pair (both belonged to the same component, so no external linkage is lost). The
remaining starts $S^+$ and ends $S^-$ are disjoint sets of equal size $s$
contained in the union of the two collar portals, so $2s\leq2q$ and hence
$s\leq q$.

We reroute these $s$ pairs inside the collar using only this moving component's
rails and bridges, keeping only the stationaries in $S^+\cup S^-$ and omitting
unused moving portal vertices. Suppose $s>0$ and a set $Z$ of fewer than $s$
vertices separates $S^+$ from $S^-$ in this collar subgraph (terminals allowed).
Number the $2q+1$ collar sections from the outer portal inward. The $q$ even
sections $2,4,\dots,2q$ avoid both bounding portals off the stationaries and are
pairwise disjoint off the stationaries; since $|Z|<s\leq q$, some even section
misses every non-stationary vertex of $Z$. From each moving vertex in
$S^+\cup S^-$, follow its rail to the nearer portal of this clean even section,
and take a singleton arm at each stationary vertex in $S^+\cup S^-$. These $2s$
arms are pairwise disjoint (even for opposite arms on the same rail, which
advances across the clean section), so at least one arm from $S^+$ and one arm
from $S^-$ avoid $Z$. Inside the clean even section, recurrent bridges connect
all moving segments of the component and attach every surviving stationary tip to
them, joining the two surviving arms off $Z$. By Menger's theorem, there exist
$s$ vertex-disjoint oriented paths from $S^+$ to $S^-$ saturating both sets and
avoiding all other portal vertices. Distinct moving components use disjoint
moving rails and bridge interiors, meeting only at prescribed stationary ends.

Each pure stationary pair on this side witnesses a bridge between those two
stationaries with no moving attachment (otherwise a common neighbouring moving
component would exist). There are at most $q$ such pairs on each side (their
starts are distinct), so assign each a private even collar section from
$2,4,\dots,2q$ and route it inside a witnessing bridge with interior off all
rails; these bridge interiors are disjoint from one another and from all bridges
used by moving components.

Finally, for every uncancelled transferred incidence on an inner collar portal,
restore the unprotected rail segment back to its original vertex on $I$ (two
incidences on the same side at a vertex of $I$ belonged to its own component and
cancelled, while opposite-side incidences meet only at $I$). In the resulting
directed union of end pieces, collar routes, and restored segments, every vertex
has indegree and outdegree at most~$1$, equal everywhere except at the two
nominated sources and two nominated sinks. Following the directed paths from the
two sources (discarding any directed cycles) yields the two required
vertex-disjoint paths (Figure~\ref{fig:returns}).
\end{proof}

\begin{lemma}\label{lem:aux-graph}
Restricting to a suitable subinterval of $L$ consecutive sections, the following
hold:
\begin{enumerate}
\item no bridge in any internal section attaches to three advancing rails;
\item after deleting the stationary vertices, neither a twist nor a tunnel (in
the sense of~\cite[Lemmas~2.3 and~2.4]{KNTWbdtw}, taking rail adjacency cyclically
around a cylindrical component) occurs on the advancing rails;
\item every advancing component of $\Gamma$ is a path or a cycle on at least two
rails.
\end{enumerate}
\end{lemma}

\begin{proof}
We first describe a uniform three-handoff $K_7$ construction on two advancing
rails $X,Y$ aided by a seventh disjoint connected bag~$R$. Recall that a
\emph{twist} on $X,Y$ provides two disjoint paths $x_1y_1,x_2y_2$ (internally off
all rails) with $x_1,x_2$ increasing along $X$ and $y_1,y_2$ decreasing along $Y$.
A single twist can serve either as a \emph{handoff} (terminating two incoming
bags at $x_1,y_2$ and starting two outgoing bags at $x_2,y_1$, with straight and
crossed connections giving all four adjacencies across the cut) or as a
\emph{swap} (carrying two incoming bags disjointly onto the opposite rails).
Chain three handoffs carrying three pairs of bags $A=\{A_1,A_2\}$,
$B=\{B_1,B_2\}$, and $C=\{C_1,C_2\}$ in the cyclic sequence $(A,B,C,A)$, linking
the first and last portions of $A$ by two exterior returns from
Lemma~\ref{lem:returns}; inside each of the first three portions, add one $XY$
connection (making that pair adjacent) and one swap so that a seventh bag $R$
touching $X$ both before and after the swap sees both bags of that pair, plus one
final swap if needed to match the return pairing. Every pair of distinct bags
among the seven bags $A_1,A_2,B_1,B_2,C_1,C_2,R$ is then adjacent, giving~$K_7$
(Figure~\ref{fig:handoff}).

\begin{figure}[htbp]
\centering
\begin{tikzpicture}[
  >=Stealth,
  scale=0.86,
  every node/.style={font=\scriptsize}
]
\begin{scope}[yshift=3.15cm]
  \node[font=\footnotesize] at (2.3,1.86) {\textbf{(a)} Twist as handoff};
  \draw[line width=1.2pt,black] (0,1.0) -- (1.4,1.0);
  \draw[line width=1.2pt,black!55] (0,0.0) -- (1.4,0.0);
  \draw[line width=1.2pt,dashed,black] (3.2,1.0) -- (4.6,1.0);
  \draw[line width=1.2pt,dashed,black!55] (3.2,0.0) -- (4.6,0.0);
  \draw[line width=0.65pt,black!65] (1.4,1.0) -- (3.2,1.0);
  \draw[line width=0.65pt,black!65] (1.4,0.0) -- (3.2,0.0);
  \draw[line width=0.95pt,black] (1.4,1.0) -- (3.2,0.0);
  \draw[line width=2.8pt,white] (2.0,0.33) -- (2.6,0.67);
  \draw[line width=0.95pt,black!55] (3.2,1.0) -- (1.4,0.0);
  \foreach \x/\y/\lbl/\pos in {1.4/1.0/$x_1$/above, 3.2/1.0/$x_2$/above, 1.4/0.0/$y_2$/below, 3.2/0.0/$y_1$/below}{
    \fill (\x,\y) circle (2.0pt);
    \node[\pos=1pt] at (\x,\y) {\lbl};
  }
  \node[left] at (0,1.0) {$A_1$};
  \node[left] at (0,0.0) {$A_2$};
  \node[right] at (4.6,1.0) {$B_1$};
  \node[right] at (4.6,0.0) {$B_2$};
  \node[black!70] at (2.3,-0.55) {all $4$ adjacencies $\{A_1,A_2\}\times\{B_1,B_2\}$};
\end{scope}

\begin{scope}[xshift=7.0cm, yshift=3.15cm]
  \node[font=\footnotesize] at (2.6,1.86) {\textbf{(b)} Twist as swap with $R$-contacts};
  \draw[line width=1.3pt,black!75,rounded corners=3pt] (0.5,1.42) -- (4.7,1.42);
  \node[right] at (4.75,1.42) {$R$};
  \draw[line width=1.2pt,black] (0,1.0) -- (1.7,1.0) -- (3.5,0.0) -- (5.2,0.0);
  \draw[line width=3.0pt,white] (2.3,0.33) -- (2.9,0.67);
  \draw[line width=1.2pt,black!50] (0,0.0) -- (1.7,0.0) -- (3.5,1.0) -- (5.2,1.0);
  \draw[line width=0.75pt,black!75] (0.95,1.42) -- (0.95,1.0);
  \draw[line width=0.75pt,black!75] (4.25,1.42) -- (4.25,1.0);
  \fill (0.95,1.0) circle (1.8pt) (4.25,1.0) circle (1.8pt);
  \fill (1.7,1.0) circle (1.8pt) (3.5,1.0) circle (1.8pt)
        (1.7,0.0) circle (1.8pt) (3.5,0.0) circle (1.8pt);
  \node[left] at (0,1.0) {$A_1$};
  \node[left] at (0,0.0) {$A_2$};
  \node[right] at (5.2,1.0) {$A_2$};
  \node[right] at (5.2,0.0) {$A_1$};
  \node[black!70] at (2.6,-0.55) {$R$ touches $X$ twice, seeing both $A_1,A_2$};
\end{scope}

\begin{scope}[yshift=-0.1cm]
  \node[font=\footnotesize] at (6.3,2.15) {\textbf{(c)} Three-handoff $K_7$ minor on $(A,B,C,A)$ with seventh bag $R$};

  \draw[line width=1.4pt,black!80] (0.45,1.72) -- (11.8,1.72);
  \node[left] at (0.40,1.72) {$R$};

  \node[above] at (-0.25,1.22) {$X$};
  \node[above] at (-0.18,0.30) {$Y$};

  \foreach \x/\lbl in {0.1/{$A$}, 3.4/{$B$}, 6.7/{$C$}, 10.0/{$A$}}{
    \draw[fill=black!6,draw=black!50,rounded corners=3pt] (\x,0.05) rectangle (\x+2.4,1.35);
    \node[font=\footnotesize] at (\x+1.2,0.70) {\lbl};
  }
  \foreach \x in {0.1, 3.4, 6.7}{
    \draw[line width=0.7pt,black!75] (\x+0.55,1.72) -- (\x+0.55,1.35);
    \draw[line width=0.7pt,black!75] (\x+1.85,1.72) -- (\x+1.85,1.35);
    \fill (\x+0.55,1.35) circle (1.6pt) (\x+1.85,1.35) circle (1.6pt);
    \node[font=\tiny,black!70] at (\x+1.2,0.24) {rung $+$ swap};
  }

  \foreach \x in {2.5, 5.8, 9.1}{
    \draw[line width=0.7pt,black!65] (\x,1.15) -- (\x+0.9,1.15) (\x,0.25) -- (\x+0.9,0.25);
    \draw[line width=0.9pt,black] (\x,1.15) -- (\x+0.9,0.25);
    \draw[line width=2.6pt,white] (\x+0.30,0.55) -- (\x+0.60,0.85);
    \draw[line width=0.9pt,black] (\x,0.25) -- (\x+0.9,1.15);
    \node[above=1pt,font=\tiny,black!75] at (\x+0.45,1.15) {handoff};
  }

  \draw[->,line width=0.95pt,black]
    (12.4,1.15) .. controls (13.35,1.15) and (13.35,-0.55) .. (11.5,-0.55)
    -- (1.0,-0.55)
    .. controls (-0.75,-0.55) and (-0.75,1.15) .. (0.1,1.15);
  \draw[->,line width=0.95pt,dashed,black!80]
    (12.4,0.25) .. controls (13.0,0.25) and (13.0,-0.92) .. (11.5,-0.92)
    -- (1.0,-0.92)
    .. controls (-0.45,-0.92) and (-0.45,0.25) .. (0.1,0.25);
  \node[below,black!75] at (6.3,-0.95) {two exterior returns from Lemma~\ref{lem:returns} (joining right~$A$ to left~$A$, with optional final swap)};
\end{scope}
\end{tikzpicture}
\caption{The three-handoff $K_7$ construction in Lemma~\ref{lem:aux-graph}:
(a)~a twist used as a handoff supplies all four cross-adjacencies between two
incoming bags and two outgoing bags; (b)~a twist used as a swap lets a seventh
bag~$R$ touching~$X$ before and after the swap see both bags; (c)~chaining
three handoffs along $(A,B,C,A)$ and closing~$A$ with two exterior returns from
Lemma~\ref{lem:returns} yields a $K_7$ minor on $A\cup B\cup C\cup\{R\}$.}\label{fig:handoff}
\end{figure}
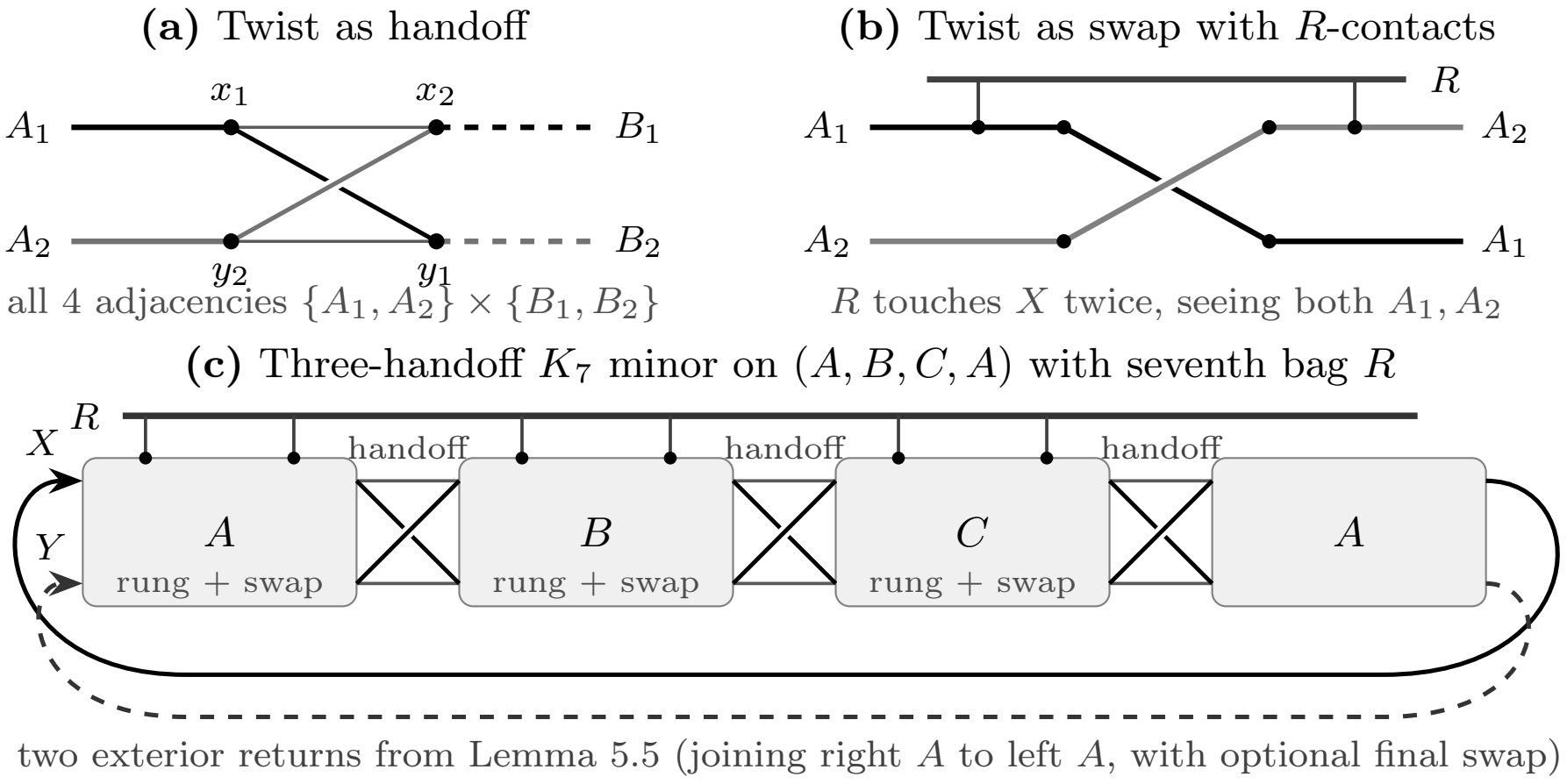

Notice that any set $U$ of at most $3$ advancing rails has an adjacent rail $R$
outside $U$ in $\Gamma$ (otherwise the strict interior of $U$ and its attached
bridges would be separated from the rest of $G$ by at most $6$ portal endpoints).
Whenever one of the following configurations recurs across more than $1000(q+2)$
sections, we select an outside neighbour $R$ (say adjacent to $X$), discard the
two return collars of width $2q+1$, take every tenth surviving occurrence (using
intervening unmodified sections for $R$-contacts), and construct the returns via
Lemma~\ref{lem:returns} (protecting the active moving rails, plus $R$ if $R$
advances, or deleting $R$ if $R$ is stationary; in all cases below the budget
satisfies $f+2\leq 7-d$):
\begin{itemize}
\item \emph{Recurring twist on $X,Y$:} uses twists directly (protecting $X,Y$,
and $R$ if advancing; budget $\leq5$).
\item \emph{Recurring $3$-rail bridge on $X,Y,Z$, or a triangle $X,Y,Z$ of
advancing rails:} three spaced occurrences form a twist on $X,Y$ by routing
$X\to Z$ in the first, along $Z$, and $Z\to Y$ in the third, while routing
$X\to Y$ through the middle occurrence (protecting $X,Y,Z$, plus $R$ if
advancing; budget $\leq6$).
\item \emph{Recurring tunnel on $X,Y,Z$:} one moving rail has an arch bypassing a
segment whose interior sends disjoint spokes to the other two rails; rerouting
that rail along its arches at the selected sections turns the detached interiors
and their spokes into $3$-rail bridges, reducing to the previous case while
leaving untouched sections for $R$-contacts and the returns intact.
\end{itemize}
Since there are at most $4(q+1)^3$ choices of type and ordered rails, fewer than
$B_*=10^5(w+2)^6$ bad section indices occur across the entire interval, leaving
a clean subinterval of $L$ consecutive sections satisfying~(1), (2), and
triangle-freeness of $\Gamma$ on the advancing rails.

It remains to show that no advancing rail $O$ has three advancing neighbours
$X,Y,Z$ in $\Gamma$. Suppose it does. Using separate fine sections for each
spoke and contracting short rail subintervals gives arbitrarily many disjoint
levels of the claw $\{O;X,Y,Z\}$ connected longitudinally. If this four-rail set
has any outside neighbour $R$ in $\Gamma$ (relabelling the leaves $X,Y,Z$ if
necessary so that $R$ touches $X$, or touches $O$ and hence reaches $X$ via $O$
in a fresh level), then four consecutive claw levels build a twist on $X,Y$ via
the two disjoint paths
\[
X_1 O_1 Z_1 Z_2 Z_3 Z_4 O_4 Y_4 \qquad\text{and}\qquad X_2 O_2 O_3 Y_3,
\]
allowing the three-handoff $K_7$ construction (protecting $O,X,Y,Z$ plus $R$ if
advancing gives $f+2=7$, or deleting $R$ if stationary gives $f+2=6=7-1$).

Thus the only remaining possibility is an isolated four-rail claw $\{O;X,Y,Z\}$
with no stationary neighbours and no leaf-to-leaf edges (by triangle-freeness).
We rule this out by counting edges across three planar \emph{pages}. The spine
$O$ is induced (any chord is a one-rail bridge, excluded by
Lemma~\ref{lem:normalise}), and by~(1) every bridge attaches to $O$ and exactly
one leaf. For each leaf $X$, let the \emph{page} $P_X$ consist of $O$, $X$, and
all bridges between them. Mark in order along $O$ all vertices $x_1,\dots,x_m$
that have a bridge attachment to another leaf ($Y$ or $Z$); there are at least
two marks per grouped section. Adjoin a dummy path $z_0z_1\cdots z_m$ and edges
$x_i z_{i-1},x_i z_i$ ($1\leq i\leq m$). In these three ordered paths (dummy, $O$, $X$), all bridges are stable. No
vertex set $W$ of size at most~$3$ (even allowing endpoints) separates a
component $K$ disjoint from the six endpoints $\{z_0,z_m,u_O,v_O,u_X,v_X\}$:
for each of the three pairwise disjoint paths that $K$ meets, walking toward
its two distinct endpoints hits two distinct vertices of $W$ on that path, so
$K$ meets at most one of the three paths; if $K$ contains a mark $x_i$ on $O$
(hence avoids the dummy path), both $z_{i-1}$ and $z_i$ lie in $W\setminus V(O)$
alongside two vertices of $W\cap V(O)$; if $K$ meets the dummy path (hence
avoids $O$), it contains an internal vertex $z_i$ ($1\leq i\leq m-1$) whose two
distinct neighbours $x_i,x_{i+1}\in V(O)$ lie in $W\setminus V(\text{dummy})$
alongside two vertices of $W$ on the dummy path; and otherwise $K$ avoids the
dummy path, all marks on $O$, and all four real endpoints, so $W\cap V(P_X)$
separates $K$ from $Y\cup Z$ in $G$, contradicting seven-connectivity.

Apply~\cite[Lemma~2.3]{KNTWbdtw} to these three paths. There is no jump from the
dummy path to $X$; the dummy-side ordering forbids a dummy-side twist; a real
twist is already excluded; and any tunnel must have its real arch on $O$ and one
spoke edge to the dummy path, which replaces directly by an actual bridge
connection at its marked toe to $Y$ or $Z$, giving an excluded real tunnel. Hence
each page $P_X$ embeds in a disc with $O$ and $X$ on its outer boundary (gluing
across sections).

Let $s_0=|V(O)|$, let $t_i$ be the order of the $i$-th leaf rail ($i=1,2,3$),
and let $n_i=|V(P_i)\setminus V(O)|$. Each page $P_i$ is planar with outer face
walk of length at least $s_0+t_i$, so $|E(P_i)|\leq 2s_0+3n_i-t_i-3$. Since the
three pages share only $O$ and its $s_0-1$ edges, their union $U$ has
$|V(U)|=s_0+N$ vertices and $|E(U)|\leq 4s_0+3N-T-7$ edges, where $N=\sum n_i$
and $T=\sum t_i$. Every vertex of $U$ other than the $8$ rail endpoints has its
full $G$-degree in $U$, at least~$7$, so $7(s_0+N)-56\leq 2|E(U)|\leq 8s_0+6N-2T-14$,
yielding
\[
N \leq s_0 - 2T + 42.
\]
On the other hand, in each page $P_i$, adding a new exterior vertex joined to all
of $O$ and retaining only the bipartite edges between $O$ and $V(P_i)\setminus V(O)$
plus the new vertex yields a simple planar bipartite graph on $s_0+n_i+1$
vertices, so at most $2(s_0+n_i+1)-4-s_0=s_0+2n_i-2$ original edges leave $O$
into $V(P_i)\setminus V(O)$. Summing degrees along $O$ (where only the $2$
endpoints of $O$ may have degree less than~$7$) gives
\[
7s_0-14 \leq 2(s_0-1) + \sum_{i=1}^3(s_0+2n_i-2) = 5s_0+2N-8,
\]
whence $N\geq s_0-3$. Combining the two inequalities forces $T\leq 22$,
impossible over $L$ sections.
\end{proof}

\subsection{Drawn components, path closure and completion of the proof}\label{subsec:path}

\begin{theorem}\label{thm:bounded-tw}
For every integer $w\geq7$, set
\[
N_0(w)=1+(w+1)\sum_{i=0}^{M^{w-6}-1}\Bigl(5\binom{w+1}{6}\Bigr)^i,
\]
with $M$ as defined in Subsection~\ref{subsec:norm}. Then every seven-connected
$K_7$-minor-free graph $G$ with $\tw(G)\leq w$ and $|V(G)|\geq N_0(w)$ is
two-apex.
\end{theorem}

\begin{proof}
Work on the clean subinterval of $L$ consecutive sections supplied by
Lemmas~\ref{lem:lean-chain}, \ref{lem:normalise}, and~\ref{lem:aux-graph}. Fix
one advancing component of $\Gamma$.

\emph{Stationary bounds and section drawing.} Notice that inside any block of at most $2q$ fine sections, any
connected subset $U$ of rails in this component can be merged into a single
connected vertex set seeing every stationary neighbour of $U$ (using separate
fine sections for a spanning tree of $U$ and for paths into each prescribed
stationary neighbour, stopping just before the stationary vertex). Consequently:
\begin{itemize}
\item the entire component has at most $4$ stationary neighbours: if it had $5$,
five disjoint blocks paired with one stationary vertex each plus two later blocks
joined along a rail (each seeing all $5$ stationaries) would give $K_7$;
\item every proper connected subset $U$ of the component has at most $3$
stationary neighbours: if $U$ had $4$, pairing three of the $4$ stationaries with
one block each seeing all $4$, and taking three consecutive blocks on $U$ whose
first and third are joined past the middle one via an adjacent rail outside $U$,
would form $K_7$. In particular, every individual rail has at most $3$ stationary
neighbours.
\end{itemize}

Now delete all stationary vertices, discard the first and last grouped sections
of the $L$-section interval (leaving $L'=L-2>H_*$ interior grouped sections),
and inside each remaining grouped section~$s$ take the segments of our
advancing component (with left portals $u_1,\dots,u_t$ and right portals
$v_1,\dots,v_t$, $t\geq2$) together with the interiors of all bridges attaching
to them. By Lemmas~\ref{lem:normalise} and~\ref{lem:aux-graph}, every bridge
in this \emph{section graph} $H_{\mathrm{sec}}$ is stable and attaches to
exactly two adjacent rails of the component. We claim that no vertex set
$Z\subseteq V(H_{\mathrm{sec}})$ of size at most~$3$ (even allowing portal
endpoints) separates a nonempty component $K$ of $H_{\mathrm{sec}}\setminus Z$
disjoint from $U=\{u_1,\dots,u_t,v_1,\dots,v_t\}$. Indeed, suppose such $Z$ and
$K$ exist, and let $S_K$ be the set of stationary neighbours of $K$ in~$G$.
Since $V(K)\cap U=\varnothing$, every neighbour of $K$ in~$G$ lies in
$Z\cup S_K$, while $U\setminus Z\neq\varnothing$ (as $|U|=2t\geq4>3\geq|Z|$);
seven-connectivity of~$G$ therefore forces $|N_G(K)|\geq7$. Combined with
$|Z|\leq3$ and the bound $|S_K|\leq4$ above, this forces
$N_G(K)=Z\mathbin{\dot\cup}S_K$ with $|Z|=3$ and $S_K=S_0=\{s_1,s_2,s_3,s_4\}$,
so every vertex of $Z$ is adjacent to $K$ and $K$ sees all four stationary
neighbours of the component. For each rail $P_i$ met by $K$, walking along
$P_i$ toward $u_i$ and toward $v_i$ hits two distinct vertices of $Z\cap V(P_i)$
(as $u_i\neq v_i$ and $u_i,v_i\notin V(K)$), so $K$ meets at most one rail.
\begin{itemize}
\item If $K$ meets a unique rail $P_i$, let $z_L,z_R$ be the leftmost and
rightmost vertices of $Z\cap V(P_i)$ along $P_i$, and pick any other rail
$P_j$ ($j\neq i$); then $R_L=u_iP_iz_L$ and $R_R=v_iP_iz_R$ are disjoint paths
in $H_{\mathrm{sec}}\setminus(V(K)\cup V(P_j))$ joining $u_i,v_i$ to
$N_{H_{\mathrm{sec}}}(K)$.
\item Otherwise $K$ meets no rail, so $K$ lies strictly inside a single bridge
$B$ attaching to two adjacent rails $P_i,P_{i+1}$. Let
$A_B=V(B)\cap(V(P_i)\cup V(P_{i+1}))$. Since any set $T\subseteq V(B)\setminus
V(K)$ of size at most~$2$ separating $N_B(K)$ from $A_B$ in $B-K$ would yield a
cut $T\cup S_K$ of size at most~$6$ separating $K$ from $U\setminus T$ in~$G$,
Menger's theorem gives three vertex-disjoint paths in $B-K$ from $N_B(K)$ to
$A_B$. Stopping each at its first vertex on $V(P_i)\cup V(P_{i+1})$, by
pigeonhole one of the two rails (relabel them as $P_i$ and $P_j$) receives at
least two of these three endpoints, say $a_1$ before $a_2$ along $P_i$ from
$u_i$ to $v_i$, via paths $Q_1,Q_2$. Then $R_L=u_iP_ia_1\cup Q_1$ and
$R_R=v_iP_ia_2\cup Q_2$ are disjoint paths in
$H_{\mathrm{sec}}\setminus(V(K)\cup V(P_j))$ joining $u_i,v_i$ to
$N_{H_{\mathrm{sec}}}(K)$.
\end{itemize}
In either case, inside the preceding grouped section $s-1$ (which has
$g=100(w+2)^2$ fine sections) take three disjoint blocks merged into
$s_1,s_2,s_3$ respectively to complete $S_0$ to a $K_4$, together with a fourth
disjoint block $B_L$ at the right end of $s-1$ seeing all of $S_0$ and
containing $u_i,u_j$; inside section $s+1$ take a block $B_R$ at its left end
seeing all of $S_0$ and containing $v_i,v_j$. Then
$B_5=B_L\cup R_L\cup(P_j-v_j)$, $B_6=K$, and $B_7=B_R\cup R_R$ are three
pairwise disjoint connected branch sets forming a triangle ($R_L,R_R$ meet
$N(K)$, and the final edge of $P_j$ joins $P_j-v_j$ to $v_j\in B_R$), each
adjacent to all of $S_0$, yielding~$K_7$, a contradiction.

The jump alternative of \cite[Lemmas~2.3 and~2.4]{KNTWbdtw} is ruled out by the
path or cycle structure of the component, and their twist, tunnel, and $3$-rail
bridge alternatives are ruled out by Lemma~\ref{lem:aux-graph}. Gluing the
resulting section drawings along ordered portals therefore embeds the entire
component across the $L'=L-2$ interior sections either in an annulus (when the
component is a cycle) or in a closed plane disc with its extreme rails
$P_1,P_t$ on opposite long sides (when the component is a path $P_1,\dots,P_t$
with $t\geq2$).

\emph{Cyclic component.} Each grouped section contains a rooted $C_t$-minor model
containing both portals on each rail (realising successive cyclic adjacencies in
disjoint fine sections), and after deleting the stationary vertices no other
advancing component attaches to this component in the interior of the interval.
Thus we have a drawn cylindrical portion of length $L'=L-2>H_*$ in $G-S$
($|S|\leq w$, $t\leq w$), so Theorem~\ref{thm:cylinders} implies that $G$ is
two-apex.

\emph{Path component: pinwheel pairs.} Let the rails in path order be $P_1,\dots,P_t$ ($t\geq2$).
We first observe a general pinwheel consequence: if two stationary vertices
$a,b$ share a common neighbour either on a fixed internal rail $P_i$
($1<i<t$) or inside a bridge attaching to a fixed adjacent pair $(P_i,P_{i+1})$
in $104$ suitably separated blocks (clear of the two end collars), then
$G-\{a,b\}$ is planar. Indeed, set $X=P_{i-1},Y=P_{i+1}$ in the first case
(passing a rung from $X$ to $P_i$ before the mark, through the mark, and to $Y$
in a fresh section) and $X=P_i,Y=P_{i+1}$ in the second case (passing a rung
through the bridge component and taking link paths from $a,b$ inside that
component to the rung's interior). Inserting ordinary rungs in intervening
sections produces a $104$-rung ladder between $X$ and $Y$ whose alternate even
rungs carry interior attachments to $\{a,b\}$ (the two links for the same rung
may share vertices inside the bridge, while distinct rungs have pairwise disjoint
link interiors, matching~\cite[\S9]{NT2016}). Apply Lemma~\ref{lem:returns} after
deleting $\{a,b\}$, protecting $X,Y$ (and $P_i$ in the first case), with budget
$f+2\leq 5=7-2$. If the two returns pair the ends of $X$ and $Y$ without
twisting, we obtain a literal subdivision of the $104$-rung circular ladder with
a feasible two-pinwheel mould on $\{a,b\}$; since $G$ is seven-connected and
$K_7$-minor-free, Theorem~(10.2) of Norin and Thomas~\cite{NT2016} forces
$G-\{a,b\}$ to be planar. If the returns twist $X$ and $Y$, keep $24$
consecutive rungs ($12$ of them marked even rungs), deleting the remaining rungs
and contracting the unused rail tails, contract each marked rung interior
together with its link interiors onto a subdivided vane (keeping $a,b$ separate),
and contract intervening rail intervals to obtain the M\"obius two-pinwheel
with $12$ vanes ($24$ rungs) of~\cite[p.~54 and Fig.~8]{NT2016}, which contains
$K_7$, a contradiction.

Next partition the interior of our drawn $L'$-section interval (discarding
$100(w+2)^2$ sections at each end) into disjoint blocks of
$e=(2t+2)^2+3(2t+2)+5$ consecutive
sections alternating with unused blocks of the same length. In each block, add
one exterior fan vertex beside $P_1$ adjacent to all of $P_1$ and one beside
$P_t$ adjacent to all of $P_t$; every vertex of the block other than the $2t$ end
portals and the two fan vertices lies strictly inside a plane disc. Because the
block has more than $(2t+2)^2/2+3(2t+2)/2+1$ vertices, \cite[Theorem~7.3]{KNTWbdtw}
forces some strict interior vertex $v$ to have degree at most~$5$ in this disc
drawing. Since all non-stationary edges incident with $v$ are drawn in the disc,
either $v$ lies off $P_1\cup P_t$ and has at least $2$ stationary neighbours (an
internal-rail or $2$-rail-bridge common neighbour of a stationary pair), or $v$
lies on $P_1$ or $P_t$ and has at least $3$ stationary neighbours (counting the
added fan edge). Since there are at most $2(w+1)^4+2(w+1)^3$ choices of type,
location, and stationary pair or triple, our choice of $L$ guarantees more than
$10^4(w+2)^2$ separated blocks of a single fixed type. If this fixed type is an
off-side stationary pair $\{a,b\}$, the pinwheel argument above planarises
$G-\{a,b\}$.

\emph{Path component: non-rural strip and cap crosses.} In the remaining case, a single stationary triple $A=\{a,b,c\}$ has literal
common neighbours in more than $10^4(w+2)^2$ separated blocks along one extreme
rail, say $X=P_1$. Set $J=G-A$, which is four-connected. Because the proper
connected subpath $P_1,\dots,P_{t-1}$ has at most $3$ stationary neighbours, any
fourth stationary neighbour $d$ of the component attaches only to the far rail
$P_t$ (and directly to $P_t$, since a nontrivial bridge would also touch
$P_{t-1}$). Restore $d$ (if present) as a fan vertex on the far side of $P_t$,
yielding a disc strip in $J$ whose exterior society $J_{\mathrm{ext}}$ meets the
strip solely at the two end portal sets and (possibly) $d$, in the boundary order
running down the left portal set, up the right portal set, and through $d$.

\begin{figure}[t]
\centering
\begin{tikzpicture}[scale=0.58, every node/.style={font=\footnotesize}]
\newcommand{\cell}[4]{
  \fill[#4] (#1,#2) rectangle ++(1,1);
  \draw[black!60] (#1,#2) rectangle ++(1,1);
  \node at (#1+0.5,#2+0.5) {#3};
}
\newcommand{\rcell}[2]{
  \fill[white] (#1,#2) rectangle ++(1,1);
  \draw[very thick] (#1,#2) rectangle ++(1,1);
  \node at (#1+0.5,#2+0.5) {$R$};
}
\begin{scope}[xshift=0cm]
  \cell{0}{3}{$\cdot$}{white} \cell{1}{3}{3}{black!25} \cell{2}{3}{3}{black!25}
  \cell{3}{3}{3}{black!25} \cell{4}{3}{3}{black!25} \cell{5}{3}{3}{black!25}
  \cell{0}{2}{$\cdot$}{white} \cell{1}{2}{3}{black!25} \cell{2}{2}{$\cdot$}{white}
  \cell{3}{2}{4}{black!36} \cell{4}{2}{4}{black!36} \cell{5}{2}{4}{black!36}
  \cell{0}{1}{$\cdot$}{white} \cell{1}{1}{3}{black!25} \cell{2}{1}{4}{black!36}
  \cell{3}{1}{4}{black!36} \cell{4}{1}{3}{black!25} \cell{5}{1}{3}{black!25}
  \rcell{0}{0} \cell{1}{0}{3}{black!25} \cell{2}{0}{1}{black!6}
  \cell{3}{0}{2}{black!15} \cell{4}{0}{3}{black!25} \cell{5}{0}{4}{black!36}
  \draw[very thick, dashed] (6,3.5) .. controls (7.1,3.5) and (7.1,1.5) .. (6,1.5);
  \draw[very thick] (6,2.5) .. controls (7.6,2.5) and (7.6,0.5) .. (6,0.5);
  \node at (3,-0.8) {(a) Four right ends};
\end{scope}

\begin{scope}[xshift=8.6cm, yshift=0.5cm]
  \cell{0}{2}{$\cdot$}{white} \cell{1}{2}{$\cdot$}{white} \cell{2}{2}{1}{black!6}
  \cell{3}{2}{1}{black!6} \cell{4}{2}{1}{black!6} \cell{5}{2}{1}{black!6}
  \cell{0}{1}{4}{black!36} \cell{1}{1}{$\cdot$}{white} \cell{2}{1}{1}{black!6}
  \cell{3}{1}{2}{black!15} \cell{4}{1}{2}{black!15} \cell{5}{1}{4}{black!36}
  \cell{0}{0}{4}{black!36} \rcell{1}{0} \cell{2}{0}{1}{black!6}
  \cell{3}{0}{2}{black!15} \cell{4}{0}{3}{black!25} \cell{5}{0}{3}{black!25}
  \draw[very thick] (0,1.5) .. controls (-0.9,1.5) and (-0.9,3.7) .. (3,3.7)
    .. controls (6.9,3.7) and (6.9,1.5) .. (6,1.5);
  \draw[very thick, dashed] (6,2.5) .. controls (7.4,2.5) and (7.4,0.5) .. (6,0.5);
  \node at (3,-1.3) {(b) Three right ends};
\end{scope}

\begin{scope}[xshift=17.2cm, yshift=1.0cm]
  \cell{0}{1}{4}{black!36} \cell{1}{1}{1}{black!6} \cell{2}{1}{1}{black!6}
  \cell{3}{1}{1}{black!6} \cell{4}{1}{2}{black!15} \cell{5}{1}{2}{black!15}
  \cell{0}{0}{3}{black!25} \cell{1}{0}{3}{black!25} \rcell{2}{0}
  \cell{3}{0}{1}{black!6} \cell{4}{0}{2}{black!15} \cell{5}{0}{4}{black!36}
  \draw[very thick] (0,1.5) .. controls (-0.9,1.5) and (-0.9,2.9) .. (3,2.9)
    .. controls (7.1,2.9) and (7.1,0.5) .. (6,0.5);
  \draw[very thick, dashed] (0,0.5) .. controls (-0.9,0.5) and (-0.9,-0.8) .. (3,-0.8)
    .. controls (7.0,-0.8) and (7.0,1.5) .. (6,1.5);
  \node at (3,-1.8) {(c) Two right ends};
\end{scope}
\end{tikzpicture}
\caption{The three cap-cross minor models on the marked strip in
Theorem~\ref{thm:bounded-tw}: cells labelled $1,2,3,4$ form four pairwise
adjacent connected branch sets, each meeting the bottom marked rail $X=P_1$,
while the reserved cell~$R$ holds two distinct common neighbours of
$A=\{a,b,c\}$ completing $A$ to a clique. Role of the exterior cross arcs: in
(a), the solid arc unifies bag~$4$ and the dashed arc unifies bag~$3$ (all six
pair adjacencies lie on grid edges); in (b), the solid arc unifies bag~$4$ and
the dashed arc supplies the $1$--$3$ adjacency; in (c), the solid arc unifies
bag~$4$ and the dashed arc supplies the $2$--$3$ adjacency.}\label{fig:caps}
\end{figure}
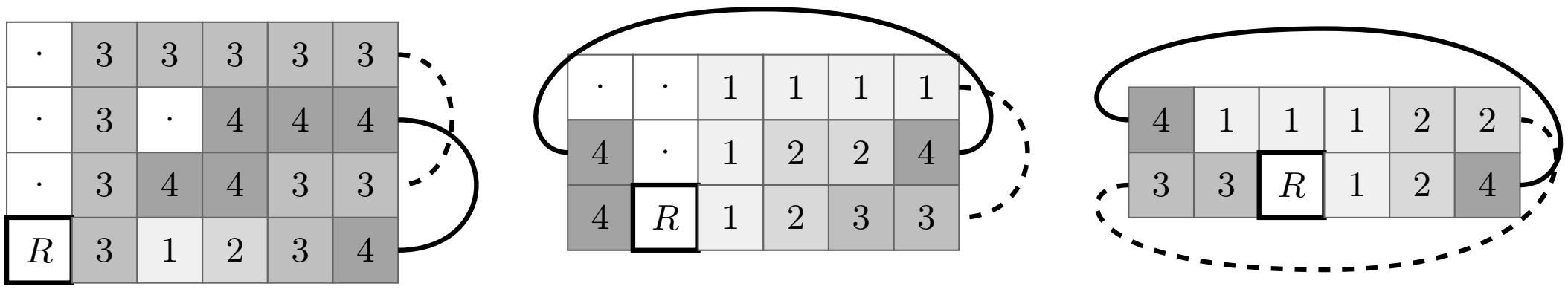

Because $J$ is four-connected, $J_{\mathrm{ext}}$ is four-connected relative to
this boundary. Suppose first that $J_{\mathrm{ext}}$ is non-rural; then
\cite[Theorem~2.5]{KNTWbdtw} yields a cross in $J_{\mathrm{ext}}$ on the boundary
order. If $d$ is one of the four cross ends, assign $d$ to the side (left or
right) carrying at most one other cross end, shift that side's other cross arm
(if any) down to the bottom rail $P_1$ inside a collar, and prolong $d$ to the
top rail $P_t$ through a fresh contact on $P_t$ strictly inward of that shift
collar, preserving disjointness and cyclic order; if $d$ is not a cross end, the
cross avoids $d$. Reflect horizontally if necessary so that the right end carries
$r\in\{2,3,4\}$ of the four cross ends and the left carries $4-r$ (note that
$r\leq t$, because each end portal has size $t$ and when $d$ is a cross end we
assigned it to a side with at most one other cross end). Using at most $2t^2$
transverse shifts onto adjacent vacant rails within end collars (packing down to
the bottom rails and reversing from the desired subset), route the right ends to
the lowest $r$ rails (and for $r=3$ route the lone left end to the middle rail;
for $r=2$ route both left ends to the lowest two rails). Between these collars, build six grid columns across the
lowest $r$ rails (using separated sections for vertical links) so that each
column carries two distinct $A$-common neighbours on its bottom rail $X=P_1$.
Grouping grid cells into four branch sets $\{1,2,3,4\}$ and a reserve cell $R$
according to Figure~\ref{fig:caps} (absorbing each cross path into a common owner
or splitting it at an edge between distinct endpoint owners) produces four
pairwise adjacent connected bags in $J$, each containing a bottom cell on $X$ and
thus adjacent to all of $A$. Assigning two distinct common neighbours of $A$ in
the reserve cell $R$ to the bags of $a$ and $b$ (with $\{c\}$ as a singleton)
completes $A$ to a $K_3$ even when $A$ is independent, yielding $K_7$, a
contradiction.

\emph{Path component: rural strip and facial-cycle sectors.} Therefore $J_{\mathrm{ext}}$ is rural. Glue its disc drawing to the strip (with
the possible far-side fan~$d$) to obtain a sphere embedding of $J$ in which the
open side of $X=P_1$ lies in a single face bounded by a facial cycle $C$
containing $X$ (the boundary is a cycle since $J$ is four-connected). If some
vertex $z\in A$ has all its $J$-neighbours on $C$, draw $z$ as a star inside this
face to planarise $G-(A\setminus\{z\})$, proving $G$ is two-apex.

Suppose finally that every $z\in A$ has a neighbour $w_z\in V(J)\setminus V(C)$.
Restrict to a slightly shorter central interval on $X=P_1$ and $Y=P_2$, and apply
Lemma~\ref{lem:returns} after deleting $A$ with only $X,Y$ protected (budget
$2+2=4=7-3$). The returns must pair the ends of $X$ with $X$ and $Y$ with $Y$
(a swapped pairing together with three disjoint rungs between $X$ and $Y$ would
form a subdivision of the $3$-rung M\"obius ladder $K_{3,3}$ inside the planar
graph $J$). Let $C_0$ and $D$ be the two disjoint cycles formed on $X$ and $Y$
respectively. Every internal rung between $X$ and $Y$ avoids $C_0$ and $D$
internally; at any internal rung foot on $X$, the open face bounded by $C$ lies
on the side of $C_0$ opposite the rung, so cutting the sphere along $C_0$
separates that open face from $D$ and all rung interiors. Hence $C$ and $D$ are
disjoint and the rungs meet $C$ only at their $X$-endpoints.

Next observe that $J-V(C)$ is connected: because $C$ bounds an empty face of
$J$, all of $J-V(C)$ lies in the complementary closed disc, so if there were two
components, picking a spanning tree in one component with leaf edges to its at
least three attachments on $C$ would trap any second component inside a disc
region between two consecutive leaves, separating it by a $2$-cut and
contradicting $3$-connectivity of $J$. Thus every $w_z$ ($z\in A$) has a path in
$J-V(C)$ to $D$. In the closed annulus between $C$ and $D$, choose $7$ pairwise
disjoint closed \emph{sectors} separated by unused rungs, each bounded by two
side rungs and subarcs of $X$ and $Y$ and containing at least $20$ separated
marked blocks on $X$ with spare rungs between them. For each $z\in A$, forbid
the sector containing $w_z$ (if $w_z$ lies in the annulus or on $D$) or the
sector containing the first $D$-contact of a path from $w_z$ to $D$ (if $w_z$
lies beyond $D$). Since $|A|=3$, at least one sector $\Sigma_0$ is unforbidden.
Stopping each $w_z$--$D$ path in $J-V(C)$ at its first contact with $D$ (and
turning along a side rung to $D$ if it hits a side rung of $\Sigma_0$ first)
produces three (possibly overlapping) paths from $w_a,w_b,w_c$ to $D$ that
completely avoid the open interior of $\Sigma_0$ and the open $D$-arc of
$\Sigma_0$.

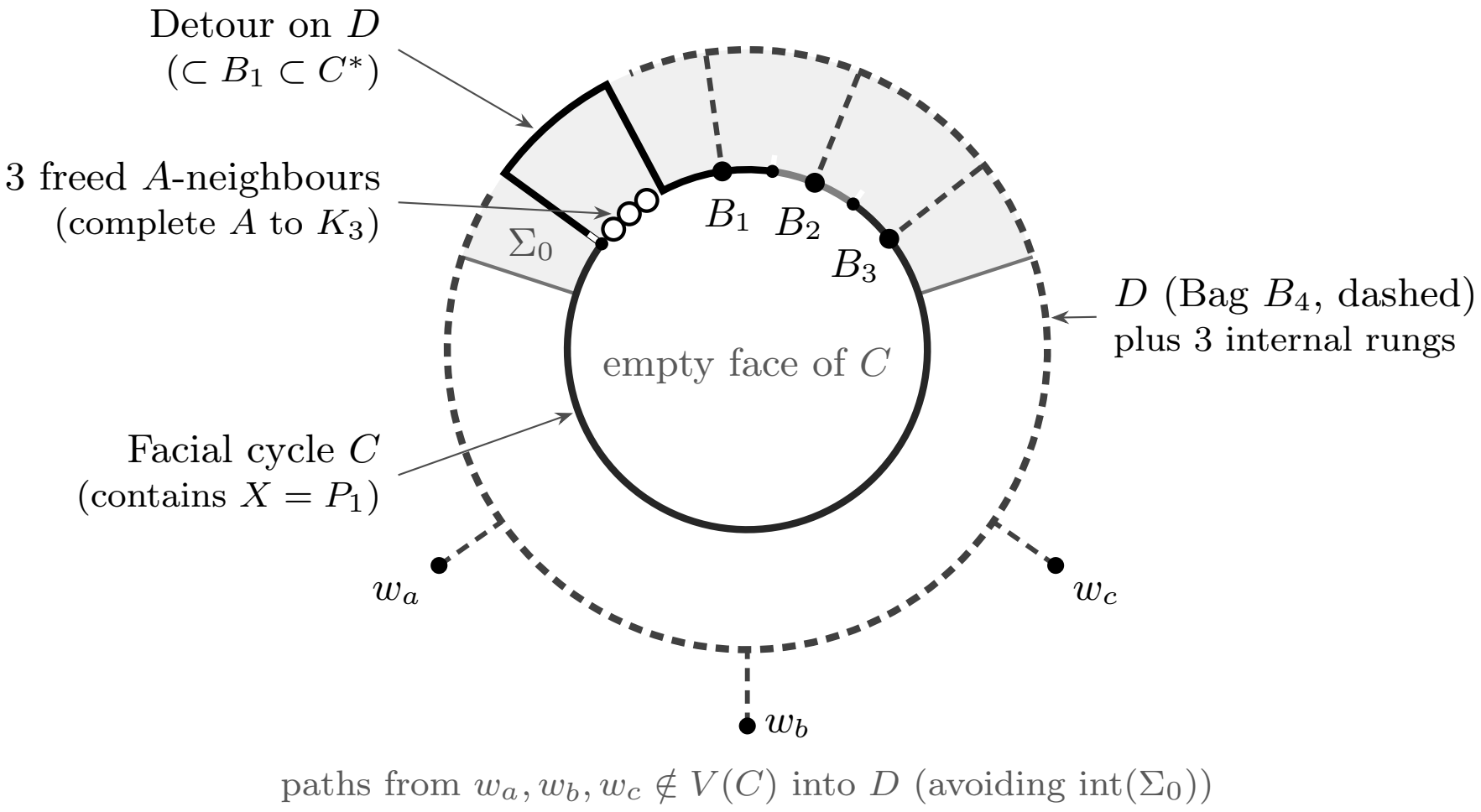
\begin{figure}[htbp]
\centering
\begin{tikzpicture}[scale=0.86, every node/.style={font=\footnotesize}]
  \fill[black!6] (18:1.65) arc (18:162:1.65) -- (162:2.75) arc (162:18:2.75) -- cycle;

  \draw[thick, black!55] (18:1.65) -- (18:2.75);
  \draw[thick, black!55] (162:1.65) -- (162:2.75);
  \node[black!70] at (154:2.20) {$\Sigma_0$};

  \draw[line width=1.6pt, black!75, densely dashed] (149:2.75) arc (149:473:2.75);

  \draw[thick, dotted, black!60] (118:1.65) arc (118:144:1.65);

  \draw[line width=1.6pt, black] (144:1.65) -- (144:2.75) arc (144:118:2.75) -- (118:1.65) arc (118:82:1.65);
  \draw[line width=1.6pt, black!50] (82:1.65) arc (82:54:1.65);
  \draw[line width=1.6pt, black!85] (54:1.65) arc (54:-216:1.65);

  \foreach \ang in {144, 82, 54}{
    \draw[very thick, white] (\ang:1.50) -- (\ang:1.80);
    \fill[black] (\ang:1.65) circle (1.7pt);
  }

  \foreach \ang in {138, 131, 124}{
    \fill[white] (\ang:1.65) circle (2.8pt);
    \draw[thick] (\ang:1.65) circle (2.8pt);
  }

  \foreach \ang/\bag in {98/$B_1$, 68/$B_2$, 38/$B_3$}{
    \fill[black] (\ang:1.65) circle (2.6pt);
    \draw[line width=1.2pt, black!75, densely dashed] (\ang:1.78) -- (\ang:2.75);
    \node[font=\footnotesize] at (\ang:1.25) {\bag};
  }

  \node[anchor=east, align=right] (Det) at (-3.20, 2.75) {Detour on $D$ \\[-1pt] {\scriptsize($\subset B_1 \subset C^*$)}};
  \draw[-{Stealth[length=4pt]}, black!70, thin] (Det.east) -- (134:2.82);

  \node[anchor=east, align=right] (Freed) at (-3.20, 1.35) {$3$ freed $A$-neighbours \\[-1pt] {\scriptsize(complete $A$ to $K_3$)}};
  \draw[-{Stealth[length=4pt]}, black!70, thin] (Freed.east) -- (135:1.76);

  \node[anchor=west, align=left] (Bag4) at (3.20, 0.30) {$D$ (Bag $B_4$, dashed) \\[-1pt] {\scriptsize plus $3$ internal rungs}};
  \draw[-{Stealth[length=4pt]}, black!70, thin] (Bag4.west) -- (6:2.80);

  \node[black!65] at (0,-0.15) {empty face of $C$};
  \node[anchor=east, align=right] (Clbl) at (-3.20,-1.15) {Facial cycle $C$ \\[-1pt] {\scriptsize(contains $X=P_1$)}};
  \draw[-{Stealth[length=4pt]}, black!70, thin] (Clbl.east) -- (-160:1.70);

  \foreach \ang/\lbl/\pos in {-145/$w_a$/below left, -90/$w_b$/right, -35/$w_c$/below right}{
    \coordinate (W\ang) at (\ang:3.45);
    \draw[line width=1.1pt, black!75, densely dashed] (W\ang) -- (\ang:2.75);
    \fill[black] (W\ang) circle (2.2pt);
    \node[\pos] at (W\ang) {\lbl};
  }
  \node[font=\scriptsize, black!65] at (0,-4.00) {paths from $w_a,w_b,w_c\notin V(C)$ into $D$ (avoiding $\mathrm{int}(\Sigma_0)$)};
\end{tikzpicture}
\caption{The final facial-cycle sector construction in Theorem~\ref{thm:bounded-tw}:
inside an unforbidden sector $\Sigma_0$ between $C$ and $D$, replacing a short
marked arc of $X\subseteq C$ by two rungs and a short $Y$-arc on $D$ forms the
cycle $C^*$ (solid), partitioned into three pairwise adjacent branch sets
$B_1,B_2,B_3$ each containing a marked block seeing all of $A=\{a,b,c\}$. The
complementary open arc of $D$ together with the interiors of the three internal
rungs and the three $w_z$--$D$ paths forms the fourth branch set $B_4$ (dashed),
disjoint from $C^*$, adjacent to $B_1,B_2,B_3$, and seeing $a,b,c$; the three
freed common neighbours on the dotted open $X$-arc complete $A$ to a triangle,
yielding~$K_7$.}\label{fig:sector}
\end{figure}

Strictly inside $\Sigma_0$, replace a short subarc of $X$ along $C$ containing
three marked blocks by two fresh rungs and their intervening $Y$-arc on $D$,
forming a new cycle $C^*$ (Figure~\ref{fig:sector}). On the unreplaced part of
$X$ strictly inside $\Sigma_0$, pick three further consecutive marked blocks,
each with its own rung to $Y$, and partition $C^*$ into three consecutive arcs
$B_1,B_2,B_3$ containing one of these three blocks apiece; these three arcs form
a triangle of branch sets each seeing all of $A$. Form a fourth branch set $B_4$
from the connected complement in $D$ of the removed closed $Y$-arc, together with
the three paths from $w_a,w_b,w_c$ to $D$ and the interiors of the three rungs
from $B_1,B_2,B_3$; then $B_4$ is disjoint from $C^*$, touches all three
$C^*$-bags, and sees $a,b,c$ at $w_a,w_b,w_c$. Finally, use the three freed
common neighbours of $A$ on the replaced open $X$-arc (one for each pair in $A$)
to complete the three stationary bags $\{a\},\{b\},\{c\}$ to a clique. These seven
pairwise disjoint connected branch sets yield a $K_7$ minor in $G$, a
contradiction. This completes the proof of Theorem~\ref{thm:bounded-tw}.
\end{proof}

\begin{proof}[Proof of Theorem~\ref{thm:main}]
Let $\Theta\geq1$ be the absolute tangle-order threshold of
Theorem~\ref{thm:high-tangle}, put $w_*=\max\{7,3\Theta-1\}$, and set
$N_7=N_0(w_*)$ using Theorem~\ref{thm:bounded-tw}. Let $G$ be any seven-connected
$K_7$-minor-free graph on at least $N_7$ vertices. If $\tw(G)\geq 3\Theta$, then
$G$ is two-apex by Theorem~\ref{thm:high-tangle}. Otherwise $\tw(G)\leq w_*$, and
$G$ is two-apex by Theorem~\ref{thm:bounded-tw}.
\end{proof}

\section*{Formal verification}
A complete, unconditional Lean~4 (v4.35.0) formalisation of
Theorem~\ref{thm:main} and all three corollaries---including the Four Colour
Theorem and Mader's connectivity theorem~\cite[Satz~6]{Mader1968b}---compiles
with zero external theorem premises. The development builds on Mathlib, the
\texttt{GraphMinor} formalisation of Robertson and Seymour's Graph Minors
series (\texttt{mahdi-jfri/\allowbreak GraphMinor}, revision \texttt{438ee573}), and the
pinned Lean~4 formalisation \texttt{FourColorPlanarity} of Gonthier's proof of
the Four Colour Theorem (\texttt{RBarish-UTokyo/\allowbreak FourColorTheorem-Lean4},
revision \texttt{20fa3459}), linked to the plane-embedding definitions used
here by a verified bridge. Every other cited external result on the proof path
is formalised internally, either in full published generality or in the exact
specialised form required by the $K_7$ argument.

The full formalisation, together with a version-pinned verification guide and
result-to-declaration map in \texttt{lean/README.md}, is archived at
\href{https://github.com/cavit99/hadwiger-k7}{\texttt{github.com/cavit99/hadwiger-k7}}.
Running \texttt{lake env lean -{}-trust=0 VerifyIntegrated.lean} audits
$34{,}945$ first-party declarations with zero \texttt{sorry}s, zero custom
axioms and dependencies restricted strictly to Lean's three standard axioms
(\texttt{propext}, \texttt{Classical.choice}, \texttt{Quot.sound}), together
with four non-vacuity sanity witnesses ($K_2\vee I_{12}$, $K_8$, $K_7$, and the
infinite sharp $(5k+14)$-vertex family) checked directly against the top-level
graph predicates; the bundled \texttt{leanchecker} independently replays the
four-colour bridge and final assembly.

\section*{Use of AI and companion code}
During the preparation of this work the author used OpenAI Astra~6.2 and
Google Gemini~4 Neon to assist with proof exploration, literature checks,
Lean~4 formalisation and exposition; the author reviewed the entire manuscript
and takes full responsibility for its mathematical correctness. The proofs in
this paper do not rely on computer verification; optional Python checks of the
explicit finite templates and small cases are archived alongside the Lean~4
development at
\href{https://github.com/cavit99/hadwiger-k7}{\texttt{github.com/cavit99/hadwiger-k7}}.

\bibliographystyle{amsplain}
\bibliography{references}
\end{document}